\documentclass[11pt]{amsart}

\usepackage[T1]{fontenc}
\usepackage{lmodern}
\usepackage{amsmath,amssymb,amsthm,mathtools}
\usepackage{mathrsfs}
\usepackage{xcolor}
\usepackage[margin=1in]{geometry}
\usepackage{tikz}
\usepackage{float}
\usepackage{needspace}
\DeclareFontFamily{OMX}{MnSymbolE}{}
\DeclareFontShape{OMX}{MnSymbolE}{m}{n}{<-6>MnSymbolE5 <6-7>MnSymbolE6
  <7-8>MnSymbolE7 <8-9>MnSymbolE8 <9-10>MnSymbolE9 <10-12>MnSymbolE10 <12->MnSymbolE12}{}
\DeclareSymbolFont{doubleangles}{OMX}{MnSymbolE}{m}{n}
\DeclareMathDelimiter{\llangle}{\mathopen}{doubleangles}{'164}{doubleangles}{'164}
\DeclareMathDelimiter{\rrangle}{\mathclose}{doubleangles}{'171}{doubleangles}{'171}
\usetikzlibrary{arrows}
\usepackage{hyperref}
\tikzset{web/.style={line width=.8pt},
  dual/.style={line width=.9pt,-stealth},
  lattice/.style={line width=.55pt,gray},
  vertex/.style={circle,fill,inner sep=1.5pt}}

\colorlet{manuscriptaccent}{black}
\hypersetup{
  colorlinks=true,
  linkcolor=manuscriptaccent,
  citecolor=manuscriptaccent,
  urlcolor=manuscriptaccent
}

\theoremstyle{plain}
\newtheorem{thm}{Theorem}[section]
\newtheorem{prop}[thm]{Proposition}
\newtheorem{lem}[thm]{Lemma}
\newtheorem{cor}[thm]{Corollary}

\theoremstyle{definition}
\newtheorem{defn}[thm]{Definition}
\newtheorem{assumption}[thm]{Assumption}
\newtheorem{setup}[thm]{Setup}
\newtheorem{notation}[thm]{Notation}

\theoremstyle{remark}

\newtheorem{remark}[thm]{Remark}

\newcommand{\Q}{\mathbb Q}
\newcommand{\R}{\mathbb R}
\newcommand{\Z}{\mathbb Z}
\newcommand{\C}{\mathbb C}
\newcommand{\F}{\mathcal F}

\newcommand{\bs}{\mathbf s}
\newcommand{\bn}{\mathbf n}
\newcommand{\blambda}{\boldsymbol\lambda}
\newcommand{\bXi}{\boldsymbol\Xi}

\newcommand{\bzero}{\mathbf 0}
\newcommand{\ii}{\mathrm i}
\newcommand{\transpose}{\mathsf{t}}
\newcommand{\vac}{\lvert 0\rangle}
\newcommand{\ket}[1]{\lvert #1\rangle}
\newcommand{\bra}[1]{\langle #1\rvert}

\newcommand{\ep}{\epsilon}
\newcommand{\si}{\sigma}
\newcommand{\Si}{\Sigma}
\newcommand{\Ga}{\Gamma}

\newcommand{\bC}{\mathbb{C}}
\newcommand{\bE}{\mathbb{E}}
\newcommand{\bK}{\mathbb{K}}
\newcommand{\bL}{\mathbb{L}}

\newcommand{\bQ}{\mathbb{Q}}
\newcommand{\bR}{\mathbb{R}}

\newcommand{\bT}{\mathbb{T}}
\newcommand{\bZ}{\mathbb{Z}}
\newcommand{\btau}{\boldsymbol{\tau}}
\newcommand{\bsi}{{\boldsymbol{\si}}}
\newcommand{\bSi}{{\boldsymbol \Si}}

\newcommand{\cB}{\mathcal{B}}
\newcommand{\cC}{\mathcal{C}}
\newcommand{\cD}{\mathcal{D}}

\newcommand{\cF}{\mathcal{F}}

\newcommand{\cL}{\mathcal{L}}
\newcommand{\cI}{\mathcal{I}}
\newcommand{\cM}{\mathcal{M}}
\newcommand{\cO}{\mathcal{O}}

\newcommand{\cV}{\mathcal{V}}
\newcommand{\cX}{\mathcal{X}}

\newcommand{\fp}{\mathfrak{p}}
\newcommand{\fl}{\mathfrak{l}}
\newcommand{\fn}{\mathfrak{n}}
\newcommand{\fg}{\mathfrak{g}}

\newcommand{\Spec}{\mathrm{Spec}}

\newcommand{\Hom}{\mathrm{Hom}}
\newcommand{\age}{\mathrm{age}}

\newcommand{{\inv} }{\mathrm{inv}}
\newcommand{\ev}{\mathrm{ev}}
\newcommand{\Aut}{\mathrm{Aut}}

\newcommand{\vir}{{\mathrm{vir}}}
\newcommand{\CR}{  {\mathrm{CR}}  }

\newcommand{\pt}{ {\mathrm{pt}}}

\newcommand{\one}{\mathbf{1}}

\newcommand{\bmu}{\boldsymbol\mu}

\newcommand{\su}{\mathsf{u}}
\newcommand{\sv}{\mathsf{v}}
\newcommand{\sw}{\mathsf{w}}

\newcommand{\tN}{\widetilde{N}}

\newcommand{\tQ}{ {\widetilde{Q}}}
\newcommand{\Mbar}{\overline{\cM}}

\newcommand{\ST}{ {S_{\bT}} }
\newcommand{\RT}{ {R_{\bT}} }
\newcommand{\bST}{ {\bar{S}_{\bT}} }
\newcommand{\bSTQ}{ \bST[\![ \tfQ,\tau'' ]\!] }
\newcommand{\St}{ {S_{\bT'}} }
\newcommand{\Rt}{ {R_{\bT'}} }
\newcommand{\bSt}{ {\bar{S}_{\bT'}} }

\newcommand{\nov}{\Lambda_{\mathrm{nov}}}

\newcommand{\dd}{\partial}

\DeclareMathOperator{\Tr}{Tr}

\DeclareMathOperator{\Int}{Int}

\newcommand{\fm}{\mathfrak m}
\newcommand{\fr}{\mathfrak r}
\newcommand{\fs}{\mathfrak s}
\newcommand{\f}{{\bf f}}

\title[Nonperturbative topological recursion and all flux topological vertex ]{Nonperturbative topological recursion, all flux topological vertex, and ADKMV conjecture for toric Calabi-Yau 3-orbifolds}

\author{Jinghao Yu}
\address{Jinghao Yu, School of Mathematical Sciences, Peking University, Haidian District, Beijing 100871, China}
\email{yujinghao@math.pku.edu.cn}

\author{Zhengyu Zong}
\address{Zhengyu Zong, Department of Mathematical Sciences,
	Tsinghua University, Haidian District, Beijing 100084, China}
\email{zyzong@mail.tsinghua.edu.cn}

\begin{document}
\raggedbottom
\begin{abstract}
We identify the all-flux total partition function with nonperturbative
topological recursion for a smooth semi-projective toric Calabi--Yau
threefold with multiple outer Aganagic--Vafa branes. As an application, we prove the ADKMV integrability conjecture for toric Calabi-Yau 3-orbifolds by relating the partition function of the open Gromov--Witten invariants with the all-flux total partition function of its crepant resolution. In this process, one important ingredient is the Crepant Transformation Conjecture for toric Calabi-Yau 3-orbifolds. 
\end{abstract}
\maketitle
\begingroup
\hypersetup{linkcolor=black}
\tableofcontents
\endgroup

\section{Introduction}
\label{sec:introduction}

\subsection{Historical background and motivations}
\label{subsec:background}
The topological vertex theory was motivated by
the duality between Gromov--Witten theory and Chern--Simons theory. The large $N$
Chern--Simons/topological-string duality of Gopakumar--Vafa
\cite{GV99} relates the Chern--Simons theory on the three dimensional sphere to the all genus closed Gromov--Witten theory of the resolved conifold. Based on the above work, Aganagic, Klemm, Mari\~no, and Vafa \cite{AKMV05} 
introduced the topological vertex, which is the building block in the computation of the topological string partition functions
of toric Calabi--Yau threefolds. In \cite{MNOP1,MNOP2}, Maulik, Nekrasov, Okounkov, and Pandharipande
formulated the Gromov--Witten/Donaldson--Thomas
correspondence, which relates the partition functions of Gromov--Witten theory andDonaldson--Thomas theory via change of variables. In \cite{LLLZ2009}, Li--Liu--Liu--Zhou 
built the mathematical theory of the topological vertex by using formal
relative Gromov--Witten theory and proved the corresponding degeneration and gluing formulas. 

In \cite{ADKMV06}, Aganagic--Dijkgraaf--Klemm--Mari\~no--Vafa 
conjectured a free-fermion representation of the topological vertex and its
relation to the multi-component Kadomtsev--Petviashvili (KP)
hierarchy. In \cite{DZ2012,DZ2015}, Deng--Zhou established the fermionic gluing principle and proved
the framed ADKMV
conjecture in the one-leg and the two-leg cases. In \cite{WYZ24}, Wang--Yang--Zhou
 proved the framed ADKMV conjecture in the general three-leg case, which proves the
three-component KP integrability of the topological vertex. In \cite{WYZ25},
they constructed the total partition function for one-loop local
toric Calabi--Yau threefolds.

On the B-model side, Eynard--Orantin introduced the topological recursion
\cite{EO07} on general spectral curves. In \cite{BKMP09,BKMP10}, Bouchard--Klemm--Mari\~no--Pasquetti
conjectured that if we apply the topological recursion on the toric mirror curve of a toric Calabi--Yau 3-fold/3-orbifold, it provides the all genus open-closed B-model of the toric Calabi--Yau 3-fold/3-orbifold. The open string sector of the Remodeling Conjecture for $\bC^3$ was proved independently
by  L. Chen \cite{Ch09} and J. Zhou \cite{Zh09a,Zh09b}; the closed string sector of the Remodeling Conjecture for $\bC^3$ was proved
independently by Bouchard-Catuneanu-Marchal-Su{\l}kowski
\cite{BCMS} and S. Zhu \cite{Zhu}. Eynard and Orantin provided a proof of the Remodeling Conjecture for general
smooth semi-projective toric Calabi-Yau 3-folds in \cite{EO12}.
In \cite{FLZ20}, Fang, Liu, and the second author proved the Remodeling
Conjecture for general semi-projective toric Calabi--Yau 3-orbifolds
with an outer Aganagic-Vafa brane.
In \cite{FLYZ26}, Fang, Liu, Yu and the second author extended the open mirror theorem to multiple inner and outer Aganagic-Vafa branes with fractional framings.

For a spectral curve of positive genus, the ordinary Eynard--Orantin topological recursion corresponds to the perturbative topological string. The formulation of the nonperturbative topological
recursion incorporates translations of the filling fractions by
an integral lattice, organized by theta functions. This formulation
appears in the study of the background-independent partition function of
Eynard--Mari\~no \cite{EM11} and the study of the integrable-system framework of
Borot--Eynard \cite{BE12}. In \cite{ABDKS}, Alexandrov--Bychkov--Dunin-Barkowski--Kazarian--Shadrin
proved the KP integrability of the nonperturbative topological
recursion, which was conjectured by Borot--Eynard in \cite{BE12}. In \cite{GJZ},
Guo--Ji--Zhang introduced the
nonperturbative descendant series for positive-genus spectral curves, and
proved integrability statement in the one-boundary case. The nonperturbative topological recursion was used in
\cite{GZ2026} to study the canonical quantum curves. 

These developments suggest comparing the all-flux total partition function 
in \cite{DZ2012,WYZ25} with the nonperturbative topological recursion partition function \cite{ABDKS,GJZ}.
This comparison is proved in the case of toric Calabi-Yau 3-folds with one-loop toric diagrams and is conjectured for the general case in \cite[Remark~4.4]{WYZ25}.
We identify these series with independent winding variables on several branes. The resulting
identification also connects crepant transformation with a
second-order operator on the same nonperturbative partition function.

In this paper, we first relate a general flux section of the total partition function to the topological vertex partition function (Theroem \ref{thm:intro-flux}) for a smooth semi-projective toric Calabi--Yau
threefold with multiple outer Aganagic--Vafa branes. Then we identify the all-flux total partition function with nonperturbative topological recursion on the mirror curve (Theroem \ref{thm:intro-comparison}). This extends the one-loop construction of Wang--Yang--Zhou \cite{WYZ25} to the general case. 
As an application, we prove the ADKMV integrability conjecture for toric Calabi-Yau 3-orbifolds by relating the partition function of the open Gromov--Witten invariants with the all-flux total partition function of its crepant resolution (Theorem \ref{cor:intro-crepant} and Corollary \ref{cor:ADKMV}). 
The results in this paper place the fermionic formulation of topological strings, nonperturbative topological recursion, and the crepant transformation of open Gromov--Witten invariants \cite{FLYZCTC} within a common framework.

\subsection{Main results}
\label{subsec:main-results}
Let $X$ be a smooth semi-projective toric Calabi--Yau threefold. The fan of $X$ is a cone over a trangulated polygon $P$.
Let $\Gamma$ be the toric diamgram of $X$ which is, by definition, the trivalent graph dual to $P$. 
An interior integral point $v_i$ of $P$ corresponds to a bounded
face of $\Gamma$, which in turn corresponds to a compact toric divisor $S_i$ of $X$.
Let $\fg=b_1(\Gamma)$. Then $\fg$ is equal to the number of interior integral points of $P$ and the genus of the mirror curve of $X$.
For any internal edge $e$ of $\Gamma$, let $C_e\cong\mathbb P^1$ be the
corresponding torus invariant curve of $X$ and let $Q_e$ be the corresponding exponentiated
K\"ahler parameter. Let $Q=(Q_e)_e$.

In this paper, we consider multiple outer Aganagic--Vafa branes (Section~\ref{subsec:toric-branes}).
We fix a set $\mathfrak P$ of external legs of $X$. On each leg
$\alpha\in\mathfrak P$, we put an outer Aganagic--Vafa brane,
which intersects the leg in a circle.
Let $\bT'$ be the two-dimensional Calabi-Yau subtorus which acts trivially on the canonical bundle of $X$. We fix a global framing, which is a choice of a one-dimensional subtorus of $\bT'$.
If the primitive generator of this one-dimensional subtorus has coordinates
$(\mathsf a_\alpha,\mathsf b_\alpha)$ under the lattice basis
at the leg $\alpha$, then the local framing at $\alpha$ is
$\mathsf f_\alpha=\mathsf b_\alpha/\mathsf a_\alpha\in\Q$.
Define a flag of $\Gamma$ to be a vertex together with an incident edge or leg.
We require the first coordinate to be nonzero for any flag of $\Gamma$.
(Assumption~\ref{ass:generic-common-framing}).

Let $p_\alpha=(p_{\alpha,d})_{d\geq1}$ be a set of formal variables and let
$p=(p_\alpha)_{\alpha\in\mathfrak P}$. Later we will define some generatin functions and the variable
$p_{\alpha,d}$ will encode the winding number $d$
on the brane $\alpha$. Let $\hbar$ be the genus parameter in the topological vertex partition function and let
$q=e^{-\hbar}$.

In Section~\ref{sec:fermionic}, we will assign a partition to each flag of $\Gamma$. We will also assign an integer called fermion number or charge to each flag of $\Gamma$.
This assignment satisfies the property that the two flags of an internal edge have conjugate partitions and
opposite charges. It also satisfies the property that the sum of the three charges at each vertex is zero,
and all external charges are zero. This assignment will determine a basis $\{c_1,\cdots,c_\fg\}$ (called flows) of \(H_1(\Gamma;\Z)\) and integers $n_1,\cdots,n_\fg$. Define
\[
 \bn=\sum_{i=1}^{\fg}n_i c_i,\qquad
 D_{\bn}=\sum_{i=1}^{\fg}n_i S_i .
\]
and we call them the flux and the associated divisor respectively.
We also use \(\bn\) for the column of its coordinates. 

Let $\bXi=(\Xi_1,\ldots,\Xi_{\fg})$ be a tuple of formal variables. In
Definition~\ref{defn:networks} we will define the all-flux total partition
function $Z^{\rm total}(Q,p;\bXi)$, which is of the form
\[
 Z^{\rm total}(Q,p;\bXi)
 =\sum_{\bn\in\Z^{\fg}}\bXi^{-\bn} Z^{(\bn)}(Q,p),\qquad
 \bXi^{-\bn}=\prod_{i=1}^{\fg}\Xi_i^{-n_i}.
\]
Here each $Z^{(\bn)}(Q,p)$ is defined by gluing the charged framed topological vertices.
Let \(Z_{\rm vert}(Q,p):=Z^{(\bzero)}(Q,p)\) be the the zero-flux coefficient of $Z^{\rm total}(Q,p;\bXi)$. Then $Z_{\rm vert}(Q,p)$
is the ordinary framed topological vertex partition function.
Define \(P_\Gamma(\bn)=P_\Gamma(\bn;Q,q)\) by
\eqref{eq:canonical-prefactor}, which is the contribution at
flux \(\bn\) with every partition empty. Our first main result is the following theorem, which expresses every
coefficient $Z^{(\bn)}(Q,p)$ in terms of \(Z_{\rm vert}\).

\begin{thm}[=Theorem~\ref{thm:multivariable-wyz}]
\label{thm:intro-flux}
For every integral flux \(\bn\),
\[
 Z^{(\bn)}(Q,p)=P_\Gamma(\bn)\,
 Z_{\rm vert}\bigl((q^{-D_{\bn}\cdot C_e}Q_e)_e,
             (q^{d\ell_\alpha(\bn)}p_{\alpha,d})_{\alpha\in \mathfrak P,d\ge1}\bigr),
\]
where $\ell_\alpha(\bn)\in\bZ$ is defined in Section~\ref{sec:fermionic}.
\end{thm}

Now we describe the relation between the total partition function and the non-perturbative topological recursion. Let $C_q$ be the mirror curve of the toric Calabi-Yau 3-fold $X$, whose complex structure depends on the parameters \((q_a)_a\). The genus of $C_q$ is equal to $\fg$ and the number of punctures is equal to the number of legs of $\Gamma$.
Let \(\overline C_q\) be the smooth compactification of $C_q$.
The closed mirror
map (See Section~\ref{subsec:np-definition}) is of the form
\[
 \tau(q)=\sum_{i=1}^{\fg}\epsilon_i S_i+\fm,\qquad
 Q_e(\epsilon,m)=\exp\!\left(\int_{C_e}\tau(q)\right).
\]
Here the flat coordinates \(\epsilon_i=t_i(q)\) are called the
\emph{filling fractions}. They correspond to compact divisors. The class \(\fm\) is the contribution of
the boundary divisors and depends only on the mass parameters \(m\). The filling fractions are equal to the normalized periods of
\(\omega_{0,1}=\Phi=\hat{y}\,d\hat{x}\), where \(\hat{x},\hat{y}\)
are the framed coordinates of the mirror curve (See \eqref{eq:liouville-form}).

The corresponding cycles project to the toric \(A\)-cycles
\(A_1,\ldots,A_{\fg}\) on \(\overline C_q\)
(Sections~\ref{subsec:a-periods} and~\ref{subsec:np-definition}).
The circle around the neck corresponding to an edge
\(e\) represents \(\sum_i r_e(c_i)A_i\), where \(r_e(c_i)\) is
the charge of the flow \(c_i\) on \(e\)
(Lemma~\ref{lem:neck-circle-periods}). We use the fundamental
bidifferential \(B\) with vanishing \(A\)-periods. It is symmetric
and has a double pole of biresidue one along the diagonal and no
other poles. Starting with \(\omega_{0,1}=\Phi\) and
\(\omega_{0,2}=B\), the Eynard--Orantin recursion
\eqref{eq:tr-recursion} determines the differentials \(\omega_{g,n}\).

By applying the Eynard--Orantin recursion
\eqref{eq:tr-recursion} to the mirror curve $C_q$, we obtain the  Eynard--Orantin invariants \(\omega_{g,n}\), which are differential forms on $C^n_q$. When $n=0$, we get the free energy $\check{F}_g$. For each puncture $\alpha$, we will define a certain local coordinate $X_{\mathfrak b,\alpha}$ in Section~\ref{subsec:vertex-comparison}. We define the B-model open potential $\check F_{g,n}(X)$ by taking the local expansion of $\omega_{g,n}$ in $X_{\mathfrak b,\alpha}$ and then taking the anti-derivative. By replacing \(X_{\mathfrak b,\alpha}^d\) by \(p_{\alpha,d}\), we obtain the open potential \(\check F_{g,n}(p)\) (See \eqref{eq:tr-boundary-expansion} and \eqref{eq:tr-power-sums}).
We define the perturbative partition function as
\[
 Z_{\rm TR}(\epsilon,m,p;\hbar)
 =\exp\!\left(\sum_{g,n\geq0}
       \frac{\hbar^{2g-2+n}}{n!}\check F_{g,n}(p)\right).
\]

Let \(w=(w_1,\ldots,w_{\fg})\) be formal variables. Given \(\mu,\nu\in\R^{\fg}\), we will define the nonperturbative partition
function $\mathcal F_{\mu,\nu}(\epsilon,m,p;\hbar;w)$ in Definition~\ref{defn:np-tr}. In Proposition~\ref{prop:np-fourier}, we will show that the nonperturbative partition
function $\mathcal F_{\mu,\nu}(\epsilon,m,p;\hbar;w)$ has the following formal Fourier expansion 
\[
 \mathcal F_{\mu,\nu}(\epsilon,m,p;\hbar;w)
 =\sum_{l\in\Z^{\fg}}e^{2\pi\ii(l+\mu)^T(w+\nu)}
     Z_{\rm TR}(\epsilon+\hbar(l+\mu),m,p;\hbar).
\]

Let \(\widetilde X_\alpha\) be the open flat coordinate of the brane
\(\alpha\) which encodes the winding numbers of the open Gromov--Witten invariants on A-model. Let
\[
 R_\alpha=-\frac{\widetilde X_\alpha}{X_{\mathfrak b,\alpha}},
 \qquad
 C(\epsilon,m;\hbar)=
 \frac{Z_{\rm TR}(\epsilon,m,0;\hbar)}{Z_{\rm vert}(Q(\epsilon,m),0)}.
\]
Under the open mirror map \eqref{eq:multi-geometry-open-shift}, the ratio 
$R_\alpha$ only depends
on the closed string parameters. 

The following theorem identifies the nonperturbative partition with the total partition function.

\begin{thm}[=Theorem~\ref{thm:gz-comparison}]
\label{thm:intro-comparison}
Let
\[
 \epsilon'=\epsilon+\hbar\mu,\qquad
 (\Xi_i')^{-1}=e^{2\pi\ii(w_i+\nu_i)}\eta_i(\epsilon',m;\hbar),
 \quad 1\leq i\leq\fg ,
\]
where $\eta_i$ is defined in \eqref{eq:gz-eta}.
Then
\[
\begin{split}
 \mathcal F_{\mu,\nu}(\epsilon,m,p;\hbar;w)
  ={}&e^{2\pi\ii\mu^T(w+\nu)}C(\epsilon',m;\hbar)\\
    &{}\cdot Z^{\rm total}\bigl(Q(\epsilon',m),
         (R_\alpha(\epsilon',m)^d p_{\alpha,d})_{\alpha\in \mathfrak P,d\ge1};
            \bXi'\bigr).
\end{split}
\]
\end{thm}

Let \(\cX_-\) and \(\cX_+\) be two semi-projective toric Calabi--Yau \(3\)-orbifolds related by a crepant transformation. We assume that they are in adjacent chambers (See Section~\ref{subsec:crepant-polarization} for more details). On B-model side, we have a global family of mirror curves over the B-model moduli space and $\cX_\pm$ correspond to two local charts under mirror symmetry. In general, the corresponding Eynard--Orantin invariants $\omega_{g,n}^\pm$ are not related by analytic continuation. The reason is that in general, the corresponding $A$-cycles $(A_+)_1,\cdots,(A_+)_\fg$ and $(A_-)_1,\cdots,(A_-)_\fg$ are different. Let \(\omega^-=(\omega_i^-)_{i=1}^{\fg}\) be the column vector of the
holomorphic differentials $\omega_i^-,i=1,\cdots,\fg$ on the compactified mirror curve with
\(\oint_{A_j^-}\omega_i^-=2\pi\ii\delta_{ij}\). Then we have 
\[
 B_+(z,z')-B_-(z,z')
 =\frac{1}{2\pi\ii}\omega^-(z')^T\kappa\,\omega^-(z).
\]
Here $\kappa$ is a symmetric matrix defined in \eqref{eq:ctc-kappa}, which is determined by the symplectic transformation between $(A_+)_1,\cdots,(A_+)_\fg,(B_+)_1,\cdots,(B_+)_\fg$ and $(A_-)_1,\cdots,(A_-)_\fg,(B_-)_1,\cdots,(B_-)_\fg$.

Let $\widehat Z^\pm_{\rm GW}(t,p;u)$ denote the normalized partition function of the open Gromov-Witten invariants of $\cX_\pm$. The following theorem relates $\widehat Z_{\rm GW}^{+}$ to $\cF_{0,\nu}^-$.

\begin{thm}[=Theorem~\ref{thm:operator-identification}]
\label{cor:intro-crepant}
Under the open and
closed mirror maps and analytic continuation, we have
\[
 \widehat Z_{\rm GW}^{+}(t,-\ii p;\ii\hbar)
 =\frac{c_\kappa(\mathcal F_{0,\nu}^-(t,p;\hbar;w))}
             {c_\kappa(\mathcal F_{0,\nu}^-(t,0;\hbar;w))},
\]
where the functional \(c_\kappa\) is defined in \eqref{eq:c-kappa-gaussian-functional}.
\end{thm}

If \(\cX_-\) is already a smooth toric Calabi--Yau 3-fold, then by Theorem~\ref{thm:intro-comparison}, we can express the right hand side of Theorem \ref{cor:intro-crepant} in terms of \(Z^{\rm total}\) (See the following corollary). This can be viewed as an orbifold extension of the ADKMV conjecture.

\begin{cor}[=Corollary \ref{cor:charged-c-kappa}, orbifold extension of the ADKMV conjecture]\label{cor:ADKMV}
Under analytic continuation, we have
\begin{equation}
 \widehat Z^+_{\rm GW}(t,-\ii p;\ii\hbar)
 =\frac{c_\kappa\!\left(Z^{\rm total}(Q,\mathcal R p;e^{-\hbar};\bXi(w))\right)}
        {c_\kappa\!\left(Z^{\rm total}(Q,0;e^{-\hbar};\bXi(w))\right)}.
\end{equation}
\end{cor}

\begin{figure}
\begin{center}
\begin{tikzpicture}[x=.98cm,y=.85cm,>=stealth,
 every node/.style={font=\small},
 obj/.style={inner sep=4pt},
 lab/.style={font=\scriptsize,align=center,fill=white,inner sep=2pt},
 arr/.style={->,shorten >=2pt,shorten <=2pt}]
\node[obj] (ogw) at (4,3) {$Z^+_{\mathrm{GW}}$};
\node[obj] (otr) at (8,3) {$Z^+_{\mathrm{TR}}$};
\node[obj] (tv) at (0,0) {$Z_{\mathrm{vert}}$};
\node[obj] (gw) at (4,0) {$Z^-_{\mathrm{GW}}$};
\node[obj] (tr) at (8,0) {$Z^-_{\mathrm{TR}}$};
\node[obj] (total) at (0,-3) {$Z^{\mathrm{total}}$};
\node[obj] (np) at (8,-3) {$\mathcal F^-_{0,\nu}$};
\draw[<->] (ogw)--node[lab,above]{Remodeling theorem}(otr);
\draw[<->] (tv)--node[lab,above]{Topological vertex\\correspondence}(gw);
\draw[<->] (gw)--node[lab,above]{Remodeling theorem}(tr);
\draw[arr] (gw)--node[lab,left]{Crepant transformation\\Section~\ref{subsec:c-kappa}}(ogw);
\draw[arr] (tr)--node[lab,left]{Change of polarization\\Section~\ref{sec:crepant-transformations}}(otr);
\draw[arr] (total)--node[lab,left]{$[\bXi^0]$}(tv);
\draw[arr] (np)--node[lab,left]{Zero Fourier coefficient}(tr);
\draw[<->] (total)--node[lab,above]{Theorem~\ref{thm:gz-comparison} with mirror maps}(np);
\draw[arr] (np.east) .. controls (10.2,-3) and (10.2,3) .. (otr.east);
\node[lab,rotate=90] at (10.2,0)
 {The functional $c_\kappa$\\Theorem~\ref{thm:operator-identification}};
\end{tikzpicture}
\end{center}
\caption{Mentioned topics in the article}
\end{figure}
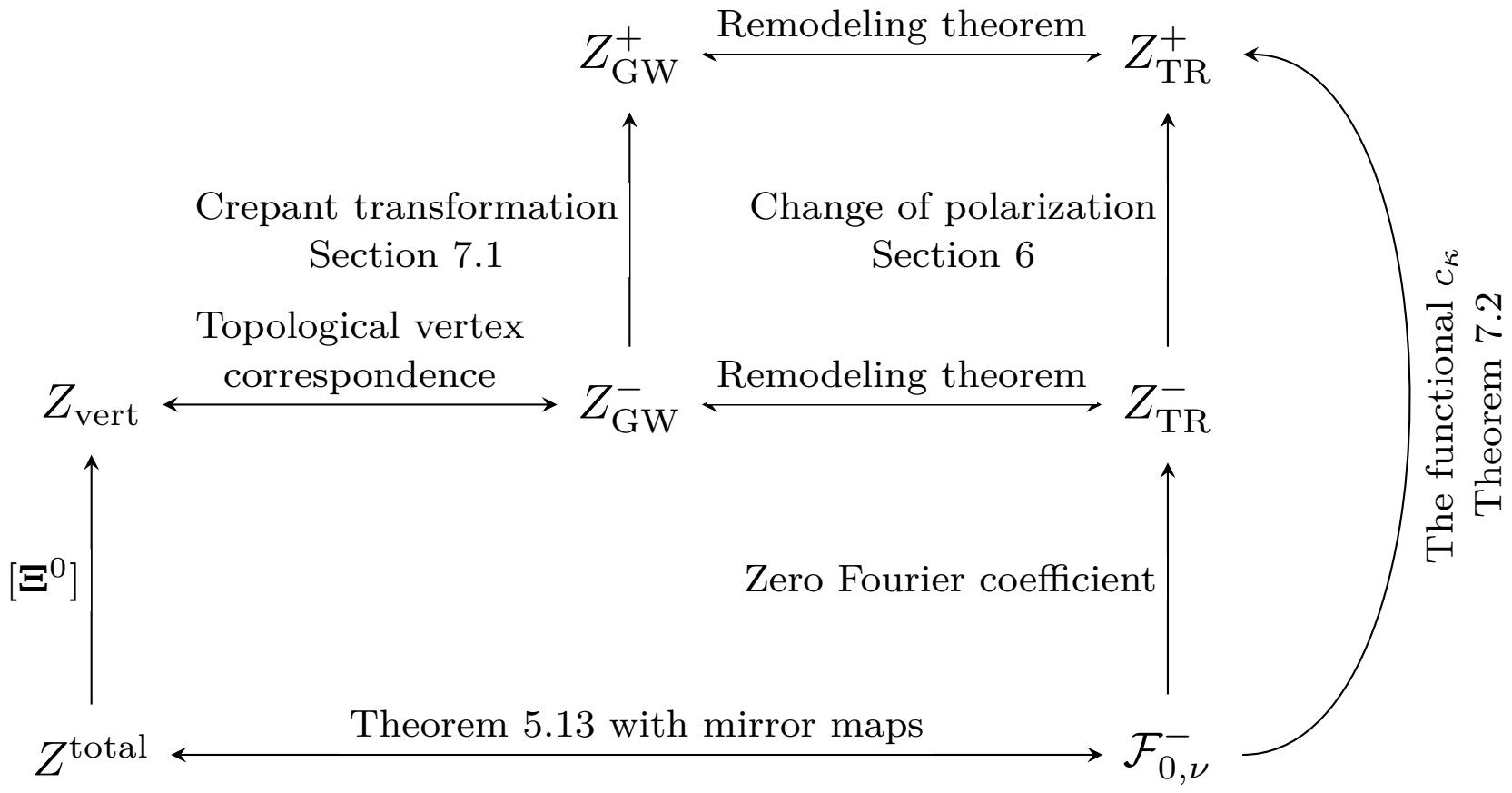

\subsection{Overview of the paper}
\label{subsec:overview}
Section~\ref{sec:toric-geometry} describes the toric graph, the
invariant divisors and curves of the threefold, and the framed Aganagic--Vafa branes.
Section~\ref{sec:fermionic} constructs the charged framed topological vertex,
proves the spanning-tree trace formula, and establishes the
higher-genus flux identity. Section~\ref{sec:gw-ctc} recalls
equivariant Gromov--Witten theory, the toric \(I\)-function, the
\(A\)-period description of the mirror map, and the multi-brane open potential.
Section~\ref{sec:np-tr} introduces nonperturbative topological
recursion, recalls remodeling, and proves the comparison with the
all-flux total partition function. Section~\ref{sec:crepant-transformations}
states the transformation of connected amplitudes on matched open phases.
Section~\ref{sec:differential-operators} derives
the second-order operators and identifies their action on the
nonperturbative partition function and the all-flux total partition function.
Section~\ref{sec:kp-integrability} states the KP integrability of the nonperturbative partition function and
the all-flux total partition function.

\subsection{Statement on the use of AI}
During the preparation of this work, the authors used ChatGPT and Codex to assist with 
mathematical discussions. AI tools were also used to polish the language of the manuscript.
The authors independently verified all mathematical statements and proofs and substantially revised the manuscript.
The authors take responsibility for all results of the paper.

\subsection*{Acknowledgment}
We would like to thank Shuai Guo and Song Yu for useful discussions. The second author is partially supported by NSFC grant No. 12571067 and the Natural Science Foundation of Beijing, China grant No. 1252008.

\section{Toric geometry of Calabi--Yau 3-orbifolds}
\label{sec:toric-geometry}

\subsection{The fan and the toric Calabi--Yau 3-orbifolds}
Let $X$ be a 3-dimensional simplicial toric variety. 
We assume that $X$ is Calabi--Yau, i.e. $K_X\cong \cO_X$, and 
semi-projective, i.e. the affinization map $X\rightarrow X_0:=\Spec(H^0(X,\cO_X))$ 
is projective. Combinatorially, 
let \(N\cong\Z^3\) and let $\Si$ be the finite simplicial fan in $N_\bR:=N\otimes \bR$
associated to $X$. 
The dense algebraic torus acting on \(X\) is \(\bT:=N\otimes \bC^*\), and has cocharacter lattice $N$ and character lattice
\(M=\operatorname{Hom}(N,\Z)\). 
% We set the rays in $\Si$ as $\Si(1)=\{\rho_i\}$.

Let \(\Sigma(d)\), $d=0,1,2,3$, denote the set of \(d\)-dimensional cones in $\Si$. We assume that every cone in $\Si$ is contained in some 3-cone.
We set \(\fp':=|\Sigma(1)|-3\) and list the rays in $\Si$ as $\Si(1)=\{\rho_1,\dots,\rho_{3+\fp'}\}$.
For $i=1,\dots,3+\fp'$, let $b_i\in N$ be the primitive integral generator of the ray $\rho_i$.
The Calabi--Yau condition gives a character \(e_3^\vee\in M\) with
\(\langle e_3^\vee,b_i\rangle=1\) on every ray, where $\langle-,-\rangle$ denotes the natural pairing. Let $N':=\ker (e_3^\vee:N\rightarrow\bZ)$
and $\bT':=N'\otimes\bC^*$ be the Calabi--Yau 2-subtorus of $\bT$, whose character lattice is $M':=\Hom(N',\bZ)$.  

Choose a lattice splitting \(N=N'\oplus\Z\) with this character as
last coordinate. We take a $\bZ$-basis $\{e_1^\vee,e_2^\vee,e_3^\vee\}$ of $M$
and let $\{e_1,e_2,e_3\}$ be the dual $\bZ$-basis of $N$. One writes
\[
 b_i=(v_{i,1},v_{i,2},1),\qquad v_i=(v_{i,1},v_{i,2})\in N'.
\]
Let \(P\) convex hull in $N'_\bR:= N'\otimes \bR$ of all the points $(v_{i,1},v_{i,2})$. 
Then the semi-projectivity of $X$ implies that the support of $\Si$ is the cone over $P\times\{1\}$ in $N_\bR$.

The canonical toric Deligne--Mumford stack \(\cX\) of \(X\) has trivial
generic stabilizer and is a toric Calabi--Yau \(3\)-orbifold
\cite{BCS05,FMN10}. Its canonical stacky fan is
\[
 \bSi^{\rm can}=(N,\Si,(b_1,\ldots,b_{3+\fp'})).
\]
Set \(\fp=|P\cap N'|-3\) and enumerate the remaining lattice points of
\(P\times\{1\}\) as \(b_j=(v_j,1)\), \(4+\fp'\leq j\leq 3+\fp\).
Adjoining these vectors gives the extended stacky fan
\(\bSi^{\rm ext}=(N,\Si,(b_1,\ldots,b_{3+\fp}))\)
\cite{Jia08}. Let
\(\tN=\bigoplus_{j=1}^{3+\fp}\Z\tilde{b}_j\) be the free lattice
on these indices. 
We have a surjective homomorphism
$$
\bigoplus_{j=1}^{3+\fp}\Z\tilde{b}_j
   \xrightarrow{\phi}N\longrightarrow0,\qquad
 \phi(\tilde{b}_j)=b_j .
$$
The extended fan sequence is
\[
 0\longrightarrow\mathbb L\xrightarrow{\psi}\bigoplus_{j=1}^{3+\fp}\Z\tilde{b}_j
   \xrightarrow{\phi}N\longrightarrow0,\qquad
 \phi(\tilde{b}_j)=b_j .
\]
Here \(\psi\) is the inclusion of \(\mathbb L=\ker\phi\cong\Z^{\fp}\),
\[
  \bL = \left\{(l_j)\in\bZ^{3+\fp} | \sum_j l_jv_j=0, \sum_j l_j=0\right\}
\]

For a cone \(\sigma\in\Sigma(d)\), write
\[
 I'_\sigma=\{i\in\{1,\ldots,3+\fp'\}\mid\rho_i\subseteq\sigma\},
 \qquad I_\sigma=\{1,\ldots,3+\fp\}\setminus I'_\sigma .
\]
Since \(\Si\) is simplicial, \(|I'_\sigma|=d\).

\subsection{Lattice points and toric divisors}
For \(\sigma\in\Sigma(d)\), let \(V(\sigma)\subset X\) be the $\bT$-invariant closed subvariety in $X$ with codimension $d$.
Let \(\cV(\sigma)\subset\cX\) denote the corresponding \(\bT\)-invariant
closed substack in $\cX$ with codimension $d$.
For example, the ray \(\rho_i\) through \((v_i,1)\) gives the
invariant prime divisor \(D_i=V(\rho_i)\) on \(X\). 
A side \((v_i,v_j)\) determines the invariant
curve \(l_\tau\) for \(\tau=\operatorname{Cone}(b_i,b_j)\). A
triangle determines the fixed point \(p_\sigma\) of its three-cone
\(\sigma\). 

% If $\Si$ isIn a smooth chart \(l_\tau=D_i\cap D_j\). For an
% internal side it is the compact curve \(C_e\cong\mathbb P^1\) of the
% dual edge \(e\). For a boundary side it is an affine line.

Let \(\cI\) and \(\cB\) be the interior and boundary lattice points of \(P\), respectively. Set
\[
 \cI=\Int(P)\cap N',\qquad \fg=|\Int(P)\cap N'|,\qquad
 \cB=\partial P\cap N',\qquad \fn=|\partial P\cap N'|.
\]
For a smooth toric threefold, $\Si$ is the unimodular triangluation,
the dual graph \(\Gamma\) of the fan $\Si$ 
has one bounded face for each interior lattice point and 
\(b_1(\Gamma)=\fg\). The divisor \(D_i\) is compact precisely when \(v_i\in\cI\).
Number the interior points \(v_1,\ldots,v_{\fg}\) and write \(S_i=D_i\)
for the corresponding compact divisors.

\subsection{Stabilizers and inertia stack}
\label{subsec:inertia-cr}
For a cone \(\sigma\), let \(G_\sigma\) be the stabilizer of a generic
point of \(\cV(\sigma)\) and let \(G_\sigma^*=\Hom(G_\sigma,\C^*)\).
The elements of \(G_\sigma\) are indexed by
\[
 \mathrm{Box}(\sigma)=
 \left\{v\in N:\ v=\sum_{i\in I'_\sigma}c_i(v)b_i,\quad
                    c_i(v)\in[0,1)\cap\Q\right\}.
\]
Set \(c_i(v)=0\) for \(i\in I_\sigma\).

Write \(D_i=\psi^\vee(\tilde b_i^\vee)\in\mathbb L^\vee\) for the restriction of
the \(i\)-th coordinate character to \(\mathbb L\). For \(\sigma\in\Sigma(3)\), set
\[
 \mathbb K_\sigma^\vee=\bigoplus_{i\in I_\sigma}\Z D_i,\qquad
 \widetilde{\mathrm{Nef}}_\sigma=\sum_{i\in I_\sigma}\R_{\geq0}D_i .
\]
Their duals in \(\mathbb L_\Q\) and \(\mathbb L_\R\), respectively, are
\[
\begin{aligned}
 \mathbb K_\sigma
   &=\{\beta\in\mathbb L_\Q:\langle D_i,\beta\rangle\in\Z
                                      \text{ for }i\in I_\sigma\},\\
 \widetilde{\mathrm{NE}}_\sigma
   &=\{\beta\in\mathbb L_\R:\langle D_i,\beta\rangle\geq0
                                      \text{ for }i\in I_\sigma\}.
\end{aligned}
\]
Here $\widetilde{\mathrm{NE}}_\sigma$ is the \emph{extended $\si$-Mori cone}.
The effective degrees in this chart form
\(\mathbb K_{\mathrm{eff},\sigma}=\mathbb K_\sigma\cap\widetilde{\mathrm{NE}}_\sigma\).
Taking unions over the maximal cones gives the extended Mori cone and the degree sets
\[
 \widetilde{\mathrm{NE}}(\cX)=\bigcup_\sigma\widetilde{\mathrm{NE}}_\sigma,\qquad
 \mathbb K=\bigcup_\sigma\mathbb K_\sigma,\qquad
 \mathbb K_{\mathrm{eff}}=\bigcup_\sigma\mathbb K_{\mathrm{eff},\sigma}.
\]
The extended nef cone of $\cX$ is 
\[
 \widetilde{\mathrm{Nef}}(\cX)
 =\bigcap_{\sigma\in\Sigma(3)}\widetilde{\mathrm{Nef}}_\sigma .
\]
For $\si\in\Si(3)$, there is a identification
 \(G_\sigma\cong\mathbb K_\sigma/\mathbb L\) and a bijection $\bK_\si/\bL\rightarrow {\rm Box}(\si)$ given by
\[
v: \bK_\si/\bL\rightarrow {\rm Box}(\si),\qquad
 v(\beta)=\sum_{i\in I'_\sigma}\{-\langle D_i,\beta\rangle\}b_i
         =\sum_{i=1}^{3+\fp}\lceil\langle D_i,\beta\rangle\rceil b_i.
\]
Here, $\{x\}=x-\lfloor x\rfloor$ denotes the fractional part of $x\in\bR$.
In particular, we have $c_i(v(\beta))=\{-\langle D_i,\beta\rangle\}$.
For a face \(\tau\subseteq\sigma\), it identifies
\(G_\tau\subseteq G_\sigma\) with \(\mathrm{Box}(\tau)\).

A point of the inertia stack is a pair \((x,h)\) with \(h\in\Aut(x)\).
Its connected components and their ages are given by
\[
 \mathrm{Box}(\cX)=\bigcup_{\sigma\in\Sigma(3)}\mathrm{Box}(\sigma),\qquad
 \cI\cX=\coprod_{v\in\mathrm{Box}(\cX)}\cX_v,\qquad
 \age(v)=\sum_{i=1}^{3+\fp'}c_i(v)\in\{0,1,2\}.
\]
The component \(\cX_0=\cX\) is the untwisted sector.

\subsection{Equivariant Chen--Ruan cohomology}
\label{subsec:chen-ruan}
The Chen--Ruan cohomology \cite{CR02} of the toric orbifold $\cX$ is
\[
 H^*_{\mathrm{CR}}(\cX;\C)=\bigoplus_{v\in\mathrm{Box}(\cX)}
                  H^{*}(\cX_v;\C)[2\age(v)],
\]
where $[2\age(v)]$ denotes the degree shift by $2\age(v)$.
For $v\in{\rm Box}(\cX)$, let \(\one_v\) denote the unit of $H^*(\cX_v;\C)$.
In particular, let $\one$ be the unit of the untwisted sector.
We have
\begin{align*}
  &\dim_\bC H^0_{\mathrm{CR}}(\cX;\bC)=1,\qquad
 \dim_\bC H^2_{\mathrm{CR}}(\cX;\bC)=\fp=\fg+\fn-3,\\
 &\dim_\bC H^4_{\mathrm{CR}}(\cX;\bC)=\fg,\qquad
 \dim_\bC H^*_{\mathrm{CR}}(\cX;\bC)=1+\fp+\fg=2\fg-2+\fn .
\end{align*}

Let \(\su_1,\su_2\) be the characters induced by \(e_1^\vee,e_2^\vee\) in
\(M'=M/\Z e_3^\vee\). Set
\[
 \Rt\coloneqq H^*_{\bT'}(\mathrm{pt};\C)=\C[\su_1,\su_2],\qquad
 \St\coloneqq\operatorname{Frac}(\Rt)=\C(\su_1,\su_2).
\]
The \(\bT'\)-equivariant Chen--Ruan cohomology of \(\cX\) is
\[
 H^*_{\mathrm{CR},\bT'}(\cX;\C)=\bigoplus_{v\in\mathrm{Box}(\cX)}H^{*}_{\bT'}(\cX_v;\C)[2\age(v)].
\]
The equivariant Poincar\'e pairing is given by
\[
 (a,b)_{\cX,\bT'}=\int_{\cI\cX}a\cup\operatorname{inv}^*b\in\St,
 \qquad \operatorname{inv}(x,h)=(x,h^{-1}),
\]

In the chart \(\cX_\sigma=[\C^3/G_\sigma]\), let \(\sw_{i,\sigma}\in M'_\Q\)
be the tangent weight of the \(i\)-th coordinate axis, \(i\in I'_\sigma\).
For \(h\in G_\sigma\), the \(i\)-th coefficient \(c_i(h)\) of its box element
gives the eigenvalue \(e^{2\pi\ii c_i(h)}\) on this axis.
The sector units form an \(\Rt\)-basis, with product and pairing
\[
\begin{aligned}
 \one_h\star_{\cX_\sigma}\one_{h'}&=\one_{hh'}\prod_{i\in I'_\sigma}
       \sw_{i,\sigma}^{c_i(h)+c_i(h')-c_i(hh')},
  \\
 (\one_h,\one_{h'})_{\cX_\sigma,\bT'}&=\frac{\delta_{hh',1}}
        {|G_\sigma|\displaystyle\prod_{\substack{i\in I'_\sigma\\ c_i(h)=0}}\sw_{i,\sigma}} .
\end{aligned}
\]
Choose compatible roots of the tangent weights in an algebraic closure of \(\St\) and set $\bSt$ the the minimal field extension of $\St$
containing
\[
   \left\{\sw_{i,\sigma}^{c_i(h)} : \sigma\in\Sigma(3),\ i\in I'_\sigma,\ h\in G_\sigma\right\}
   \cup
   \left\{\prod_{i\in I'_\sigma}\sw_{i,\sigma}^{1/2} : \sigma\in\Sigma(3)\right\}.
\]
For \(\gamma\in G_\sigma^*\) with character \(\chi_\gamma\), set
\[
 \bar{\one}_h=\frac{\one_h}{\prod_{i\in I'_\sigma}\sw_{i,\sigma}^{c_i(h)}},
 \qquad
 \bar\phi_\gamma=\frac{1}{|G_\sigma|}
          \sum_{h\in G_\sigma}\chi_\gamma(h^{-1})\bar{\one}_h .
\]
Then \(\bar{\one}_h\star_{\cX_\sigma}\bar{\one}_{h'}=\bar{\one}_{hh'}\).
Character orthogonality gives
\[
 \bar\phi_\gamma\star_{\cX_\sigma}\bar\phi_{\gamma'}
     =\delta_{\gamma,\gamma'}\bar\phi_\gamma,\qquad
 (\bar\phi_\gamma,\bar\phi_{\gamma'})_{\cX_\sigma,\bT'}
     =\frac{\delta_{\gamma,\gamma'}}{|G_\sigma|^2\prod_{i\in I'_\sigma}\sw_{i,\sigma}} .
\]

The open immersions \(\iota_\sigma\colon\cX_\sigma\hookrightarrow\cX\)
give the isomorphism of Frobenius algebras
\[
 \bigoplus_{\sigma\in\Sigma(3)}\iota_\sigma^*\colon
 H^*_{\mathrm{CR},\bT'}(\cX;\C)\otimes_{\Rt}\bSt
 \xrightarrow{\ \sim\ }
 \bigoplus_{\sigma\in\Sigma(3)}
 \left(H^*_{\mathrm{CR},\bT'}(\cX_\sigma;\C)\otimes_{\Rt}\bSt\right).
\]
Let $\star_\cX$ be the product on the Chen-Ruan cohomology $H^*_{\mathrm{CR},\bT'}(\cX;\C)\otimes_{\Rt}\St$.
With these operations,
\[
 \left(H^*_{\mathrm{CR},\bT'}(\cX;\C)\otimes_{\Rt}\St,\ \star_{\cX},\ (-,-)_{\cX,\bT'}\right)
\]
is a Frobenius algebra over \(\St\).
For
\(\boldsymbol\sigma=(\sigma,\gamma)\) in
\(I_\Sigma=\{(\sigma,\gamma):\sigma\in\Sigma(3),\ \gamma\in G_\sigma^*\}\),
let \(\phi_{\boldsymbol\sigma}\) restrict to \(\bar\phi_\gamma\) on \(\cX_\sigma\)
and to zero on the other maximal charts. Set
\[
 \Delta^{\boldsymbol\sigma}=|G_\sigma|^2\prod_{i\in I'_\sigma}\sw_{i,\sigma},
 \qquad
 \hat\phi_{\boldsymbol\sigma}=\sqrt{\Delta^{\boldsymbol\sigma}}\,\phi_{\boldsymbol\sigma}.
\]
The canonical basis $\{\phi_{\boldsymbol\sigma}\}_{\bsi\in I_\Si}$ and the normalized canonical basis $\{\hat{\phi}_{\boldsymbol\sigma}\}_{\bsi\in I_\Si}$ satisfy
\[
\begin{aligned}
 \phi_{\boldsymbol\sigma}\star_{\cX}\phi_{\boldsymbol\sigma'}
 &=\delta_{\boldsymbol\sigma,\boldsymbol\sigma'}\phi_{\boldsymbol\sigma},&
 (\phi_{\boldsymbol\sigma},\phi_{\boldsymbol\sigma'})_{\cX,\bT'}
 &=\frac{\delta_{\boldsymbol\sigma,\boldsymbol\sigma'}}{\Delta^{\boldsymbol\sigma}},\\
 \hat\phi_{\boldsymbol\sigma}\star_{\cX}\hat\phi_{\boldsymbol\sigma'}
 &=\delta_{\boldsymbol\sigma,\boldsymbol\sigma'}\sqrt{\Delta^{\boldsymbol\sigma}}\,
   \hat\phi_{\boldsymbol\sigma},&
 (\hat\phi_{\boldsymbol\sigma},\hat\phi_{\boldsymbol\sigma'})_{\cX,\bT'}
 &=\delta_{\boldsymbol\sigma,\boldsymbol\sigma'} .
\end{aligned}
\]

\subsection{Flags and coordinates}\label{sec:2.5}
A flag in $\Si$ is a pair of cones \(\f=(\tau,\sigma)\) where
\(\tau\in\Sigma(2)\), \(\sigma\in\Sigma(3)\) and $\tau\subset\si$.
It corresponds to the inclusion of the $\bT$-fixed point $\fp_\si:=\cV(\si)$ (resp. $p_\si:=V(\si)$)
in the $\bT$-invariant line $\fl_\tau:=\cV(\tau)$ (resp. $l_\tau:=V(\tau)$) in $\cX$ (resp. $X$).
Let \(G_\tau\) be the
generic stabilizer on the invariant curve \(\fl_\tau\), and let \(G_\sigma\)
be the stabilizer at \(\fp_\sigma\).
The stabilizer groups fit into a short exact sequence
$$
  1\rightarrow G_\tau\rightarrow G_\si \rightarrow \bmu_{\fr_{(\tau,\si)}}\rightarrow1
$$
where \(G_\tau\) is a cyclic subgroup of order $\fm_\tau:= |G_\tau|$ and the quotient is a cyclic group of order $\fr_{\f} := \frac{|G_\si|}{|G_\tau|}$.
Let $F(\Si)$ denote the set of flags in $\Si$.

A flag $\f=(\tau,\si)$ determines an ordered triple of indices $(i_1=i_1^{\f}, i_2=i_2^\f, i_3= i_3^\f)$
in $\{1,\ldots,3+\fp'\}$.
They are characterized by 
\(I'_\sigma=\{i_1,i_2,i_3\}\) and \(I'_\tau=\{i_2,i_3\}\). Let $b_{i_1},b_{i_2},b_{i_3}$ be vertices of a triangle (corresponding to $\si$) in $P\times\{1\}$ 
in the counterclockwise order, the ray generators have the form
\[
 b_{i_1}=\fr_{\f}e_1^{\f}-\fs_{\f}e_2^{\f}
          +e_3^{\f},\qquad
 b_{i_2}=\fm_\tau e_2^{\f}+e_3^{\f},\qquad
 b_{i_3}=e_3^{\f},
 \qquad 0\le \fs_{\f}<\fr_{\f}.
\]
Let \(\{e_1^{\f \vee},e_2^{\f \vee},e_3^\vee\}\) denote the dual $\bZ$-basis of $M$.
Let $\su_1^{\f}, \su_2^{\f} \in M'$
denote the characters of $\bT'$ corresponding to the images of
$e_1^{\f\vee}, e_2^{\f\vee}$ under the projection
$M \to M'$. For $j=1,2,3$, let
$\sw_{\f,j} \in M'_{\mathbb{Q}}$ denote the tangent
$\bT'$-weight at $\fp_\sigma$ along the
$\bT$-invariant line corresponding to the two-dimensional cone
whose index set is $\{i_1,i_2,i_3\} \setminus \{i_j\}$. We have
\[
\begin{aligned}
\sw_{\f,1}
  &= \frac{1}{\fr_{\f}}\,\su_1^{\f}, \qquad
\sw_{\f,2}
  &= \frac{\fs_{\f}}
          {\fr_{\f}\fm_\tau}\,
     \su_1^{\f}
   + \frac{1}{\fm_\tau}\,\su_2^{\f}, \qquad
\sw_{\f,3}
  &= -\frac{\fs_{\f}+\fm_\tau}
           {\fr_{\f}\fm_\tau}\,
      \su_1^{\f}
   - \frac{1}{\fm_\tau}\,\su_2^{\f}.
\end{aligned}
\]

Let \(\Sigma(2)_c\) be the set of two-cones with compact \(\fl_\tau\).
An inner two-cone \(\tau\in\Sigma(2)_c\) has two flags
\(\f_\pm=(\tau,\sigma_\pm)\). An outer two-cone has a unique flag
\(\f=(\tau,\sigma)\).

\subsection{Aganagic--Vafa branes}
\label{subsec:toric-branes}
Let \(G_{\R}=\mathbb L\otimes U(1)\) act on \(\C^{3+\fp}\) through the
inclusion of lattices in the extended fan sequence. Let
\(\widetilde\mu\) be its moment map and take \(\zeta\) in the extended
K\"ahler cone, so that \(\cX\cong[\widetilde\mu^{-1}(\zeta)/G_{\R}]\).
For \(\tau\in\Sigma(2)\), let \(\cL_\tau\) be an
\emph{Aganagic--Vafa Lagrangian suborbifold} of \(\cX\) such that the unique $\bT$-invariant line it intersects is $\fl_\tau$.
It has the form \(\cL_\tau\cong[\widetilde L_\tau/G_{\R}]\), where
\[
 \widetilde L_\tau=\widetilde\mu^{-1}(\zeta)\cap
 \left\{
  \sum_{i=1}^{3+\fp}l_i^1|Z_i|^2=c_1,\quad
  \sum_{i=1}^{3+\fp}l_i^2|Z_i|^2=c_2,\quad
  \sum_{i=1}^{3+\fp}\arg(Z_i)=c_3
 \right\}
\]
for \(l^1,l^2\in\Z^{3+\fp}\) with
\(\sum_{i=1}^{3+\fp}l_i^1=\sum_{i=1}^{3+\fp}l_i^2=0\).
The constants \(c_1,c_2,c_3\in\R\) are chosen so that the image of
\(\cL_\tau\) under the moment map for the compact torus \(\bT'_{\R}\)
is a point in the interior of the edge corresponding to \(\tau\) in
the toric graph of \(\cX\).
When \(\tau\in\Sigma(2)_c\), we call \(\cL_\tau\) an \emph{inner brane}
and use the two reference flags \(\f_\pm=(\tau,\si_\pm)\).
When \(\tau\notin\Sigma(2)_c\), we call \(\cL_\tau\) an \emph{outer brane}
and use its unique reference flag \(\f=(\tau,\si)\). We write
\[
 \cL=\bigsqcup_{\tau\in\Sigma(2)}\cL_\tau
\]
whose coarse moduli space is $L=\sqcup_{\tau\in\Si(2)}L_\tau\subset X$.

For \(\f=(\tau,\sigma)\in F(\Sigma)\), let \(\alpha_{\f}\)
be the disk in \(l_\tau\) bounded by \(L_\tau\)
and centered at \(p_\sigma\). When \(\tau\in\Sigma(2)_c\) is inner, we have the relation
\[
 [\alpha_{\f_+}]+[\alpha_{\f_-}]=[l_\tau]
 \qquad\text{in } H_2(X,L;\Z).
\]
Denote \(\sim\) for these relations, we have
\[
 H_2(X,L;\Z)\cong
 \left(H_2(X;\Z)\oplus
 \bigoplus_{\f\in F(\Sigma)}\Z[\alpha_{\f}]\right)
 \big/\sim.
\]
Similarly, the semigroups \(E(\cX)\) and \(E(\cX,\cL)\) of effective
curve classes are related by
\[
 E(\cX,\cL)\cong
 \left(E(\cX)\oplus
 \bigoplus_{\f\in F(\Sigma)}\Z_{\ge0}[\alpha_{\f}]\right)
 \big/\sim.
\]

For \(\tau\in\Sigma(2)\), the orbifold fundamental group is
\(\pi_1(\cL_\tau)\cong\Z\times G_\tau\). Flat \(U(1)\)-connections
\(\nabla\) on \(\cL_\tau\) are parametrized by
\[
 \Hom(\pi_1(\cL_\tau),U(1))\cong U(1)\times G_\tau^*,\qquad
 G_\tau^*=\Hom(G_\tau,U(1)).
\]
If the second component is \(\eta\in G_\tau^*\), we say that
\(\nabla\) is \emph{of type} \(\eta\). A brane with a flat
\(U(1)\)-connection of a specified type determines an \emph{open phase}
indexed by the set
\[
 J_\Sigma=\{\boldsymbol\eta=(\tau,\eta)\mid
       \tau\in\Sigma(2),\ \eta\in G_\tau^*\}.
\]
For \(\boldsymbol\eta\in J_\Sigma\), we use \(\cL_{\boldsymbol\eta}\)
for the pair \((\cL_\tau,\nabla)\) with \(\nabla\) of type \(\eta\).

\subsection{Framing}\label{subsec:common-framing}
Fix an outer reference flag \(\f_0=(\tau_0,\sigma_0)\) and
use its basis \(e_1,e_2\) of \(N'\) and dual basis \(\su_1,\su_2\) of
\(M'\). The flag bases are related by
\[
 \begin{aligned}
 e_1^{\f}&=a_{\f}e_1+b_{\f}e_2,&
 e_2^{\f}&=c_{\f}e_1+d_{\f}e_2,\\
 \su_1^{\f}&=d_{\f}\su_1-c_{\f}\su_2,&
 \su_2^{\f}&=-b_{\f}\su_1+a_{\f}\su_2 ,
 \end{aligned}
 \qquad a_{\f}d_{\f}-b_{\f}c_{\f}=1 .
\]
At the two flags of an inner two-cone,
\(\su_1^{\f_+}+\su_1^{\f_-}=0\), since the order of the two
rays in \(\tau\) reverses. Thus
\begin{equation}\label{eq:inner-flag-basis}
 c_{\f_+}+c_{\f_-}
 =d_{\f_+}+d_{\f_-}=0 .
\end{equation}

The boundary condition includes a uniform choice of \emph{framing}
for the Aganagic--Vafa branes \(\{\cL_\tau\}_{\tau\in\Sigma(2)}\).
Choose \(\mathsf{f}=\mathsf{b}/\mathsf{a}\in\Q\), where \(\mathsf{a},\mathsf{b}\in\Z\) are coprime and \(\mathsf{a}>0\).
This determines the one-dimensional \emph{framing subtorus}
\[
 \bT_{\mathsf{f}}=\ker(\mathsf{a}\su_2-\mathsf{b}\su_1)\subset\bT' .
\]
Its character lattice is \(M_{\mathsf{f}}=\Hom(\bT_{\mathsf{f}},\C^*)\cong\Z\su\), where
the generator dual to \(\su\) maps to the primitive cocharacter
\(\mathsf{v}_{\mathsf{f}}=\mathsf{a}e_1+\mathsf{b}e_2\in N'\). The restriction of weights is
\[
 \left.\vphantom{\su}\cdot\right|_{\bT_{\mathsf{f}}}
 =\langle -,\mathsf{v}_{\mathsf{f}}\rangle\su\colon M'\longrightarrow M_{\mathsf{f}},\qquad
 \su_1\longmapsto \mathsf{a}\su,\quad \su_2\longmapsto \mathsf{b}\su.
\]
For a flag \(\f=(\tau,\sigma)\in F(\Sigma)\) we have
\[
 \su_1^{\f}|_{\bT_{\mathsf{f}}}=(\mathsf{a}d_{\f}-\mathsf{b}c_{\f})\su,\qquad
 \su_2^{\f}|_{\bT_{\mathsf{f}}}=(-\mathsf{a}b_{\f}+\mathsf{b}a_{\f})\su.
\]
In the flag basis the primitive cocharacter is
\(\mathsf{v}_{\mathsf{f}}
=\mathsf{a}_{\f}e_1^{\f}+\mathsf{b}_{\f}e_2^{\f}\), with coprime coordinates
\[
 \begin{aligned}
 \mathsf{a}_{\f}&=\mathsf{a}d_{\f}-\mathsf{b}c_{\f}
                 =\langle \su_1^{\f},\mathsf{v}_{\mathsf{f}}\rangle,\\
 \mathsf{b}_{\f}&=-\mathsf{a}b_{\f}+\mathsf{b}a_{\f}
                 =\langle \su_2^{\f},\mathsf{v}_{\mathsf{f}}\rangle .
 \end{aligned}
\]

\begin{assumption}\label{ass:generic-common-framing}
Choose \(\mathsf{f}\in\Q\) generically so that \(\mathsf{a}_{\f}\ne0\) for every
flag \(\f\in F(\Sigma)\).
\end{assumption}

This means that
\[
 \sw_{\f,1}\big|_{\bT_{\mathsf{f}}}
 =\frac{1}{\fr_{\f}}\su_1^{\f}\big|_{\bT_{\mathsf{f}}}
 =\frac{\mathsf{a}_{\f}}{\fr_{\f}}\su\ne0 .
\]

\begin{defn}
The \emph{framing} of a flag \(\f\in F(\Sigma)\) is
\[
 \mathsf{f}_{\f}
 =\left.\frac{\su_2^{\f}}{\su_1^{\f}}\right|_{\bT_{\mathsf{f}}}
 =\frac{\mathsf{b}_{\f}}{\mathsf{a}_{\f}}\in\Q .
\]
\end{defn}

\begin{defn}
The \emph{sign function}
\(\operatorname{sgn}\colon F(\Sigma)\longrightarrow\{\pm1\}\)
assigns to each flag \(\f\) the sign of \(\mathsf{a}_{\f}\).
\end{defn}

\begin{figure}[H]
\centering
    \begin{tikzpicture}[scale=0.8]
        \draw (0,0) -- (1,0) -- (2,0.5);
        \draw (0,-1) -- (1,0);
        \node[above] at (0.5,0){$\tau_0$};
        \node[left] at (0,0){$1$};
        \node[left] at (0,-1){$-2$};
        \node[right] at (2,0.5){$-\frac{1}{2}$};
        \node at (1,0){$\bullet$};

        \draw (4,0) -- (5,0) -- (6,0.33);
        \draw (4,-0.5) -- (5,0);
        \node[above] at (4.5,0){$\tau_0$};
        \node[left] at (4,0){$2$};
        \node[left,below] at (4,-0.5){$-\frac{3}{2}$};
        \node[right] at (6,0.33){$-\frac{1}{3}$};
        \node at (5,0){$\bullet$};

        \draw (9,-0.5) -- (10,-0.5) -- (12,0.5) -- (13,0.5);
        \draw (9,-1.5) -- (10,-0.5);
        \draw (12,0.5) -- (13,1.5);
        \node at (10,-0.5){$\bullet$};
        \node at (12,0.5){$\bullet$};
        \node[above] at (9.5,-0.5){$\tau_0$};
        \node[left] at (9,-0.5){$1$};
        \node[left] at (9,-1.5){$-2$};
        \node[right] at (13,0.5){$1$};
        \node[right] at (13,1.5){$-2$};

        \node[below] at (11,0){$-\frac{1}{2}$};

    \end{tikzpicture}
\caption{Two choices of framings for \(\C^3\) and one for the
resolved conifold. The framing for each two-cone is marked on its
edge, and the top-left edge is the reference cone \(\tau_0\).
The denominators of the framings give the integers \(\mathsf{a}_\tau\).
Half-edges pointing to the left have positive sign, and those
pointing to the right have negative sign.
}
\label{fig:common-framing}
\end{figure}
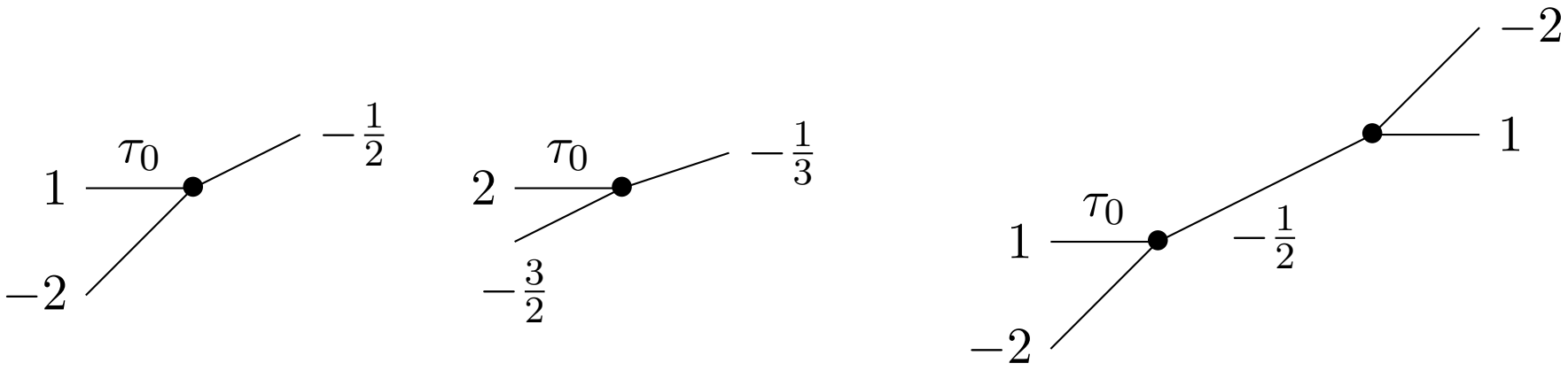

By construction, \(\mathsf{f}_{\f_0}=\mathsf{f}\) and
\(\operatorname{sgn}(\f_0)=+1\). For \(\tau\in\Sigma(2)\) set
\[
 \mathsf{a}_\tau=\operatorname{sgn}(\f)\,\mathsf{a}_{\f}=|\mathsf{a}_{\f}|
\]
for a flag \(\f=(\tau,\sigma)\). The flag is unique for an
outer two-cone. For an inner two-cone, \eqref{eq:inner-flag-basis}
gives \(\mathsf{a}_{\f_+}=-\mathsf{a}_{\f_-}\), so both choices give the
same \(\mathsf{a}_\tau\). Label the two flags by
\(\operatorname{sgn}(\f_\pm)=\pm1\).
Figure~\ref{fig:common-framing} gives examples for \(\C^3\) and the
resolved conifold.

\section{The all-flux total partition function}
\label{sec:fermionic}
In \cite{WYZ25}, Wang, Yang, and Zhou introduced the total partition function for a toric Calabi--Yau threefold $X$ by the fermionic flux formula of topological vertex,
and they explicitly compute the total partition function for $X$ with one-loop toric diagram.
In this section, we extend \cite{WYZ25}'s result for all toric Calabi--Yau threefolds.

\subsection{Charged Fock space}
\begin{notation}[Partitions and charged Fock space]
\label{defn:fock}
A partition is a nonincreasing sequence of nonnegative integers
\(\lambda=(\lambda_1,\lambda_2,\ldots)\) with finite sum
\(|\lambda|=\sum_j\lambda_j\); its length \(\ell(\lambda)\) is the
number of positive parts. Write \(\lambda^\transpose\) for its transpose and
\[
\kappa_\lambda=\sum_{j\geq1}\lambda_j(\lambda_j-2j+1),
\qquad
\rho_j=-j+\tfrac12.
\]
Let \(\mathscr P\) be the set of partitions, including the empty partition.
For power sums \(p=(p_1,p_2,\ldots)\), the complete symmetric
functions \(h_j(p)\) and skew Schur functions are defined by
\[
\sum_{j\geq0}h_j(p)z^j=\exp\left(\sum_{k\geq1}\frac{p_kz^k}{k}\right),
\qquad
s_{\lambda/\nu}(p)=\det\bigl(h_{\lambda_i-\nu_j-i+j}(p)\bigr)_{i,j=1}^{N},
\]
where \(N\geq\max(\ell(\lambda),\ell(\nu))\), \(h_j=0\) for
\(j<0\), and \(s_\lambda=s_{\lambda/\varnothing}\).
For an alphabet \(\mathbf{x}=(x_1,x_2,\ldots)\), set \(p_k(\mathbf{x})=\sum_jx_j^k\).
The charged Fock space has the decomposition
\[
\F=\bigoplus_{s\in\Z}\F^{(s)},\qquad
\F^{(s)}=\operatorname{span}\{\ket{\lambda,s}:\lambda\in\mathscr P\}.
\]
Let \(\underline{r}\) denote the one-particle basis vector indexed by
\(r\in\Z+\tfrac12\). The basis vector of charge \(s\) indexed by \(\lambda\)
is the semi-infinite wedge
\[
\ket{\lambda,s}
=\underline{\lambda_1+s-\tfrac12}\wedge
 \underline{\lambda_2+s-\tfrac32}\wedge
 \underline{\lambda_3+s-\tfrac52}\wedge\cdots .
\]
The factors are ordered by decreasing index, and their indices form the Maya set
\[
M(\lambda,s)=\{\lambda_j+s-j+\tfrac12:j\geq1\}.
\]
For \(j>\ell(\lambda)\), the \(j\)-th factor is \(\underline{s-j+\tfrac12}\),
as in the charge-\(s\) vacuum \(\ket{\varnothing,s}\).

The free fermions \(\psi_r,\psi_r^*\), \(r\in\Z+\tfrac12\), are a family of operators 
satisfying the following relations:
\[
 \{\psi_r,\psi_t\}=\{\psi_r^*,\psi_t^*\}=0,\qquad
 \{\psi_r,\psi_t^*\}=\delta_{r+t,0}\,\mathrm{id},
\]
where the bracket is defined by \(\{A,B\}=AB+BA\).
These fermions generate a Clifford algebra acting on the fermionic Fock space $\cF$ by:
$$
  \psi_r|\lambda,s\rangle = \underline{-r}\wedge|\lambda,s\rangle,
$$
and
\[
\psi_r^*\ket{\lambda,s}
=
\begin{cases}
(-1)^{j-1}\,
\underline{r_1}\wedge\cdots\wedge
\widehat{\underline{r_j}}\wedge\cdots,
& \text{if } r_j=r \text{ for some } j,\\
0, & \text{otherwise}.
\end{cases}
\]
where \(r_j=\lambda_j+s-j+\tfrac12\).

We define the operators on Fock space as
\begin{align}
C_F\ket{\lambda,s}&=s\ket{\lambda,s},\nonumber\\
L_F\ket{\lambda,s}&=(|\lambda|+s^2/2)\ket{\lambda,s},\nonumber\\
K_F\ket{\lambda,s}
&=\left(\kappa_\lambda+2s|\lambda|
+\frac{s(4s^2-1)}{12}\right)\ket{\lambda,s},\label{eq:fock-spectrum}\\
R\ket{\lambda,s}&=\ket{\lambda,s+1}.\nonumber
\end{align}
Let $\alpha_n$ be the following operator on $\cF$ 
\[
 \alpha_n=\sum_{k\in\Z+\frac12}:\!\psi_{-k}\psi^*_{k+n}\!:,
 \qquad n\in\Z.
\]
Here $:\psi_{-k}\psi^*_{k+n}:$ denotes the normal-ordered product of Fermions:
$$
    :\phi_{r_1}\phi_{r_2}\dots \phi_{r_n}: = (-1)^\si \phi_{r_{\si(1)}}\phi_{r_{\si(2)}}\dots\phi_{r_{\si(n)}},
$$
where $\phi_k$ is either $\psi_k$ or $\psi_k^*$, and $\si\in S_n$ is a permutation such that $r_{\si(1)}\leq\dots\leq r_{\si(n)}$.
The operators $\{\alpha_n\}_{n\in\bZ}$ are called the bosons.
In these conventions \(\alpha_0=C_F\) and
\([\alpha_m,\alpha_n]=m\delta_{m+n,0}\,\mathrm{id}\).

The boson--fermion correspondence \cite{DJKM81}
is the linear isomorphism
\[
 \F\xrightarrow{\ \sim\ }\C[p_1,p_2,\ldots][[w,w^{-1}]],
 \qquad \ket{{\bf a}}\in\cF^{(m)}\longmapsto w^m\cdot \bra{\emptyset,m}e^{\sum_{n=1}^\infty\frac{p_n}{n}\alpha_n} \ket{{\bf a}}.
\]
Here \(w\) records the charge, and the zero-charge space \(\F^{(0)}\)
corresponds to \(\C[p_1,p_2,\ldots]\).

In the bosonic realization,
\[
\alpha_{-n}=p_n,\qquad
\alpha_n=n\frac{\partial}{\partial p_n},\qquad
\Gamma_\pm(z)=
\exp\left(\sum_{n\geq1}\frac{z^n\alpha_{\pm n}}n\right).
\]
For an alphabet \(\mathbf{x}\), replace \(z^n\) by \(p_n(\mathbf{x})\) to define
\(\Gamma_\pm(\mathbf{x})\). External power sums are \(p_{\alpha,k}\), and their Schur times are \(p_{\alpha,k}/k\).
\end{notation}

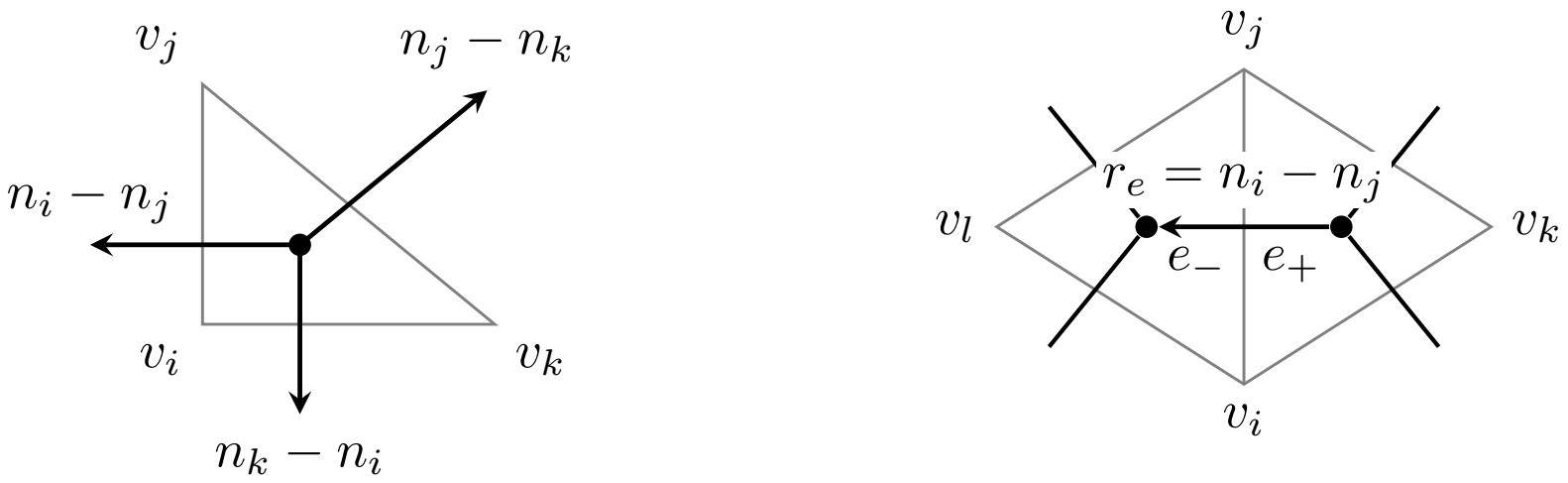
\begin{figure}[H]
\centering
\begin{tikzpicture}[font=\small]
\begin{scope}[xshift=-3.15cm]
\coordinate (i) at (-.80,-.65); \coordinate (j) at (-.80,.95);
\coordinate (k) at (1.15,-.65);
\draw[lattice] (k)--(j)--(i)--cycle;
\node[below left] at (i) {$v_i$}; \node[above left] at (j) {$v_j$};
\node[below right] at (k) {$v_k$};
\node[vertex] at (-.15,-.12) {};
\draw[dual] (-.15,-.12)--(-1.55,-.12) node[above] {$n_i-n_j$};
\draw[dual] (-.15,-.12)--(-.15,-1.25) node[below] {$n_k-n_i$};
\draw[dual] (-.15,-.12)--(1.10,.91) node[above] {$n_j-n_k$};
\node at (0,-1.95) {(a) A triangle and its dual flags};
\end{scope}
\begin{scope}[xshift=3.0cm]
\coordinate (i) at (0,-1.05); \coordinate (j) at (0,1.05);
\coordinate (k) at (1.65,0); \coordinate (l) at (-1.65,0);
\draw[lattice] (i)--(k)--(j)--(l)--cycle;
\draw[lattice] (i)--(j);
\node[below] at (i) {$v_i$}; \node[above] at (j) {$v_j$};
\node[right] at (k) {$v_k$}; \node[left] at (l) {$v_l$};
\node[vertex] (p) at (.65,0) {};
\node[vertex] (m) at (-.65,0) {};
\draw[dual] (p)--(m);
\draw[web] (p)--(1.3,.8) (p)--(1.3,-.8);
\draw[web] (m)--(-1.3,.8) (m)--(-1.3,-.8);
\node[below left] at (p) {$e_+$};
\node[below right] at (m) {$e_-$};
\node[above,fill=white,inner sep=1pt] at (0,.12) {$r_e=n_i-n_j$};
\node at (0,-1.95) {(b) The wall $(v_i,v_j)$ and the oriented edge $e$};
\end{scope}
\end{tikzpicture}
\caption{The charges on the toric diagram.}
\label{fig:toric-flags}
\end{figure}

\begin{setup}[Graphs, heights, and orders]
\label{defn:graph}
Let \(\Gamma\) be a finite, connected, and trivalent graph, which is the toric diagram of a smooth toric Calabi--Yau threefold. Write
\(V\), \(E\), and \(L\) for its vertices, internal edges, and
external flags. A flag is an incident half-edge; each internal edge
pairs two flags, and an external flag is unpaired. Each vertex has
numbered cyclic flags \(1,2,3\). Internal edges are oriented as \(e=(e_+,e_-)\). 
% Fix a vertex-first total flag order \(O_v\) and a paired order \(O_p\), consisting of oriented edge pairs followed by external flags.

Assign an integer charge \(s_\sigma\) to each flag \(\sigma\), satisfying
\begin{itemize}
  \item The sum of charges from three flags at a vertex is zero.
  \item The two charges of an internal edge are opposite.
  \item The charge of every external flag is zero.
\end{itemize}
Let \(r_e=s_{e_+}\) and write \(\mathcal M\) for the lattice of such
assignments. Its rank is \(\fg=|E|-|V|+1\). 

In the triangulated
polygon \(P\subset N'_{\mathbb R}\), with \(N'\cong\mathbb Z^2\),
let \(\mathcal I=\Int(P)\cap N'\) and \(\mathcal B=\partial P\cap N'\).
Write \(v_i=(v_{i,1},v_{i,2})\) for the lattice points of \(P\). A height is an integer function on these points
which vanishes on \(\mathcal B\). Denote by \(n_i\) its value at \(v_i\).
We could assign
the charges on the dual graph of \(v_k,v_j,v_i\) as (see Figure \ref{fig:toric-flags})
\[
 (n_i-n_j,\ n_k-n_i,\ n_j-n_k).
\]
Let \(c_i\) be the basis obtained from the height equal
to one at \(v_i\) and zero elsewhere. The $c_i$'s give 
\(\mathcal M=\bigoplus_{i=1}^{\fg}\mathbb Z c_i\). Moreover, $c_i$ could be viewed as the $i$-th primitive loop in the toric diagram $\Ga$.
Hence, $\cM$ is also identified with $H_1(\Ga;\bZ)$ and its element is called flow on $\Ga$.

The ray generated by \(b_i=(v_i,1)=(v_{i,1},v_{i,2},1)\) defines a torus-invariant
divisor \(D_i\). Number the interior points \(v_1,\ldots,v_{\fg}\)
and set \(S_i=D_i\) on these points. They are the compact toric
divisors. 
Write \(\bn=\sum_{i=1}^{\fg}n_i c_i\) for an integral flow.
In matrix products, \(\bn\) denotes its coordinate column
\((n_1,\ldots,n_{\fg})^{\transpose}\) in the basis \((c_i)_{i=1}^{\fg}\).
The associated compactly supported divisor is
\[
D_{\bn}:=\sum_{j=1}^{\fg} n_jS_j.
\]
At an internal wall \((v_i,v_j)\),
write the triangles incident to \(e_+\) and \(e_-\) in counterclockwise
order as \((v_k,v_j,v_i)\) and \((v_l,v_i,v_j)\), respectively.
The shared side runs from \(v_j\) to \(v_i\) in the plus triangle and
from \(v_i\) to \(v_j\) in the minus triangle. Hence
\[
 s_{e_+}=n_i-n_j=r_e,\qquad s_{e_-}=n_j-n_i=-r_e.
\]
Write the wall relation and edge framing as
\begin{equation}
\label{eq:wall-relation}
b_k+b_l+\alpha_e b_i+\beta_eb_j=0,\qquad \alpha_e + \beta_e=-2,\qquad f_e = -\alpha_e-1.
\end{equation}
The wall corresponds to the compact invariant curve
\(C_e=D_i\cap D_j\cong\mathbb P^1\). The wall coefficients give
\[
D_i\cdot C_e=\alpha_e,\qquad D_j\cdot C_e=\beta_e,\qquad
N_{C_e/X}\cong
\mathcal O_{\mathbb P^1}(\alpha_e)\oplus
\mathcal O_{\mathbb P^1}(\beta_e).
\]
Indeed, the two toric divisors meet transversely along \(C_e\), so its
normal bundle is the sum of their restricted line bundles. 
The integer \(f_e\) is the edge framing. It records the ordered normal degrees as
\((\alpha_e,\beta_e)=(-f_e-1,f_e-1)\).
Figure~\ref{fig:toric-flags} fixes the local orientation conventions.

\end{setup}

\begin{figure}[H]
\centering
\begin{tikzpicture}[font=\small]
\begin{scope}[xshift=-3.3cm]
\coordinate (v0) at (0,0);
\coordinate (v1) at (1.55,-.9);
\coordinate (v2) at (0,1.8);
\coordinate (v3) at (-1.55,-.9);
\draw[lattice] (v1)--(v2)--(v3)--cycle;
\draw[lattice] (v0)--(v1) (v0)--(v2) (v0)--(v3);
\foreach \point in {v0,v1,v2,v3} \node[vertex] at (\point) {};
\node[right] at (v1) {$v_1$};
\node[above] at (v2) {$v_2$};
\node[left] at (v3) {$v_3$};
\node[above right] at (v0) {$v_0$};
\node at (0,-1.35) {$n_0=n,\quad n_1=n_2=n_3=0$};
\node at (0,-1.85) {The triangulated polygon $P$};
\end{scope}
\node at (0,.15) {$\longrightarrow$};
\begin{scope}[xshift=3.3cm]
\node[vertex] (a) at (-1,.65) {};
\node[vertex] (b) at (1,.65) {};
\node[vertex] (c) at (0,-1.05) {};
\draw[dual] (b)--(a) node[midway,above] {$C_e,\ r_e=n$};
\draw[dual] (c)--(b);
\draw[dual] (a)--(c);
\draw[web] (a)--(-1.65,1.25) (b)--(1.65,1.25)
  (c)--(0,-1.55);
\node at (0,.12) {$S\cong\mathbb P^2$};
\node at (0,-1.85) {The toric diagram $\Gamma$: $\bn=nc_1$};
\end{scope}
\end{tikzpicture}
\caption{Local $\mathbb P^2$. The interior lattice point $v_0$
corresponds to the compact divisor $S$, represented by the
bounded face of the toric diagram. The three internal edges represent the
coordinate lines in $S$; the arrows specify the positive compact
flow $c_1$. External flags carry charge zero.}
\label{fig:local-p2}
\end{figure}
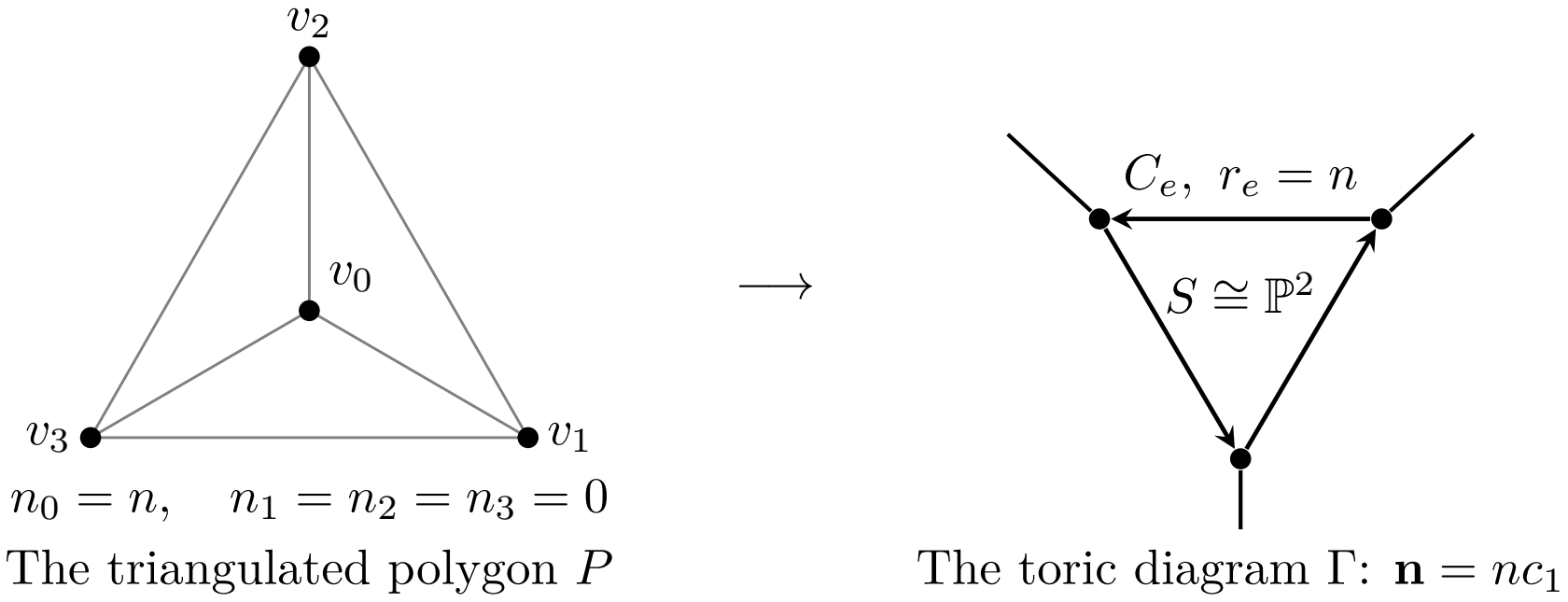

\smallskip
\noindent\emph{Example: local \(\mathbb P^2\).}
For \(X=\operatorname{Tot}(K_{\mathbb P^2})
=\operatorname{Tot}(\mathcal O_{\mathbb P^2}(-3))\), take
\[
v_0=(0,0),\qquad v_1=(1,0),\qquad
v_2=(0,1),\qquad v_3=(-1,-1),
\]
and triangulate \(P=\operatorname{Conv}(v_1,v_2,v_3)\) by joining
\(v_0\) to the three boundary vertices. The unique compact divisor is
the zero section \(S=D_0\cong\mathbb P^2\). The toric diagram has three
vertices and three internal edges forming one cycle, so \(\fg=1\).
Here the interior point is labeled \(v_0\). Its height \(n_0=n\), with \(n_1=n_2=n_3=0\), gives
\(\bn=nc_1\) and \(D_{\bn}=nS\).
Each internal edge represents a coordinate line \(C_e\subset S\).
The relation \(b_1+b_2+b_3-3b_0=0\) gives, with the interior
endpoint first, \((\alpha_e,\beta_e)=(-3,1)\) and \(f_e=2\).
With the edge orientations in Figure~\ref{fig:local-p2},
\[
r_e(\bn)=n,\qquad -D_{\bn}\cdot C_e=3n,\qquad
\int_XD_{\bn}^3=9n^3.
\]
Indeed, \(N_{S/X}=K_{\mathbb P^2}=\mathcal O_{\mathbb P^2}(-3)\),
so \(S\cdot C_e=-3\) and
\(\int_XS^3=\int_{\mathbb P^2}c_1(K_{\mathbb P^2})^2=9\).

\subsection{The topological vertex and its Bogoliubov representation}
\label{subsec:topological-vertex}
We recall the combinatorial formula for
the topological vertex \cite{AKMV05}. Let \(\lambda_1,\lambda_2,\lambda_3\) be three
partitions of integers, and then the topological vertex $W_{\lambda_1,\lambda_2,\lambda_3}(q)$ is defined by:
\begin{equation}
  \label{defn:vertex}
W_{\lambda_1,\lambda_2,\lambda_3}(q)
=
q^{\kappa_{\lambda_2}/2+\kappa_{\lambda_3}/2}
\sum_{\rho_1,\rho_3}
c_{\rho_1\rho_3^\transpose}^{\lambda_1\lambda_3^\transpose}
\frac{
  W_{\lambda_2^\transpose,\rho_1}(q)\,W_{\lambda_2,\rho_3^\transpose}(q)
}{
  W_{\lambda_2}(q)
},
\end{equation}
where $
c_{\rho_1\rho_3^\transpose}^{\lambda_1\lambda_3^\transpose}
=
\sum_\eta
c_{\eta\rho_1}^{\lambda_1}\,
c_{\eta\rho_3^\transpose}^{\lambda_3^\transpose},
$ and \(c_{\mu\nu}^{\lambda}\) are the Littlewood--Richardson
coefficients, and:
\begin{align*}
W_\mu(q)
&=
q^{\kappa_\mu/4}
\prod_{1\leq i<j\leq\ell(\mu)}
\frac{[\mu_i-\mu_j+j-i]}{[j-i]}
\prod_{i=1}^{\ell(\mu)}
\prod_{v=1}^{\mu_i}
\frac{1}{[v-i+\ell(\mu)]},\\
W_{\mu,\nu}(q)
&=
W_\mu(q) s_\nu\bigl(q^{\mu+\rho}\bigr),
\end{align*}
with
\[
s_\nu\bigl(q^{\mu+\rho}\bigr)
=
s_\nu\bigl(q^{\mu_1-1/2},q^{\mu_2-3/2},\ldots\bigr).
\]
Here $[k]=q^{k/2}-q^{-k/2}$. 
For integer framings
\(\mathbf b=(b_1,b_2,b_3)\in\bZ^3\) on the three legs, the framed topological vertex is
\[
 W^{\mathbf b}_{\lambda_1,\lambda_2,\lambda_3}
 =q^{(b_1\kappa_{\lambda_1}+b_2\kappa_{\lambda_2}
                         +b_3\kappa_{\lambda_3})/2}
  W_{\lambda_1,\lambda_2,\lambda_3}.
\]

The topological vertex admits a fermionic expression, known as Bogoliubov transform representation, initiated in \cite{ADKMV06}.
Let \(\psi^i_r,\psi^{i,*}_r\) be the fermions of the \(i\)-th component
of the graded tensor product \(\F^{\otimes3}\). Write \(\vac=\ket{\varnothing,0}\). The framed topological 
vertex is
as a matrix element of a Bogoliubov transform of the vacuum.
\[
 W^{\mathbf b}_{\lambda_1,\lambda_2,\lambda_3}
 =
 \bigl(\bra{\lambda_1,0}\otimes\bra{\lambda_2,0}\otimes\bra{\lambda_3,0}\bigr)
 \exp\!\left(
   \sum_{i,j=1}^3\sum_{m,n\geq0} A^{ij}_{mn}(\mathbf b)\,
   \psi^i_{-m-1/2}\psi^{j,*}_{-n-1/2}
 \right)\vac^{\otimes3}.
\]
The affine coordinate $A^{ij}_{mn}$ is given as
\[
 A^{ij}_{mn}(\mathbf b)
 =q^{[b_im(m+1)-b_jn(n+1)]/2}A^{ij}_{mn},
\]
where
\begin{align*}
A^{ii}_{mn}
&=\frac{(-1)^nq^{(m(m+1)-n(n+1))/4}}
{[m+n+1][m]![n]!},\\
A^{i,i+1}_{mn}
&=(-1)^nq^{(m(m+1)-n(n+1))/4+1/6}
\sum_{\ell=0}^{\min(m,n)}
\frac{q^{(\ell+1)(m+n-\ell)/2}}
{[m-\ell]![n-\ell]!},\\
A^{i,i-1}_{mn}
&=(-1)^{n+1}q^{(m(m+1)-n(n+1))/4-1/6}
\sum_{\ell=0}^{\min(m,n)}
\frac{q^{-(\ell+1)(m+n-\ell)/2}}
{[m-\ell]![n-\ell]!}.
\end{align*}
We have used the conventions 
\(A^{34}_{mn}=A^{31}_{mn}\) and \(A^{10}_{mn}=A^{13}_{mn}\), and 
\[
[m]!
=\prod_{k=1}^{m}[k]
=\prod_{k=1}^{m}\bigl(q^{k/2}-q^{-k/2}\bigr),
\qquad m\geq 1,
\qquad [0]!=1.
\]
In \cite{DZ2015}, Deng--Zhou prove the one-legged and two-legged cases of the framed ADKMV conjecture.
The general three-legged case is proven by Wang--Yang--Zhou \cite{WYZ24}.

\subsection{The charged framed topological vertex}

\begin{defn}[The charged framed topological vertex]
\label{defn:slots}
Fix \(a\in\Z\) and let \(M=M(\lambda,s)\). For a positive half-integer \(r\), put
\[
f_1^{(a)}(q^r)=(-1)^{r-1/2}q^{(a+1)r^2/2-r/2-1/16},
\qquad
f_2^{(a)}(q^r)=(-1)^{r+1/2}q^{-ar^2/2-r/2-1/16}.
\]
The two modified factors are
\[
\widetilde\Gamma_+^{(a)}(z)
=f_1^{(a)}(z)\Gamma_+(z)R^{-1}z^{C_F},
\qquad
\widetilde\Gamma_-^{(a)}(z)
=f_2^{(a)}(z)z^{C_F}R\Gamma_-(z).
\]
At this framing, for \(i,j\geq0\) set
\[
\Gamma_{-,\{j,M\}}(z)=
\begin{cases}
\Gamma_-(z),&j+\tfrac12\notin M,\\
\widetilde\Gamma_+^{(a)}(z^{-1}),&j+\tfrac12\in M,
\end{cases}
\qquad
\Gamma_{+,\{i,M\}}(z)=
\begin{cases}
\Gamma_+(z),&-i-\tfrac12\in M,\\
\widetilde\Gamma_-^{(a)}(z^{-1}),&-i-\tfrac12\notin M.
\end{cases}
\]
Define
\begin{equation}
\label{eq:normal-slot}
\begin{aligned}
\Psi^{(a)}_{\lambda,s}
&=\prod_{j\geq0}^{\longleftarrow}
  \Gamma_{-,\{j,M\}}(q^{-j-\frac12})
  \cdot\prod_{i\geq0}^{\longrightarrow}
  \Gamma_{+,\{i,M\}}(q^{-i-\frac12})\\
&=\cdots
  \Gamma_{-,\{2,M\}}(q^{-5/2})
  \Gamma_{-,\{1,M\}}(q^{-3/2})
  \Gamma_{-,\{0,M\}}(q^{-1/2})
  \Gamma_{+,\{0,M\}}(q^{-1/2})
  \Gamma_{+,\{1,M\}}(q^{-3/2})\cdots .
\end{aligned}
\end{equation}

For a triple of partitions \(\blambda=(\lambda_1,\lambda_2,\lambda_3)\), framings
\(\mathbf b=(b_1,b_2,b_3)\in\Z^3\), and charges \(\bs=(s_1,s_2,s_3)\in\Z^3\)
with \(s_1+s_2+s_3=0\), define
\begin{equation}
\label{eq:framed-vertex-matrix}
T^{\mathbf b}_{\bs}(\blambda)
:=\bra{\lambda_1,s_1}
q^{b_1K_F/2}\Psi^{(b_2)}_{\lambda_2,s_2}
q^{-(b_3+1)K_F/2}\ket{\lambda_3^\transpose,-s_3}.
\end{equation}
The middle operator lowers the input charge \(-s_3\) by \(s_2\), giving
the output charge \(-s_3-s_2=s_1\).
\end{defn}

\begin{prop}[The charged framed topological vertex in terms of the framed topological vertex]
\label{prop:slots}
For \(s_1+s_2+s_3=0\) and \(s_4=s_1\), we have
\begin{equation}
\label{eq:flag-framing}
\begin{aligned}
T^{\mathbf b}_{\bs}(\blambda)
={}&(-1)^{s_2(s_2-1)/2}
q^{-\frac16\sum_{i=1}^3s_i^2s_{i+1}+(s_1-s_3)/48
   -\sum_{i=1}^3s_{i+1}|\lambda_i|}\\[-2pt]
&{}\cdot q^{\sum_{i=1}^3 b_i
       \left(s_i|\lambda_i|+s_i(4s_i^2-1)/24\right)}
W^{\mathbf b}_{\blambda}.
\end{aligned}
\end{equation}
In particular, \(T^{\mathbf b}_{\bzero}(\blambda)=W^{\mathbf b}_{\blambda}\).
\end{prop}

\begin{proof}
\emph{The ordered product.}
The number of positive particles of \(M=M(\lambda,s)\) minus the number
of negative holes is \(s\). Each positive particle contributes \(R^{-1}\)
and each negative hole contributes \(R\), so \(\Psi^{(a)}_{\lambda,s}\) has charge \(-s\).

At finite cutoff, commute \(\Gamma_+(x)\) past \(\Gamma_-(y)\) with
factor \((1-xy)^{-1}\) before specializing \(x,y\).
Only finitely many pairs \(r>t\) satisfy \(r\in M\), \(t\notin M\). Each contributes \((1-q^{r-t})^{-1}\).
On either side the \(n\)-th power sum differs from
\(\sum_{j\ge0}q^{-n(j+1/2)}\) by finitely many terms.
These sums converge at \(q=\infty\), and each matrix coefficient of the
normally ordered Heisenberg factors is a finite skew-Schur sum.
Thus \eqref{eq:normal-slot} is well defined.

Relative to \(a=0\), a positive particle at \(r\) contributes \(q^{ar^2/2}\)
and a negative hole at \(r\) contributes \(q^{-ar^2/2}\). Their signed sum of squares is
\begin{equation}
\label{eq:framed-maya-squares}
\sum_{\substack{r>0\\r\in M}}r^2
-\sum_{\substack{r<0\\r\notin M}}r^2
=\kappa_\lambda+2s|\lambda|+\frac{s(4s^2-1)}{12}.
\end{equation}
For the charge-\(s\) vacuum the sum is
\(\operatorname{sgn}(s)\sum_{j=1}^{|s|}(j-\tfrac12)^2=s(4s^2-1)/12\).
Moving its \(j\)-th particle from \(s-j+\tfrac12\) by \(\lambda_j\)
adds \(\lambda_j(\lambda_j+2s-2j+1)\). Summing gives \eqref{eq:framed-maya-squares}.

\emph{Charge shift.}
Factor out the framing scalar given by \eqref{eq:framed-maya-squares}
and suppress the superscript \((0)\) on the unframed factors and operator.
The identity \(M(\lambda,s+1)=M(\lambda,s)+1\) moves each position \(r\)
to \(r+1\). Conjugation by \(q^{-L_F}\), written
\(\mathscr A(X)=q^{-L_F}Xq^{L_F}\), sends
\(\Gamma_\pm(q^{\pm r})\) to \(\Gamma_\pm(q^{\pm(r+1)})\).
At \(r=-\tfrac12\), the occupied and empty cases give, respectively,
\[
\begin{aligned}
\widetilde\Gamma_+(q^{1/2})
 &=q^{-3/16}R^{-1}q^{C_F/2}\mathscr A\bigl(\Gamma_+(q^{-1/2})\bigr),\\
\Gamma_-(q^{-1/2})
 &=-q^{-3/16}R^{-1}q^{C_F/2}\mathscr A\bigl(\widetilde\Gamma_-(q^{1/2})\bigr).
\end{aligned}
\]
Indeed, \(f_1(q^{1/2})=q^{-3/16}\), \(f_2(q^{1/2})=-q^{-5/16}\), and
\(\mathscr A(R)=Rq^{-C_F-1/2}\).

At a positive particle \(r\), the translated factor is
\(-q^{r+1/2}\) times its conjugate under \(\mathscr A\). Moving \(R^{-1}q^{C_F/2}\) to the left past this factor contributes
\(q^{-r-1/2}\). Each negative hole contributes one minus sign, including
the crossing case above. Away from the crossing, every other factor translates by conjugation alone.
The resulting sign is \((-1)^s\), hence
\begin{equation}
\label{eq:slot-recurrence}
\Psi_{\lambda,s+1}
=(-1)^s q^{-3/16}R^{-1}q^{C_F/2-L_F}\Psi_{\lambda,s}q^{L_F}.
\end{equation}
Write \(\Psi_\lambda=\Psi_{\lambda,0}\). Iterating from zero charge gives
\begin{equation}
\label{eq:slot-solution}
\Psi_{\lambda,s}
=(-1)^{s(s-1)/2}q^{s^3/3-s/48}
q^{-sL_F}R^{-s}\Psi_\lambda q^{sL_F-s^2C_F/2}.
\end{equation}
Indeed, substitution in \eqref{eq:slot-recurrence} uses
\(R C_F R^{-1}=C_F-1\), \(R L_F R^{-1}=L_F-C_F+\tfrac12\), and
\([C_F,\Psi_\lambda]=0\). The recurrence is invertible, so the formula
also holds for negative \(s\).

\emph{The matrix element.}
At zero charge, \cite[Theorem~4.5]{WYZ24} gives
\[
\bra{\lambda_1,0}\Psi_{\lambda_2}q^{-K_F/2}
\ket{\lambda_3^\transpose,0}=W_{\lambda_1,\lambda_2,\lambda_3}.
\]
In the charge-zero product for \(\Psi_\lambda\), conjugating by \(R^N\)
multiplies each modified factor at \(r\) by \(q^{-N|r|}\).
The absolute positions of its positive particles and negative holes sum
to \(|\lambda|\) by the Frobenius formula. Thus
\(R^N\Psi_\lambda R^{-N}=q^{-N|\lambda|}\Psi_\lambda\), and
\[
\bra{\lambda_1,-s_3}\Psi_{\lambda_2}\ket{\lambda_3^\transpose,-s_3}
=q^{-s_3|\lambda_2|-\kappa_{\lambda_3}/2}W_{\lambda_1,\lambda_2,\lambda_3}.
\]

Insert \eqref{eq:slot-solution} with \(s=s_2\) into the matrix element
\eqref{eq:framed-vertex-matrix} at \(\mathbf b=\bzero\).
The sign is \((-1)^{s_2(s_2-1)/2}\). By \eqref{eq:fock-spectrum},
\(q^{-K_F/2}\) contributes \(q^{\kappa_{\lambda_3}/2}\), which cancels
\(q^{-\kappa_{\lambda_3}/2}\). The partition sizes contribute
\[
-s_2|\lambda_1|-s_3|\lambda_2|+(s_2+s_3)|\lambda_3|
=-\sum_{i=1}^3s_{i+1}|\lambda_i|.
\]
The remaining exponent is
\[
\begin{aligned}
&\frac{s_2^3}{3}-\frac{s_2}{48}-\frac{s_2s_1^2}{2}
 +\frac{s_2s_3^2}{2}+\frac{s_2^2s_3}{2}+\frac{s_3(4s_3^2-1)}{24}\\
&\hspace{2em}=-\frac16\sum_{i=1}^3s_i^2s_{i+1}+\frac{s_1-s_3}{48},
\end{aligned}
\]
where \(s_1+s_2+s_3=0\).

For general \(\mathbf b\), the middle leg contributes \(b_2/2\) times
the signed sum \eqref{eq:framed-maya-squares} for \(M(\lambda_2,s_2)\)
to the exponent of \(q\). On the third leg
the \(K_F\) eigenvalue on \(\ket{\lambda_3^\transpose,-s_3}\) is the negative
of that on \(\ket{\lambda_3,s_3}\). Thus \eqref{eq:fock-spectrum} on the
outer legs gives the same framing rule on all three legs. Their total factor is
\[
q^{\sum_{i=1}^3 b_i\left(\kappa_{\lambda_i}/2+s_i|\lambda_i|
                         +s_i(4s_i^2-1)/24\right)}.
\]
The \(\kappa_{\lambda_i}/2\) terms turn \(W_{\blambda}\) into
\(W^{\mathbf b}_{\blambda}\), giving \eqref{eq:flag-framing}.
\end{proof}

With \(s_4=s_1\), write
\[
P(\bs)=-\frac16\sum_{i=1}^3s_i^2s_{i+1},
\qquad
J(\bs,\blambda)=-\sum_{i=1}^3s_{i+1}|\lambda_i|.
\]

At zero framing, the normalization for gluing is
\begin{equation}
\label{eq:canonical-local}
T_{\bs}(\blambda)
:=(-1)^{s_2(s_2-1)/2}q^{s_2/48}T^{\bzero}_{\bs}(\blambda)
=q^{P(\bs)+J(\bs,\blambda)-s_3/24}W_{\blambda}.
\end{equation}

\subsection{Affine coordinates of the charged framed topological vertex}
\label{subsec:affine-charged-vertex}
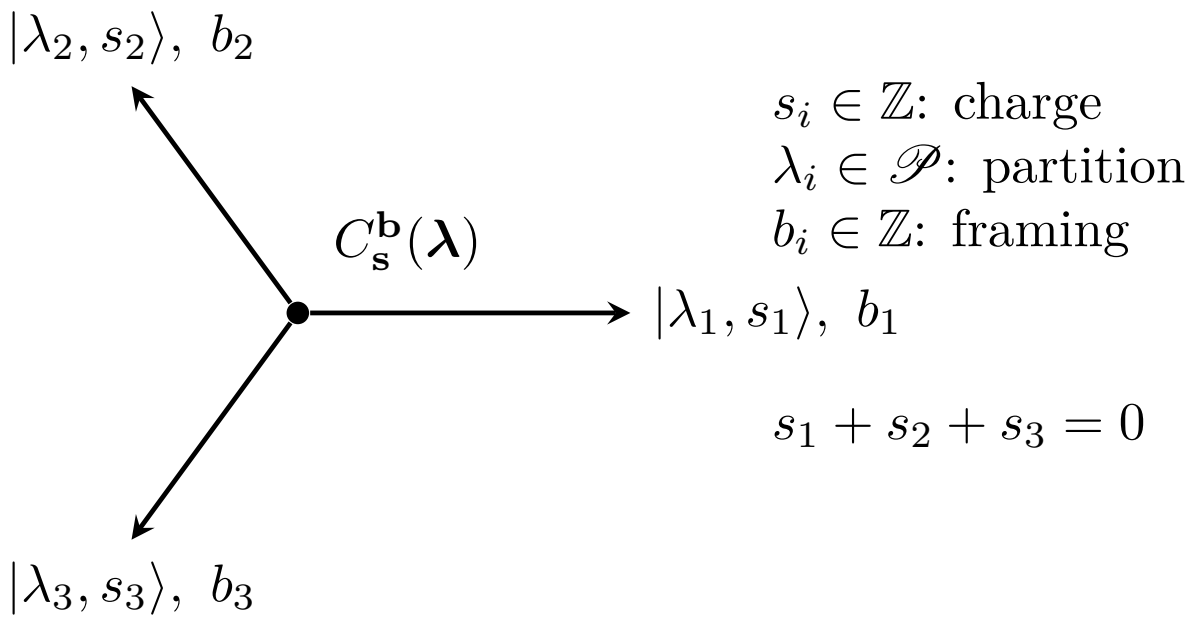
\begin{figure}[H]
\centering
\begin{tikzpicture}[font=\small]
\node[vertex] (v) at (0,0) {};
\draw[dual] (v)--(2.2,0) node[right] {$\ket{\lambda_1,s_1},\ b_1$};
\draw[dual] (v)--(-1.1,1.5) node[above] {$\ket{\lambda_2,s_2},\ b_2$};
\draw[dual] (v)--(-1.1,-1.5) node[below] {$\ket{\lambda_3,s_3},\ b_3$};
\node[above right] at (.1,.15) {$C^{\mathbf b}_{\bs}(\blambda)$};
\node[right,align=left] at (3.0,.95)
 {$s_i\in\mathbb Z$: charge\\
  $\lambda_i\in\mathscr P$: partition\\
  $b_i\in\mathbb Z$: framing};
\node[right] at (3.0,-.75) {$s_1+s_2+s_3=0$};
\end{tikzpicture}
\caption{The three ordered flags in the charged framed topological vertex via Bogoliubov transform
\(C^{\mathbf b}_{\bs}(\blambda)\) of \eqref{eq:charged-bogoliubov}.}
\label{fig:charged-vertex}
\end{figure}

The affine coordinates of Section~\ref{subsec:topological-vertex} at framing
\(\mathbf b\) are
\[
 A^{ij}_{mn}(\mathbf b)
 =q^{[b_i m(m+1)-b_j n(n+1)]/2}A^{ij}_{mn},
 \qquad 1\le i,j\le3,\quad m,n\ge0.
\]
For arbitrary charges \(\bs\in\Z^3\), define the charged framed topological vertex via Bogoliubov transform by
\begin{equation}
\label{eq:charged-bogoliubov}
C^{\mathbf b}_{\boldsymbol s}(\boldsymbol\lambda)
:=
\left(\bigotimes_{i=1}^{3}\langle\lambda_i,s_i|\right)
\exp\!\left(
\sum_{i,j=1}^{3}\sum_{m,n\ge0}
A^{ij}_{mn}(\mathbf b)\,
\psi^{i}_{-m-\frac12}\psi^{j,*}_{-n-\frac12}
\right)|0\rangle^{\otimes3}.
\end{equation}
The tensor factors follow the flag order \(1,2,3\) in Figure~\ref{fig:charged-vertex}.

\begin{thm}[The charged framed topological vertex via Bogoliubov transform]
\label{thm:charged}
If \(s_1+s_2+s_3\ne0\), then \(C^{\mathbf b}_{\bs}(\blambda)=0\).
If \(s_1+s_2+s_3=0\), then
\begin{align}
C^{\mathbf b}_{\bs}(\blambda) &=(-1)^{s_1s_3}q^{P(\bs)+J(\bs,\blambda)+\sum_i b_i\left(s_i|\lambda_i|+(s_i^3-s_i)/6\right)}W^{\mathbf b}_{\blambda},\label{eq:charged-formula}
\\
 &=(-1)^{s_1s_3+s_2(s_2-1)/2}q^{(s_3-s_1)/48-\frac18\sum_i b_i s_i}T^{\mathbf b}_{\bs}(\blambda).\label{eq:framed-coefficient}
\end{align}
\end{thm}

\begin{proof}
\emph{Finite exterior product.}
First take \(\mathbf b=\bzero\). Retain an even number \(N\) of negative
modes in each component, large enough to include every hole under
consideration. The exterior product of the columns
\(v_y=e_y+\sum_x A_{xy}e_x\), with positive rows \(x\) and negative columns \(y\),
expresses each coefficient as a signed minor. Only the chosen particles
and holes enter this minor, so it stabilizes as \(N\) increases. Each
fermion pair creates one particle and one hole, giving the vanishing
for nonzero total charge at every framing.

Use row \(a=(1,0)\), column \(b_0=(2,0)\), and pivot \(p=A^{12}_{00}=q^{1/6}\).
Replace \(v_{b_0}\) by \(v_{b_0}/p\) and each other \(v_y\) by
\(v_y-A_{ay}v_{b_0}/p\), using the original columns on the right.
This exchanges the two modes and gives the reference charges \(\delta=(1,-1,0)\).
The new matrix has entries
\[
B_{xy}=A_{xy}-A_{xb_0}A_{ay}/p,\qquad B_{xa}=A_{xb_0}/p,\qquad
B_{b_0y}=-A_{ay}/p,\qquad B_{b_0a}=1/p
\]
for \(x\ne a\), \(y\ne b_0\). The original exterior product is \(p\) times the
new one since the column permutation has sign \((-1)^N=1\).

Relabel the modes relative to the three shifted vacua. Substitution of the
affine coordinates in Section~\ref{subsec:topological-vertex} gives
\begin{equation}
\label{eq:pivot-multipliers}
B^{ij}_{mn}=\frac{\upsilon_i}{\upsilon_j}q^{d_i(m+1/2)+d_j(n+1/2)}A^{ij}_{mn},
\qquad (d_1,d_2,d_3)=(1,0,-1),\quad (\upsilon_1,\upsilon_2,\upsilon_3)=(-q^{1/2},1,1).
\end{equation}
To check the off-diagonal blocks, write \(u_m=1/[m]!\) and
\(F^e_{mn}=\sum_{\ell=0}^{\min(m,n)}
 q^{e(\ell+1)(m+n-\ell)/2}u_{m-\ell}u_{n-\ell}\), for \(e=\pm1\).
With negative-index terms set to zero, these sums satisfy
\[
\begin{aligned}
F^e_{mn}&=q^{e(m+n)/2}(u_mu_n+F^e_{m-1,n-1}),\\
F^e_{m+1,n}&=q^{-e(m+1-n)/2}u_{m+1}u_n
            +e q^{-em/2+en}F^e_{mn}.
\end{aligned}
\]
The first identity separates the \(\ell=0\) term. The second follows by
induction from the first and \(q^{ej/2}-q^{-ej/2}=e[j]\).
The boundary values \(F^e_{m0}=F^e_{0m}=q^{em/2}u_m\) give the exchanged row and column.

\emph{Charge recurrences.}
By \eqref{eq:fock-spectrum}, the row and column factors in a minor of
\eqref{eq:pivot-multipliers} multiply to
\[
\Bigl(\prod_i\upsilon_i^{s_i}\Bigr)
 q^{|\lambda_1|+s_1^2/2-|\lambda_3|-s_3^2/2}.
\]
The first reference vacuum has \(N+1\) occupied modes, so the graded
tensor order contributes \((-1)^{s_2}\) from the second component.
Combining this with the sign \((-1)^{s_1}\) of \(\upsilon_1^{s_1}\) gives
\((-1)^{s_3}\). Including the pivot \(p\) gives the first recurrence.
Cyclic permutation of the graded components gives the second, with
\(\delta'=(0,1,-1)\). At fixed \(\blambda\), these are
\begin{align}
C^{\bzero}_{\bs+\delta}
 &=(-1)^{s_3}q^{1/6+(s_1^2+s_1-s_3^2)/2+|\lambda_1|-|\lambda_3|}
 C^{\bzero}_{\bs},\label{eq:charge-R1}\\
C^{\bzero}_{\bs+\delta'}
 &=(-1)^{s_1}q^{1/6+(s_2^2+s_2-s_1^2)/2+|\lambda_2|-|\lambda_1|}
 C^{\bzero}_{\bs}.\label{eq:charge-R2}
\end{align}
The two shifts generate the total-charge-zero lattice and both multipliers
are invertible. By the neutral Bogoliubov formula in
Section~\ref{subsec:topological-vertex}, \(C^{\bzero}_{\bzero}=W_{\blambda}\).
Substitution of \(P\) and \(J\) shows that
\((-1)^{s_1s_3}q^{P(\bs)+J(\bs,\blambda)}W_{\blambda}\) has this initial
value and obeys both recurrences. This proves \eqref{eq:charged-formula}
at zero framing.

\emph{Framing.}
In component \(i\), each particle row \(m\) supplies
\(q^{b_i m(m+1)/2}\) and each hole column \(n\) supplies
\(q^{-b_i n(n+1)/2}\). Since \(m(m+1)=(m+\tfrac12)^2-\tfrac14\)
and there are \(s_i\) more particles than holes, their signed sum of
\(m(m+1)\) and \(n(n+1)\) is the \(K_F\) eigenvalue minus \(s_i/4\), namely
\[
\kappa_{\lambda_i}+2s_i|\lambda_i|+(s_i^3-s_i)/3.
\]
Multiplying the unframed coefficient by these row and column factors
and absorbing \(q^{\sum_i b_i\kappa_{\lambda_i}/2}\) into \(W^{\mathbf b}_{\blambda}\)
gives \eqref{eq:charged-formula}. Comparing this formula with
\eqref{eq:flag-framing} in Proposition~\ref{prop:slots} gives
\eqref{eq:framed-coefficient}, since
\((s_i^3-s_i)/6-s_i(4s_i^2-1)/24=-s_i/8\).
\end{proof}

\subsection{The gluing rule and the all-flux total partition function}
\label{sec:gluing-rule-all-flux}
For a toric diagram $\Ga$ of $X$, choose a spanning tree $\sf T$ of the 
internal graph, and $\fg$ edges $e_1,\dots,e_{\fg}$, such that 
\[
E=E(\mathsf T)\sqcup\{e_1,\ldots,e_{\fg}\},\qquad
B_{ij}=r_{e_i}(c_j).
\]
Cutting the \(\fg\) complementary edges leaves a tree with \(2\fg\) additional
flags. The original orientations distinguish the plus and minus flag
of each cut edge.

On each flag $\sigma \in L$, assign the partition $\lambda$ and charge $s$ on the flag.
The partitions on the pair of internal edge $e=(e_+,e_-)$ are conjugate to each other.
The charge on flags satisfies Setup \ref{defn:graph}.
These assignments determine the triples
\(\bs_v,\blambda_v\) at each vertex. 

\begin{figure}[htbp]
\centering
\begin{tikzpicture}[font=\small,scale=.96]
\node[vertex] (L) at (0,0) {};
\node[vertex] (R) at (3,0) {};
\draw[dual] (L)..controls (0,1.8) and (3,1.8)..(R);
\draw[dual] (L)..controls (0,-1.8) and (3,-1.8)..(R);
\draw[dual,very thick] (L)--(R);
\node[above] at (1.5,1.35) {$e_1$};
\node[below] at (1.5,-1.35) {$e_2$};
\node[above] at (1.5,.05) {$e_0$};
\node at (1.5,-2.05) {$\Gamma:\ \fg=2,\quad E(\mathsf T)=\{e_0\}$};
\node at (4.35,0) {$\longrightarrow$};
\node[vertex] (A) at (5.7,0) {};
\node[vertex] (B) at (8.9,0) {};
\draw[dual,very thick] (A)--(B);
\node[above] at (7.3,.05) {$e_0$};
\draw[web] (A)--(6.15,1.1) (A)--(6.15,-1.1);
\draw[web] (B)--(8.45,1.1) (B)--(8.45,-1.1);
\foreach \x/\y in {6.15/1.1,6.15/-1.1,8.45/1.1,8.45/-1.1}
  \draw[fill=white] (\x,\y) circle (1.3pt);
\node[above] at (6.0,1.1) {$(\alpha_1^\transpose,-a_1)$};
\node[above] at (8.6,1.1) {$(\beta_1,d_1)$};
\node[below] at (6.0,-1.1) {$(\alpha_2^\transpose,-a_2)$};
\node[below] at (8.6,-1.1) {$(\beta_2,d_2)$};
\node at (7.3,-2.05) {The tree with four cut flags};
\end{tikzpicture}
\caption{A two-cycle graph and a choice of cut tree. The diagonal trace
sets $(\boldsymbol\beta,\mathbf d)=(\boldsymbol\alpha,\mathbf a)$ and
restores the weights of $e_1,e_2$. Every original graph labeling then
appears exactly once, for any choice of spanning tree.}
\label{fig:cut-tree}
\end{figure}
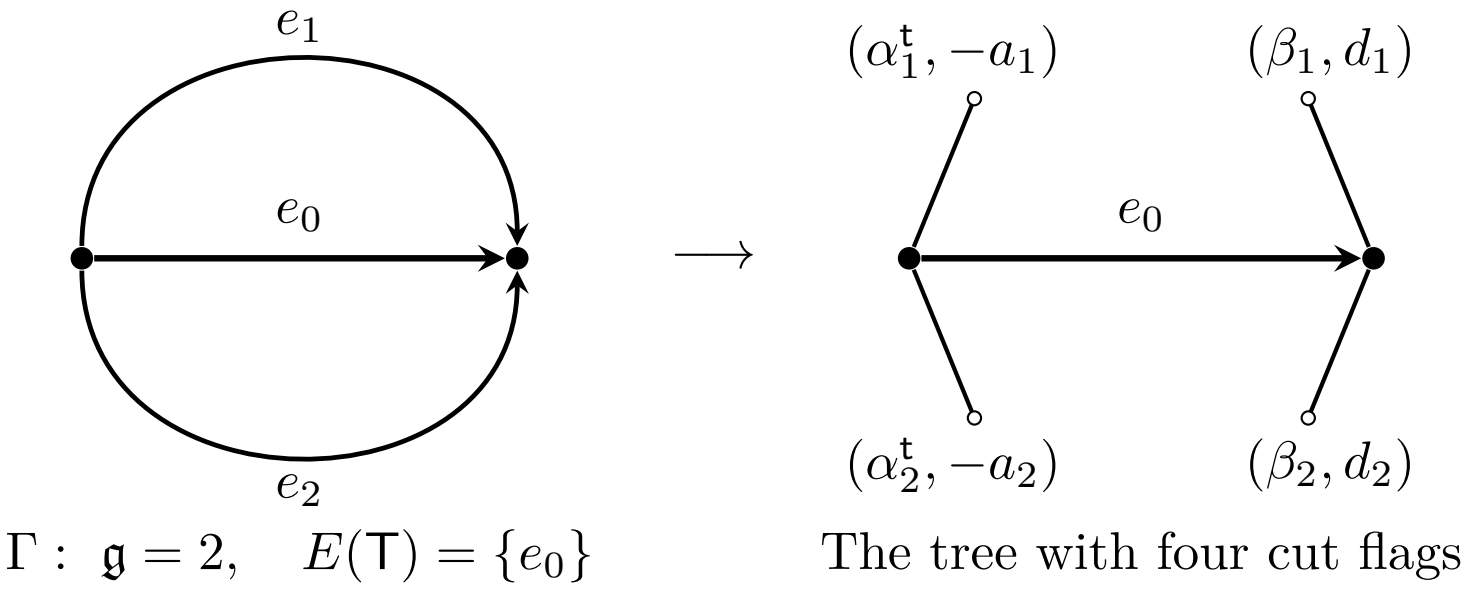

Figure~\ref{fig:cut-tree} illustrates this construction.
For \(\mathbf a,\mathbf d\in\Z^{\fg}\) and
\(\boldsymbol\alpha,\boldsymbol\beta\in\mathscr P^{\fg}\), write
\[
\ket{\boldsymbol\alpha,\mathbf a}
=\bigotimes_{j=1}^{\fg}\ket{\alpha_j,a_j}.
\]
Assign the following partition-charge labels to the tree flags:
\[
\begin{array}{c|c|c}
 &\text{plus flag $e_+$}&\text{minus flag $e_-$}\\ \hline
e\in E(\mathsf T)&(\mu_e,r_e)&(\mu_e^\transpose,-r_e)\\
e_j\text{ cut}&(\alpha_j^\transpose,-a_j)&(\beta_j,d_j).
\end{array}
\]
% Summing charge conservation over the tree vertices cancels the two
% charges on each tree edge. The cut flags contribute
% \(\sum_j(d_j-a_j)\), so a nonzero matrix coefficient requires
% \(\sum_jd_j=\sum_ja_j\). When this condition holds, the boundary
% charges determine the tree-edge charges uniquely. 
Gluing the two flags
of a cut edge \(e_j\) requires their charges \(-a_j\) and \(d_j\)
to be opposite, giving \(d_j=a_j\) for every cut edge.

\begin{defn}[The gluing edge]
At an internal edge $e$, let $Q_e$ be K\"ahler parameter of the curve $C_e$. 
Define the diagonal operator $D_e$ on $\F$ by 
\begin{equation}
\label{eq:diagonal-edge}
D_e=q^{-f_eK_F/2}e^{\pi\ii(f_e-1)L_F}Q_e^{L_F},
\qquad
E_e(\mu,r)=
\bra{\mu^\transpose,-r}D_e\ket{\mu^\transpose,-r}.
\end{equation}

\end{defn}

\begin{defn}[The assignment parameters on a toric diagram]
\label{defn:networks}
Fix a common framing subtorus and a set \(\mathfrak P\subseteq L\) of external
flags carrying branes. At each \(\alpha\in\mathfrak P\), let \(\mathsf f_\alpha\)
be the induced framing and \(p_\alpha=(p_{\alpha,k})_{k\ge1}\) the boundary
power sums. Assign the empty partition to the other external flags.
For the spanning tree \(\mathsf T\), the kernel on \(\F^{\otimes \fg}\) has matrix coefficients
\begin{equation}
\label{eq:tree-kernel}
\begin{split}
&\bra{\boldsymbol\beta,\mathbf d}K_{\mathrm{tree}}
       \ket{\boldsymbol\alpha,\mathbf a}\\
&\quad=
\sum_{\substack{(r_e)\in\Z^{E(\mathsf T)}\\
                 (\mu_e)\in\mathscr P^{E(\mathsf T)}\\
                 (\lambda_\alpha)\in\mathscr P^{\mathfrak P}}}
\left(\prod_{v\in V}T_{\bs_v}(\blambda_v)\right)
\left(\prod_{e\in E(\mathsf T)}E_e(\mu_e,r_e)\right)\\
&\hspace{5em}\cdot
\prod_{\alpha\in\mathfrak P}
e^{\pi\ii\mathsf f_\alpha|\lambda_\alpha|}
q^{\mathsf f_\alpha\kappa_{\lambda_\alpha}/2}
s_{\lambda_\alpha}(p_\alpha).
\end{split}
\end{equation}
Here \(T_{\bs_v}\) is the vertex in \eqref{eq:canonical-local}
and \(E_e\) is the internal edge weight in \eqref{eq:diagonal-edge}.

Let $c_j, \ j=1,\dots,\fg$ be the primitive loops on $\Gamma$, 
and let $\bn=\sum_j n_jc_j$. We introduce the independent formal variables 
\(\bXi=(\Xi_1,\ldots,\Xi_{\fg})\) and write \(\bXi^{-\bn}=\prod_j\Xi_j^{-n_j}\). Let $B=(B_{ij})=(r_{e_i}(c_j))$ be the matrix. 
\(B\) is unimodular. Set
\[
\xi_j=\prod_i\Xi_i^{(B^{-1})_{ij}}.
\]
The all-flux total partition function is defined by
\begin{equation}
\label{eq:joint-trace}
Z^{\mathrm{total}}(Q,p;\bXi)
=\Tr_{\F^{\otimes \fg}}\left[
\left(\prod_{j=1}^{\fg}\xi_j^{C_{F,j}}\right)
K_{\mathrm{tree}}\left(\prod_{j=1}^{\fg}D_{e_j}\right)\right].
\end{equation}
Here the trace means the following explicit sum over charges and
partitions:
\begin{equation}
\label{eq:trace-expanded}
\begin{split}
Z^{\mathrm{total}}(Q,p;\bXi)
={}&\sum_{\mathbf a\in\Z^{\fg}}
     \sum_{\boldsymbol\alpha\in\mathscr P^{\fg}}
\left(\prod_{j=1}^{\fg}\xi_j^{a_j}
 E_{e_j}(\alpha_j^\transpose,-a_j)\right)\\
&\qquad\cdot
\bra{\boldsymbol\alpha,\mathbf a}K_{\mathrm{tree}}
\ket{\boldsymbol\alpha,\mathbf a}.
\end{split}
\end{equation}
Expanding in the compact fugacities gives
\[
Z^{\mathrm{total}}(Q,p;\bXi)
=\sum_{\bn\in\Z^{\fg}}\bXi^{-\bn}Z^{(\bn)}(Q,p),
\qquad Z_{\mathrm{vert}}(Q,p):=Z^{(\bzero)}(Q,p).
\]
We complete these series in the weighted degree
\(\deg Q_e^{1/2}=1\), \(\deg p_{\alpha,k}=k\).
In particular, $Z_{\rm vert}(Q,p)$ is the ordinary framed topological vertex partition function in \cite{AKMV05}.
\end{defn}

\begin{lem}[Independence of the spanning tree]
\label{lem:spanning-tree}
The all-flux total partition function is independent of the choice of spanning tree.
\end{lem}
\begin{proof}
Fix the partition, charges, framing and flux assigned on a toric diagram, the 
gluing of charged framed topological vertices is independent of the order of gluing.

For the flux \(\bn=\sum_i n_ic_i\), the plus-flag charge is
\(r_{e_j}(\bn)=\sum_i B_{ji}n_i\), so \(\mathbf a=-B\bn\) and
\[
 \prod_j\xi_j^{a_j}=\prod_i\Xi_i^{(B^{-1}\mathbf a)_i}=\bXi^{-\bn}.
\]
It means that the different choice of cutting edges give the same formal variables $\bXi^{-\bn}$.
\end{proof}

For a flag \(\sigma\), let \(\sigma+1\) be its local cyclic successor. Define
\begin{equation}
\label{eq:graph-polynomials}
\begin{split}
\ell_\sigma(\bn)&=-s_{\sigma+1}(\bn),\\
A_e(\bn)&=\ell_{e_+}(\bn)+\ell_{e_-}(\bn)+f_er_e(\bn),\\
K_\Gamma(\bn)&=-\sum_{v,i}s_{v,i}(\bn)^2s_{v,i+1}(\bn)
+\sum_ef_er_e(\bn)^3,\\
F_{\mathrm{lin}}(\bn)&=\sum_ef_er_e(\bn),\\
U_\Gamma(\bn)&=\sum_vs_{v,3}(\bn)+F_{\mathrm{lin}}(\bn).
\end{split}
\end{equation}

\begin{lem}[External flag shift]
\label{lem:external-flag-shift}
Let \(\alpha=(\tau,\sigma)\) be an external flag dual to the boundary side
\([v_i,v_j]\). Write the triangle of \(\sigma\) in counterclockwise order as
\((v_j,v_i,v_k)\). Then \(\ell_\alpha(\bn)=-n_k\) for every compact flow \(\bn\).
\end{lem}
\begin{proof}
The successor \(v_i\to v_k\) gives \(\ell_\alpha(\bn)=-(n_k-n_i)=-n_k\) since \(n_i=0\).
\end{proof}

\begin{lem}[Toric intersection formulas]
\label{lem:flow-intersections}
Let \(\bn=\sum_i n_ic_i\) be a compact flow on \(\Ga\) with divisor \(D_{\bn}\)
as in Setup~\ref{defn:graph}. Its internal edge shifts and cubic term satisfy
\begin{equation}
\label{eq:graph-geometry}
A_e(\bn)=-D_{\bn}\cdot C_e,\qquad K_\Gamma(\bn)=\int_XD_{\bn}^3.
\end{equation}
\end{lem}
\begin{proof}
\emph{Internal edge.} In Figure~\ref{fig:toric-flags}(b), \(e\) is dual
to the common side \([v_i,v_j]\). The opposite vertices are \(v_k\)
on the \(e_+\) side and \(v_l\) on the \(e_-\) side. The height differences give
\[
 r_e=n_i-n_j,\qquad \ell_{e_+}=n_i-n_k,\qquad \ell_{e_-}=n_j-n_l.
\]
Along \(C_e\), the divisors \(D_i,D_j\) have degrees \(\alpha_e,\beta_e\),
and \(D_k,D_l\) each meet \(C_e\) once. Thus
\begin{equation}
\label{eq:wall-intersection}
D_{\bn}\cdot C_e=n_k+n_l+\alpha_en_i+\beta_en_j.
\end{equation}
By \eqref{eq:wall-relation}, \(1+f_e=-\alpha_e\) and \(1-f_e=-\beta_e\). Hence
\[
\begin{aligned}
    A_e(\bn)&=(n_i-n_k)+(n_j-n_l)+f_e(n_i-n_j)
    \\
    &=-n_k-n_l-\alpha_e n_i-\beta_e n_j
    \\
    &=-D_{\bn}\cdot C_e.
\end{aligned}
\]

\emph{Cubic term.} External flags have charge zero.
Grouping the two flag terms and the edge term at each internal edge gives
\[
 K_\Gamma(\bn)=\sum_e\bigl[(\ell_{e_+}+\ell_{e_-})r_e^2+f_er_e^3\bigr]
 =\sum_e A_e(\bn)r_e^2.
\]
Put \(I_{ij}(\bn)=\int_X D_i D_j D_{\bn}\). The height-one character makes
\(\sum_jD_j\) principal, so \(\sum_j I_{ij}(\bn)=0\). By symmetry,
\begin{equation}
\label{eq:polarized-intersection}
\int_XD_{\bn}^3=\sum_{i,j}n_in_jI_{ij}(\bn)=-\sum_{i<j}(n_i-n_j)^2I_{ij}(\bn).
\end{equation}
Nonadjacent divisors are disjoint. On each boundary side the height
difference is zero. On an internal side, \(D_i D_j=C_e\), so
\(I_{ij}(\bn)=D_{\bn}\cdot C_e=-A_e(\bn)\). Therefore
\begin{equation}
\label{eq:cubic-polarization}
\int_XD_{\bn}^3=\sum_e A_e(\bn)r_e(\bn)^2=K_\Gamma(\bn).
\end{equation}
\end{proof}

\begin{lem}[The linear framing term]
\label{lem:linear-framing-intersection}
Let \(c_2(TX)\) be the second Chern class of the tangent bundle of $X$.
For a compact flow \(\bn=\sum_i n_i c_i\) with divisor \(D_{\bn}\),
\begin{equation}
\label{eq:c2-linear}
 F_{\mathrm{lin}}(\bn)=-\int_X D_{\bn}c_2(TX).
\end{equation}
\end{lem}
\begin{proof}
For the elementary flow \(c_i\), the edges of nonzero charge are
dual to the sides incident to \(v_i\). Their curves \(C_e\) are the
toric boundary curves of \(S_i\). With \(S_i\) first in the ordered
wall, \(r_e(c_i)=1\) and \eqref{eq:wall-relation} gives
\(f_e=-S_i\cdot C_e-1\). Reversing the edge changes both signs, so in
either orientation
\[
 f_e r_e(c_i)=-K_{S_i}\cdot C_e-1,
\]
where adjunction gives \(S_i|_{S_i}=K_{S_i}\).
Let \(\ell\) be the number of these boundary curves. Summing and
using \(\sum_{C_e\subset S_i}C_e=-K_{S_i}\) gives
\(F_{\mathrm{lin}}(c_i)=K_{S_i}^2-\ell\).

The tangent and normal bundle sequence and \(N_{S_i/X}\cong K_{S_i}\)
give
\[
 \int_X S_i c_2(TX)
 =\int_{S_i}\bigl(c_2(TS_i)-c_1(TS_i)^2\bigr)
 =\ell-K_{S_i}^2.
\]
Indeed, the Euler characteristic of \(S_i\) is its number of toric
fixed points, which equals \(\ell\). The formula follows by linearity
from the elementary flows.
\end{proof}

The contribution of the charged vacua, obtained by setting every
partition label to \(\varnothing\), is the canonical sea factor
\begin{equation}
\label{eq:canonical-prefactor}
P_\Gamma(\bn;Q,q)
=
\prod_eQ_e^{r_e(\bn)^2/2}
\exp\left(\frac{\pi\ii}{2}\sum_e(f_e-1)r_e(\bn)^2\right)
q^{K_\Gamma(\bn)/6-U_\Gamma(\bn)/24}.
\end{equation}

The operator \([\bXi^0]\) extracts the coefficient of
\(\Xi_1^0\cdots\Xi_{\fg}^0\). The normalization is
\begin{equation}
\label{eq:scalar-ct}
\frac{[\bXi^0]Z^{\mathrm{total}}(Q,p;\bXi)}
     {[\bXi^0]Z^{\mathrm{total}}(Q,0;\bXi)}
=\frac{Z_{\mathrm{vert}}(Q,p)}{Z_{\mathrm{vert}}(Q,0)}.
\end{equation}

\begin{prop}[The fixed-flux coefficient]
\label{prop:scalar-sewing}
For the scalar network of Definition~\ref{defn:networks}, every compact
integral flow \(\bn=\sum_jn_jc_j\) satisfies
\begin{equation}
\label{eq:main-shift}
Z^{(\bn)}(Q,p)=P_\Gamma(\bn;Q,q)\,
Z_{\mathrm{vert}}\!\left(
 (q^{A_e(\bn)}Q_e)_e,
 (q^{k\ell_\alpha(\bn)}p_{\alpha,k})_{\alpha,k}\right).
\end{equation}
\end{prop}
\begin{proof}
\emph{Internal edges.} Fix \(\bn\) and a partition labeling in
\eqref{eq:trace-expanded}. The eigenvalues in \eqref{eq:fock-spectrum}
give the edge weight \eqref{eq:diagonal-edge} as
\begin{equation}
\label{eq:wyz-edge-coefficient}
E_e(\mu,r)=Q_e^{|\mu|+r^2/2}e^{\pi\ii(f_e-1)(|\mu|+r^2/2)}q^{f_e(\kappa_\mu/2+r|\mu|+r^3/6-r/24)}.
\end{equation}
For \(r=r_e(\bn)\), the partition-dependent factor relative to the neutral
edge weight is \(q^{f_e r|\mu|}\). The two endpoint vertices in
\eqref{eq:canonical-local} supply \(q^{(\ell_{e_+}+\ell_{e_-})|\mu|}\),
since \(|\mu^\transpose|=|\mu|\). Their exponents add to
\(A_e(\bn)|\mu|=(\ell_{e_+}+\ell_{e_-}+f_e r)|\mu|\), replacing
\(Q_e^{|\mu|}\) by \((q^{A_e(\bn)}Q_e)^{|\mu|}\).

\emph{External legs.} The framing weight on \(\alpha\) is the one in
\eqref{eq:tree-kernel}. The incident vertex contributes the additional
factor \(q^{\ell_\alpha(\bn)|\lambda_\alpha|}\). By Schur homogeneity,
\[
 q^{\ell_\alpha(\bn)|\lambda_\alpha|}s_{\lambda_\alpha}(p_\alpha)
 =s_{\lambda_\alpha}\bigl((q^{k\ell_\alpha(\bn)}p_{\alpha,k})_{k\ge1}\bigr).
\]

\emph{Remaining factors.} The factors independent of the partitions are
obtained by setting all partitions to \(\varnothing\). Their product is
\(P_\Gamma(\bn;Q,q)\) in \eqref{eq:canonical-prefactor}. The sum over
partitions is now the ordinary framed topological vertex partition function \(Z_{\mathrm{vert}}\) with the two
substitutions above, giving \eqref{eq:main-shift}.
\end{proof}

\subsection{An explicit formula in all independent fluxes}

We now express the sewing formula in the primitive height basis
\(c_1,\ldots,c_{\fg}\), with compact invariant divisors
\(S_1,\ldots,S_{\fg}\), fixed in Setup~\ref{defn:graph}. Thus
\[
\bn=\sum_{j=1}^{\fg} n_jc_j,\qquad D_{\bn}=\sum_{j=1}^{\fg} n_jS_j.
\]
The geometric assumptions and wall framings are those of
Setup~\ref{defn:graph}. Define the finite integral data
\begin{equation}
\label{eq:flux-data}
\begin{aligned}
r_{ej}&=r_e(c_j),&
a_{ej}&=A_e(c_j)=-S_j\cdot C_e,\\
b_{\alpha j}&=\ell_\alpha(c_j),&
U_j&=U_\Gamma(c_j),\\
J_{ij}&=\sum_e(f_e-1)r_{ei}r_{ej},&
\kappa_{ijk}&=\int_XS_iS_jS_k.
\end{aligned}
\end{equation}
Here \(r=(r_{ej})\) denotes the edge-by-cycle matrix. For an external flag dual
to a boundary edge, \(b_{\alpha j}=-1\) if its opposite vertex
corresponds to \(S_j\); all other entries are zero. In particular, a
boundary opposite vertex gives a zero row. Write
\[
(r\bn)_e=\sum_jr_{ej}n_j,\qquad
(a\bn)_e=\sum_ja_{ej}n_j,\qquad
(b\bn)_\alpha=\sum_jb_{\alpha j}n_j.
\]

\begin{thm}[The all-flux total partition function]
\label{thm:multivariable-wyz}
For the smooth toric threefold and scalar network above, every
\(\bn\in\Z^{\fg}\) has fixed-flux coefficient
\begin{equation}\label{eq:all-flux-explicit}
\begin{split}
Z^{(\bn)}(Q,p)
={}&\left(\prod_eQ_e^{(r\bn)_e^2/2}\right)
e^{\pi\ii\bn^{\transpose}J\bn/2}
q^{\frac16\sum_{i,j,k=1}^{\fg}\kappa_{ijk}n_in_jn_k
      -\frac1{24}\sum_{j=1}^{\fg}U_jn_j}\\
&\quad\cdot Z_{\mathrm{vert}}
\left((q^{(a\bn)_e}Q_e)_e,
       (q^{k(b\bn)_\alpha}p_{\alpha,k})_{\alpha,k}\right).
\end{split}
\end{equation}
The all-flux total partition function is
\[
Z^{\mathrm{total}}(Q,p;\bXi)
=\sum_{\bn\in\Z^{\fg}}\bXi^{-\bn}Z^{(\bn)}(Q,p).
\]
It equals the joint trace \eqref{eq:joint-trace} for every choice of
spanning tree. All identities hold in the completion of
Definition~\ref{defn:networks}, retaining the full closed coefficient.
\end{thm}

\begin{proof}
Apply Proposition~\ref{prop:scalar-sewing} to \(\bn=\sum_j n_jc_j\).
By \eqref{eq:flux-data}, \(\ell_\alpha(\bn)=(b\bn)_\alpha\).
Lemma~\ref{lem:flow-intersections} gives \(A_e(\bn)=-D_{\bn}\cdot C_e=(a\bn)_e\) and
\[
 K_\Gamma(\bn)=\int_X\Bigl(\sum_j n_jS_j\Bigr)^3
 =\sum_{i,j,k=1}^{\fg}\kappa_{ijk}n_in_jn_k.
\]
In the prefactor \eqref{eq:canonical-prefactor}, substitute
\(r_e(\bn)=(r\bn)_e\) and \(U_\Gamma(\bn)=\sum_j U_jn_j\).
Since \(\sum_e(f_e-1)(r\bn)_e^2=\bn^\transpose J\bn\), this gives
\eqref{eq:all-flux-explicit}. Summing coefficientwise with weight
\(\bXi^{-\bn}\) gives the all-flux total partition function, whose trace
\eqref{eq:trace-expanded} is independent of the spanning tree by
Lemma~\ref{lem:spanning-tree}.
\end{proof}

\section{Open Gromov--Witten theory}
\label{sec:gw-ctc}
\subsection{Equivariant Gromov--Witten invariants}
\label{subsec:gw-definition}

\begingroup
\let\ST\St
\let\RT\Rt
\let\bST\bSt
\renewcommand{\bSTQ}{\bST[\![\tQ,\tau'']\!]}
\newcommand{\double}[1]{\left\llangle #1\right\rrangle}
Given $g, n \in \bZ_{\ge 0}$ and $\beta \in E(\cX)$, let $\Mbar_{g,n}(\cX, \beta)$ be the moduli space of genus-$g$, $n$-pointed, degree-$\beta$ twisted stable maps to $\cX$. For $i = 1, \dots, n$, let $\ev_i\colon \Mbar_{g,n}(\cX,\beta)\to \cI\cX$ be the evaluation map
at the $i$-th marked point. The $\bT'$-action on $\cX$ induces
$\bT'$-actions on the moduli space $\Mbar_{g,n}(\cX,\beta)$ and on the inertia stack $\cI\cX$, and
the evaluation map $\ev_i$ is $\bT'$-equivariant. Similarly, we can define the moduli space $\Mbar_{g,n}(X,\beta)$.

For $i=1,\dots,n$, let $\bL_i$ be the $i$-th tautological line bundle over $\Mbar_{g,n}(X, \beta)$ formed
by the cotangent line at the $i$-th marked point. Define the $i$-th descendant class $\psi_i$ as
$$
\psi_i \coloneqq c_1(\bL_i)\in H^2(\Mbar_{g,n}(X, \beta);\bQ).
$$
The $\bT'$-action on $X$ induces a $\bT'$-action on
$\Mbar_{g,n}(X, \beta)$, and we choose a $\bT'$-equivariant
lift $\psi_i^{\bT'}\in H^2_{\bT'}(\Mbar_{g,n}(X, \beta);\bQ)$
of $\psi_i$. Consider the map $p\colon \Mbar_{g,n}(\cX, \beta)\to \Mbar_{g,n}(X, \beta)$ induced by $\cX\to X$, which is $\bT'$-equivariant. For $i=1,\dots,n$, let
$$
\hat{\psi}_i \coloneqq p^*\psi_i \in H^2(\Mbar_{g,n}(\cX, \beta);\bQ), \quad 
\hat{\psi}_i^{\bT'} \coloneqq p^*\psi_i^{\bT'} \in H^2_{\bT'}(\Mbar_{g,n}(\cX, \beta);\bQ).
$$

Let $\gamma_1,\dots, \gamma_n\in H_{\bT'}^*(\cX,\bC)$ and $a_1,\dots,a_n\in \bZ_{\ge 0}$. We define the genus-$g$, degree-$\beta$, $\bT'$-equivariant \emph{descendant Gromov-Witten invariant}
\begin{align*}
	\langle \tau_{a_1}(\gamma_1), \dots, \tau_{a_n}(\gamma_n)\rangle^{\cX,\bT'}_{g,n,\beta} & = 
	\langle \gamma_1\hat{\psi}^{a_1}, \dots,\gamma_n\hat{\psi}^{a_n}\rangle^{\cX,\bT'}_{g,n,\beta}\\
	& \coloneqq \int_{[\Mbar_{g,n}(\cX, \beta)^{\bT'}]^{w,\bT'}} \frac{\iota^*\big(\prod_{i=1}^n \ev_i^*(\gamma_i)(\hat{\psi}_i^{\bT'})^{a_i}\big)}{e_{\bT'}(N^\vir)}
	\quad \in \ST= \bC(\su_1,\su_2)
\end{align*}
where $\Mbar_{g,n}(\cX, \beta)^{\bT'}$ is the $\bT'$-fixed locus, $e_{\bT'}(N^\vir)$ is the $\bT'$-equivariant Euler class of the virtual normal bundle of $\Mbar_{g,n}(\cX,\beta)^{\bT'}$ in $\Mbar_{g,n}(\cX,\beta)$, $[\Mbar_{g,n}(\cX, \beta)^{\bT'}]^{w,\bT'}$ is the weighted virtual fundamental class, and $\iota\colon  \Mbar_{g,n}(\cX, \beta)^{\bT'}\hookrightarrow \Mbar_{g,n}(\cX, \beta)$ is the inclusion map. The invariant
$$
\langle \gamma_1,\dots, \gamma_n \rangle_{g,n,\beta}^{\cX,\bT'}\coloneqq\langle \tau_0(\gamma_1), \dots, \tau_0(\gamma_n)\rangle^{\cX,\bT'}_{g,n,\beta}   %\coloneqq\left\langle \tau_0(\gamma_1) \cdots \tau_0(\gamma_n)\right\rangle_{g,n,\beta}^{\cX,\bT'}.
$$
is called the genus-$g$, degree-$\beta$ \emph{primary Gromov-Witten invariant}.
We adopt the following convention for unstable integrals:
\begin{equation}\label{eqn:Unstable}
	\left\langle \frac{b}{w-\hat{\psi}} \right\rangle^{\cX,\bT'}_{0,1,0} = w(\one,b)_{\cX,\bT'}, \quad 
    \left\langle a,\frac{b}{w-\hat{\psi}} \right\rangle^{\cX,\bT'}_{0,2,0} = (a,b)_{\cX,\bT'}, \quad
	\left\langle \frac{a}{w_1-\hat{\psi}},\frac{b}{w_2-\hat{\psi}} \right\rangle^{\cX,\bT'}_{0,2,0} = \frac{(a,b)_{\cX,\bT'}}{w_1 + w_2}.
\end{equation}

% Let $\NE(\cX) \subset H_2(\cX;\bR)=H_2(X;\bR)$ be the Mori cone generated by effective curve classes in $X$, and $E(\cX)$ denote the semigroup $\NE(\cX)\cap H_2(X;\bZ)$. 
Define the Novikov ring
$$
	\nov\coloneqq\widehat{\bC[E(\cX)]}= \left\{ \sum_{\beta \in E(\cX)} c_\beta Q^\beta: c_\beta\in \bC \right\}.
$$
% where $Q$ is the Novikov variable.
For $\gamma_1,\dots,\gamma_n\in H^*_{\CR,\bT'}(\cX)\otimes_\RT \bST$ and $a_1,\dots, a_n\in \bZ_{\ge 0}$, define the following generating function
$$
\thinmuskip=1.5mu \medmuskip=3mu \thickmuskip=3mu
	\left\llangle  \tau_{a_1}(\gamma_1), \dots, \tau_{a_n}(\gamma_n) \right\rrangle^{\cX,\bT'}_{g,n} = 
	\left\llangle  \gamma_1\hat{\psi}^{a_1},  \dots, \gamma_n\hat{\psi}^{a_n} \right\rrangle^{\cX,\bT'}_{g,n}
	\coloneqq\sum_{m \ge 0} \sum_{\beta \in E(\cX)}\frac{Q^\beta}{m!} \left\langle
	\gamma_1\hat{\psi}^{a_1}, \dots, \gamma_n\hat{\psi}^{a_n}, t^m \right\rangle^{\cX,\bT'}_{g,n+m,\beta}
$$
where $t\in H^*_{\CR,\bT'}(\cX)\otimes_{R_\bT}\bST$. We adopt the convention \eqref{eqn:Unstable} in the correlators $\double{-}^{\cX,\bT'}_{0,1}$ and $\double{-}^{\cX,\bT'}_{0,2}$.
We choose an $\ST$-basis $\{ T_i: i=0,1,\dots,E-1\}$ of $H^*_{\CR,\bT'}(\cX;\ST)$ such that
$$
T_0= \text{$\one$},\qquad T_a=\bar{D}_{3+a}^{\bT'} \quad \text{for  $a=1,\dots,\fp'$},\qquad
T_a= \text{$\one_{b_{3+a}}$} \quad \textup{for $a=\fp'+1,\dots, \fp$}
$$
and that for $i=\fp+1,\dots,E-1$, $T_i$ is of the form $T_aT_b$ for some $a,b\in \{1,\dots, \fp\}$.
Here $E=1+\fp+\fg$. Write $t=\sum_{i=0}^{E-1}\tau_i T_i$, and let $\tau'=(\tau_1,\dots, \tau_{\fp'})$,
$\tau''=(\tau_0, \tau_{\fp'+1},\dots, \tau_{E-1})$.
By the divisor equation,
% \begin{equation}\label{eqn:divisor}
$$
	\left\llangle  \gamma_1\hat{\psi}^{a_1},  \dots, \gamma_n\hat{\psi}^{a_n} \right\rrangle^{\cX,\bT'}_{g,n}
	=\sum_{m=0}^\infty \sum_{\beta \in E(\cX)}\frac{\tQ^\beta}{m!} \left\langle
	\gamma_1\hat{\psi}^{a_1}, \dots, \gamma_n\hat{\psi}^{a_n}, (t'')^m \right\rangle^{\cX,\bT'}_{g,n+m,\beta} \quad \in \bSTQ
$$
% \end{equation}
where $\tQ^\beta = Q^\beta \exp(\sum_{a=1}^{\fp'}\tau_a \langle T_a, \beta \rangle)$ and $t'' = \tau_0 T_0 + \sum_{i=\fp'+1}^{E-1}\tau_i T_i$. In particular, the restriction to $Q=1$ is well-defined.
\par\endgroup

The connected
primary potentials and the closed partition function are
\begin{equation}
\label{eq:gw-potentials}
F_g^{\mathcal X}(\mathbf t,Q)=\sum_{d,m}\frac{Q^d}{m!}\langle\mathbf t^m\rangle^{\mathcal X,\bT'}_{g,m,d},
\qquad
Z_{\mathrm{GW}}^{\mathcal X}=\exp\!\left(\sum_{g\geq0}\hbar^{2g-2}F_g^{\mathcal X}\right).
\end{equation}
The sums use stable-map invariants and the usual genus-zero unstable
conventions. Replacing each insertion by
\(\mathbf t(\widehat\psi)=\sum_{k\geq0}\mathbf t_k\widehat\psi^k\)
defines the descendant potentials. We retain the degree-zero terms.

As in Section~\ref{subsec:chen-ruan}, \(\dim H^2_{\mathrm{CR}}(\mathcal X;\C)=\fp\).
The untwisted part has dimension \(\dim H^2(X;\C)=\fp'\). The small phase space consists of primary
insertions in degrees zero and two. Choose its degree-two basis consisting of ordinary
divisors \(\overline H_a\), \(1\leq a\leq \fp'\), and age-one sector
units \(\mathbf1_{b_{3+a}}\), \(\fp'<a\leq \fp\). On the small phase
space write
\begin{equation}
\label{eq:small-phase}
\tau=\tau_0\mathbf1+\tau'+\tau_{\mathrm{orb}},\qquad\tau'=\sum_{a=1}^{\fp'}\tau_a\overline H_a^{\bT'},\qquad
\tau_{\mathrm{orb}}=\sum_{a=\fp'+1}^\fp\tau_a\mathbf1_{b_{3+a}}.
\end{equation}
Here \(\mathbf1\) is the untwisted unit, and
\(b_{3+a}\) labels the age-one sector with unit \(\mathbf1_{b_{3+a}}\);
the corresponding lattice vectors are specified below.
The scalar \(\tau_0\) may include equivariant parameters. The divisor
equation combines Novikov variables and divisor insertions into
\(\widetilde Q^d=Q^d\exp\langle\tau',d\rangle\), together with the
classical terms. 

\subsection{The toric \texorpdfstring{$I$}{I}-function and the mirror map}
\label{subsec:i-function}

Let \(N\cong\Z^3\) be the lattice of one-parameter subgroups of
the torus, and let \(\Sigma\) be the fan of \(\mathcal X\).
Write \(\Sigma(k)\) for its \(k\)-dimensional cones. Take the
extended stacky fan sequence
\[
0\longrightarrow\mathbb L\xrightarrow{\psi}\tN
\xrightarrow{\phi}N\longrightarrow0,
\qquad \phi(\tilde{b}_i)=b_i.
\]
Here \(\{\tilde{b}_i\}\) is the standard basis of \(\tN\cong\Z^{3+\fp}\),
\(\mathbb L\) is the lattice of relations among the \(b_i\), and
\(\mathbb L^\vee=\operatorname{Hom}(\mathbb L,\Z)\).
Write \(b_i=(v_i,1)\) in the height-one plane. The convex hull of the \(v_i\) is the toric
polygon \(P\). The indices \(1,\ldots,3+\fp'\) are the rays of the
fan, and the remaining indices are the extra age-one vectors. The
characters \(D_i\in\mathbb L^\vee\) are given by
\(D_i=\psi^\vee(\tilde{b}_i^\vee)\), where \(\{\tilde{b}_i^\vee\}\) is the
basis of \(\tN^\vee\) dual to \(\{\tilde{b}_i\}\). For an actual ray,
its image \(\overline D_i\in H^2(\mathcal X)\) is the class of
the corresponding invariant divisor. In the smooth setting of
Section~\ref{sec:fermionic}, we identify this class with the divisor
\(D_i\); the compact members, after reindexing, are \(S_j\).
Extra age-one indices label twisted sectors.
Choose the nef basis \(H_1,\ldots,H_\fp\) of
\(\mathbb L^\vee_\Q\), with
\(H_a=D_{3+a}\) for \(a>\fp'\), and put
\[
D_i=\sum_{a=1}^\fp m_i^{(a)}H_a,\qquad
q^\beta=\prod_{a=1}^\fp q_a^{\langle H_a,\beta\rangle}.
\]
For \(\beta\in\mathbb K_{\mathrm{eff}}\), use the box element \(v(\beta)\)
and its sector unit \(\one_{v(\beta)}\) from Sections~\ref{subsec:inertia-cr} and~\ref{subsec:chen-ruan}, respectively.
Choose compatible equivariant lifts
\(\overline D_i^{\bT'}\) and \(\overline H_a^{\bT'}\).

Here \(t_0\) is the coordinate along the untwisted unit, and
\(z\) is the formal variable of cohomological degree two.
The small equivariant \(I\)-function is
\begin{equation}
\label{eq:toric-i-function}
\begin{split}
I_{\bT'}(t_0,q,z)={}&e^{(t_0+\sum_{a=1}^{\fp'}\overline H_a^{\bT'}\log q_a)/z}
\sum_{\beta\in\mathbb K_{\mathrm{eff}}}q^\beta
\prod_{i=1}^{3+\fp'}
\frac{\displaystyle\prod_{m=\lceil\langle D_i,\beta\rangle\rceil}^{\infty}
 (\overline D_i^{\bT'}+(\langle D_i,\beta\rangle-m)z)}
{\displaystyle\prod_{m=0}^{\infty}
 (\overline D_i^{\bT'}+(\langle D_i,\beta\rangle-m)z)}\\
&\qquad\cdot\prod_{i=4+\fp'}^{3+\fp}
\frac{\displaystyle\prod_{m=\lceil\langle D_i,\beta\rangle\rceil}^{\infty}
 (\langle D_i,\beta\rangle-m)z}
{\displaystyle\prod_{m=0}^{\infty}(\langle D_i,\beta\rangle-m)z}
\mathbf1_{v(\beta)}.
\end{split}
\end{equation}

Let \(\{\phi_\mu\}\), \(\{\phi^\mu\}\) be dual bases for the
equivariant orbifold pairing. In the convention \(Q=1\), the small
\(J\)-function is
\begin{equation}
\label{eq:small-j-function}
J_{\bT'}(\tau,z)=\mathbf1+\frac{\tau}{z}+\sum_{d,m,\mu}^{\rm{stable}}\frac{1}{m!}
\left\langle\tau^m,\frac{\phi_\mu}{z(z-\widehat\psi)}
\right\rangle^{\mathcal X,\bT'}_{0,m+1,d}\phi^\mu.
\end{equation}
The fraction is expanded in \(z^{-1}\); the first two terms give the
degree-zero unstable contributions.

\begin{samepage}
\begin{thm}[Toric mirror theorem]
\label{thm:toric-mirror}
For \(\mathcal X\) as above, the equality
\[
J_{\bT'}(\tau(t_0,q),z)=I_{\bT'}(t_0,q,z)
\]
holds under the closed mirror map determined by
\[
I_{\bT'}(t_0,q,z)
=\mathbf1+z^{-1}\tau(t_0,q)+O(z^{-2}).
\]
\end{thm}
\end{samepage}

We record the coordinates explicitly. For an actual ray index \(i\),
let
\[
\begin{split}
\Omega_i&=\{\beta\in\mathbb K_{\mathrm{eff}}:v(\beta)=0,\ \langle D_i,\beta\rangle<0,\ \langle D_j,\beta\rangle\geq0\ (j\ne i)\},
\\
A_i(q)&=\sum_{\beta\in\Omega_i}q^\beta\frac{(-1)^{-\langle D_i,\beta\rangle-1}(-\langle D_i,\beta\rangle-1)!}{\prod_{j\ne i}\langle D_j,\beta\rangle!}.
\end{split}
\]
For an extra index \(i>3+\fp'\), put
\[
\begin{split}
\Omega_i&=\{\beta\in\mathbb K_{\mathrm{eff}}:v(\beta)=b_i,\ \langle D_j,\beta\rangle\notin\Z_{<0}\text{ for all }j\},\\
A_i(q)&=\sum_{\beta\in\Omega_i}q^\beta\prod_{j=1}^{3+\fp}\frac{\displaystyle\prod_{m=\lceil\langle D_j,\beta\rangle\rceil}^{\infty}(\langle D_j,\beta\rangle-m)}
{\displaystyle\prod_{m=0}^{\infty}(\langle D_j,\beta\rangle-m)}.
\end{split}
\]
Write \(\overline D_i^{\bT'}=\sum_{a\leq \fp'}m_i^{(a)}
\overline H_a^{\bT'}+w_i\mathbf1\), with \(w_i\) the equivariant
scalar part in the chosen lifts. Then
\begin{equation}
\label{eq:explicit-closed-mirror-map}
\tau_0=t_0+\sum_{i=1}^{3+\fp'}w_iA_i,\qquad
\tau_a=
\begin{cases}
\log q_a+\sum_{i=1}^{3+\fp'}m_i^{(a)}A_i,&a\leq \fp',\\
A_{3+a},&a>\fp'.
\end{cases}
\end{equation}
In particular, the ordinary coordinates have logarithmic leading
terms, while \(\tau_a=q_a+O(q_{\mathrm{orb}}^2)
+O(q_{\mathrm K})\) for \(a>\fp'\). Here
\(q_{\mathrm K}=(q_1,\ldots,q_{\fp'})\) and
\(q_{\mathrm{orb}}=(q_{\fp'+1},\ldots,q_\fp)\).

\subsection{Mirror curves and \texorpdfstring{$A$}{A}-periods}
\label{subsec:a-periods}

In lattice coordinates \(v_i=(v_{i,1},v_{i,2})\), the mirror curve is
\begin{equation}
\label{eq:mirror-curve}
C_q=\{H(X,Y;q)=0\}\subset(\C^*)^2,
\qquad
H=\sum_{i=1}^{3+\fp}a_i(q)X^{v_{i,1}}Y^{v_{i,2}}.
\end{equation}
The coefficients \(a_i=a_i(q)\) satisfy
\(\prod_i a_i^{\langle D_i,\beta\rangle}=q^\beta\)
for \(\beta\in\mathbb L\). Common rescaling and changes of the
torus coordinates remove three redundant coefficients. Over the
regular locus its smooth compactification \(\overline C_q\)
has genus \(\fg=|\Int(P)\cap\Z^2|\).

On the logarithmic cover put \(x=-\log X\) and \(y=-\log Y\).
For a primitive framing vector \((\mathsf{a},\mathsf{b})\) with \(\mathsf{a}\ne0\), let
\(\su_1=\mathsf{a}\su,\ \su_2=\mathsf{b}\su\) be its equivariant weights and set \(\mathsf{f}=\mathsf{b}/\mathsf{a}\).
Following \cite[Sections~4.2--4.3]{FLYZ26}, we use the spectral functions
\begin{equation}
\label{eq:liouville-form}
\hat{x}=\su_1 x+\su_2 y,\qquad \hat{y}=\frac{y}{\su_1},\qquad
\Phi=\hat{y}\,d\hat{x}=y\,(dx+\mathsf{f}\,dy).
\end{equation}
At \(\su=1\), the monomial \(X^{\mathsf{a}}Y^{\mathsf{b}}=e^{-\hat{x}}\) is single-valued.
On a chosen branch the normalized coordinate is \(XY^{\mathsf{f}}=e^{-\hat{x}/\mathsf{a}}\).
The form \(\Phi\)
is the reduction of the holomorphic three-form of the mirror
threefold to its mirror curve. Its periods measure the complexified
K\"ahler parameters of \(\mathcal X\).

The relevant local system is
\[
    K_1(C_q;\C)=\ker\!\left(H_1(C_q;\C)\longrightarrow H_1((\C^*)^2;\C)\right).
\]
It has dimension \(\fp+\fg\). The construction in
\cite[Section~5.9]{FLZ20} supplies flat cycles
\(A_1,\ldots,A_\fp\) and their lifts
\(\widetilde A_a\) to the logarithmic cover. The cycles
include directions around punctures. Their lifts and branches are
fixed by the large-radius logarithms, the orbifold monodromy
characters, and the zero constants in the regular orbifold periods.

\begin{samepage}
\begin{prop}
\label{prop:period-mirror-map}
For the normalized flat cycles just described, the non-equivariant
closed mirror map is
\begin{equation}
\label{eq:a-period-mirror-map}
\tau_a(q)=\frac{1}{2\pi\ii}\int_{\widetilde A_a}\Phi,\qquad 1\leq a\leq \fp.
\end{equation}
These period integrals equal the coordinates in
\eqref{eq:explicit-closed-mirror-map}.
\end{prop}
\end{samepage}

\subsection{Open Gromov-Witten theory}
\label{subsec:open-gw-theory}
Let \(\cX\) be a semi-projective toric Calabi--Yau 3-orbifold with a common
framing satisfying Assumption~\ref{ass:generic-common-framing}. Fix \(g\geq0\),
\(n\geq1\), and an ordered list of phases
\(\boldsymbol\eta_i=(\tau_i,\eta_i)\in J_\Sigma\) as in
Section~\ref{subsec:toric-branes}. A brane is effective if \(\fm_\tau=1\)
and ineffective if \(\fm_\tau>1\). The \(i\)-th boundary has winding
\(\mu_i\in\Z\setminus\{0\}\) and monodromy \(\lambda_i\in G_{\tau_i}\).
For an outer brane, \(\mu_i>0\) and \(\f_{i,+}\) is its unique flag.
For an inner brane, use \(\f_{i,+}\) when \(\mu_i>0\) and \(\f_{i,-}\)
when \(\mu_i<0\), with \(\mathsf{a}_{\f_{i,+}}>0\).
For \(\beta\in E(\cX)\) the resulting relative class is
\[
 \beta+\sum_{i=1}^n|\mu_i|[\alpha_{\f_{i,\pm}}]\in E(\cX,\cL).
\]

For \(m\in\Z\setminus\{0\}\), put
\(\omega_m=e^{2\pi\ii/m}\) and \(\xi_m=e^{-\pi\ii/m}\).
At a flag \(\f=(\tau,\sigma)\), the character on the third tangent line
identifies \(G_\tau\) with \(\bmu_{\fm_\tau}\). For \(\lambda\in G_\tau\)
and \(\eta\in G_\tau^*\), take the integer representatives
\[
 \lambda=\omega_{\fm_\tau}^{\bar\lambda},\qquad
 \eta(\omega_{\fm_\tau}^{k})=\omega_{\fm_\tau}^{\bar\eta k},
 \qquad 0\leq\bar\lambda,\bar\eta<\fm_\tau .
\]
Choose the identification \(\pi_1(\cL_\tau)\cong\Z\times G_\tau\) for
which the homomorphism to the stabilizer at \(\fp_\sigma\) is
\[
 \begin{aligned}
 h\colon\pi_1(\cL_\tau)\cong\Z\times G_\tau&\longrightarrow G_\sigma=N/N_\sigma,
 \\
 (d,\lambda)&\longmapsto d e_1^{\f}-\bar\lambda e_2^{\f}+N_\sigma,\qquad N_\sigma=\sum_{j\in I'_\sigma}\Z b_j .
 \end{aligned}
\]
Use the signed coefficient \(\mathsf{a}_{\f}\) and the local framing
\(\mathsf{f}_{\f}=\mathsf{b}_{\f}/\mathsf{a}_{\f}\) of
Section~\ref{subsec:common-framing}. Let \(\{x\}=x-\lfloor x\rfloor\).
For \(d\in\Z\), the twisting factors are defined as in
\cite[Sections~3.4.1--3.4.2]{FLYZ26}.
\begin{subequations}\label{eq:open-twisting-factors}
For an outer brane with unique flag \(\f\), set
\begin{equation}\label{eq:open-twisting-outer}
 \varepsilon_\eta^{\f}(d,\lambda)
 \coloneqq
 \xi_{\mathsf{a}_{\f}}^{\mathsf{a}_{\f}
       \left\{-\frac{d}{\mathsf{a}_{\f}}\right\}}
 \left(\xi_{\mathsf{a}_{\f}\fm_\tau}
       \omega_{\mathsf{a}_{\f}\fm_\tau}^{\bar\eta}\right)^{
       \mathsf{a}_{\f}\fm_\tau
       \left\{-\frac{d\mathsf{f}_{\f}}{\fm_\tau}
               -\frac{\bar\lambda}{\fm_\tau}\right\}} .
\end{equation}
For an inner brane, positive winding selects the flag \(\f_+\), with
\begin{equation}\label{eq:open-twisting-inner-positive}
 \varepsilon_\eta^{\f_+}(d,\lambda)
 \coloneqq
 \xi_{\mathsf{a}_{\f_+}}^{\mathsf{a}_{\f_+}
       \left\{-\frac{d}{\mathsf{a}_{\f_+}}\right\}}
 \left(\xi_{\mathsf{a}_{\f_+}\fm_\tau}
       \omega_{\mathsf{a}_{\f_+}\fm_\tau}^{\bar\eta}\right)^{
       \mathsf{a}_{\f_+}\fm_\tau
       \left\{-\frac{d\mathsf{f}_{\f_+}}{\fm_\tau}
               -\frac{\bar\lambda}{\fm_\tau}\right\}} .
\end{equation}
Negative winding selects the opposite flag \(\f_-\), with
\begin{equation}\label{eq:open-twisting-inner-negative}
 \varepsilon_\eta^{\f_-}(d,\lambda)
 \coloneqq
 \xi_{\mathsf{a}_{\f_-}}^{\mathsf{a}_{\f_-}
       \left\{-\frac{d}{\mathsf{a}_{\f_-}}\right\}}
 \left(\xi_{\mathsf{a}_{\f_-}\fm_\tau}
       \omega_{\mathsf{a}_{\f_-}\fm_\tau}^{\bar\eta}\right)^{
       -\mathsf{a}_{\f_-}\fm_\tau
       \left\{-\frac{d\mathsf{f}_{\f_-}}{\fm_\tau}
               -\frac{\bar\lambda}{\fm_\tau}\right\}} .
\end{equation}
\end{subequations}
At the \(i\)-th boundary the argument of the twisting factor is \(d=|\mu_i|\).

For \(d>0\) and \(\lambda\in G_\tau\), the normalized tangent weights at
\(\f=(\tau,\sigma)\) are
\[
\begin{aligned}
 w_j^{\f}&=\left.\frac{\sw_{\f,j}}{\su_1^{\f}}\right|_{\bT_{\mathsf{f}}},
       \qquad j=1,2,3,\\
 (w_1^{\f},w_2^{\f},w_3^{\f})&=\left(\frac{1}{\fr_{\f}},
         \frac{\fs_{\f}+\fr_{\f}\mathsf{f}_{\f}}{\fr_{\f}\fm_\tau},
        -\frac{\fs_{\f}+\fm_\tau+\fr_{\f}\mathsf{f}_{\f}}{\fr_{\f}\fm_\tau}\right).
\end{aligned}
\]
Let \(e^{2\pi\ii\epsilon_j^{\f}}\) be the eigenvalue of \(h(d,\lambda)\)
on the \(j\)-th tangent line at \(\fp_\sigma\), with
\(0\leq\epsilon_j^{\f}<1\). Then
\[
 \epsilon_1^{\f}=\{d w_1^{\f}\},\qquad
 \age(h(d,\lambda))=\sum_{j=1}^3\epsilon_j^{\f}.
\]
The disk factor is given by the calculation in \cite[Section~3.11]{FLT22}
with the sign convention of \cite[Remark~3.4]{FLYZ26},
\begin{equation}\label{eq:disk-factor}
  \begin{aligned}
  D_{\f,d,\lambda}
  =(-1)^{
        \left\lfloor d w_3^{\f}-\epsilon_3^{\f}\right\rfloor
        +\left\lceil\frac{d}{\mathsf{a}_{\f}}\right\rceil}
      \left(\frac{\su_1^{\f}}{d}\right)^{\age(h(d,\lambda))}
      \frac{\fr_{\f}}{d\,\lfloor d w_1^{\f}\rfloor!}
  %  &{}\times
      \prod_{a=1}^{\lfloor d w_1^{\f}\rfloor+\age(h(d,\lambda))-1}
      \left(\frac{d\,\sw_{\f,2}}{\su_1^{\f}}+a-\epsilon_2^{\f}\right).
  \end{aligned}
\end{equation}

At the \(i\)-th boundary write \(\f_i=(\tau_i,\sigma_i)=\f_{i,\pm}\)
for the flag selected by the winding, and \(h_\pm\) for \(h\) at that flag.
The inverse monodromy in the sector insertion is
\[
 h_\pm(|\mu_i|,\lambda_i)^{-1}
 =-|\mu_i|e_1^{\f_i}+\bar\lambda_i e_2^{\f_i}+N_{\sigma_i}
 \quad\text{in }G_{\sigma_i}.
\]
Let \(j_\sigma\colon\fp_\sigma\hookrightarrow\cX\) be the fixed-point
inclusion. Take the small-phase parameter \(\boldsymbol\tau\) of
\eqref{eq:small-phase}. With \(\ell\geq0\) interior insertions, the
localization formula of \cite[Section~3]{FLT22} gives
\begin{multline}\label{eq:multi-brane-localization}
 \big\langle(\boldsymbol\tau)^\ell\big\rangle_{
 g,\beta,(\mu_1,\lambda_1),\ldots,(\mu_n,\lambda_n)}\\
 =\left.
 \left(\prod_{i=1}^n D_{\f_i,|\mu_i|,\lambda_i}\right)
 \int_{[\Mbar_{g,n+\ell}(\cX,\beta)]^{\vir}}
 \frac{\displaystyle\prod_{i=1}^n\ev_i^*\!\left(j_{\sigma_i,*}\one_{h_\pm(|\mu_i|,\lambda_i)^{-1}}\right)
       \prod_{a=1}^{\ell}\ev_{n+a}^*(\boldsymbol\tau)}
      {\displaystyle\prod_{i=1}^n
       \left[\frac{\su_1^{\f_i}}{|\mu_i|}
       \left(\frac{\su_1^{\f_i}}{|\mu_i|}-\widehat\psi_i\right)\right]}
 \right|_{\bT_{\mathsf{f}}} .
\end{multline}
Here \(\one_{h_\pm(|\mu_i|,\lambda_i)^{-1}}\) is the unit of the indicated
sector of \(\fp_{\sigma_i}\). The unstable integrals use
\eqref{eqn:Unstable}.

\subsection{The multi-brane open Gromov--Witten potential}
\label{sec:open-GW-potential}
For a phase \(\boldsymbol\eta=(\tau,\eta)\), let \(\nabla\) be its flat
connection and let \(\omega_{\cX}\) be the K\"ahler form. The disk
\(\alpha_{\f}\) at a flag of \(\tau\) has open coordinate
\[
 \widetilde X_{\f,\eta}
 =\exp\!\left(\int_{\alpha_{\f}}(\boldsymbol\tau'-\omega_{\cX})\right)
   \operatorname{Hol}_{\nabla}(\partial\alpha_{\f}),
\]
where \(\boldsymbol\tau'\) is the divisor part of \(\boldsymbol\tau\).
Take \(\widetilde X_{\boldsymbol\eta}=\widetilde X_{\f,\eta}\) at the unique
outer flag or at the reference inner flag \(\f_+\). For an inner brane
write \(\widetilde X_\pm=\widetilde X_{\f_\pm,\eta}\).
The two disk boundaries have inverse holonomies, and their classes sum to
\([l_\tau]\). Thus \(\widetilde X_+\widetilde X_-
=Q^{[l_\tau]}e^{\int_{l_\tau}\boldsymbol\tau'}\), where
\(Q^{[l_\tau]}=e^{-\int_{l_\tau}\omega_{\cX}}\).
Specializing to \(t=\boldsymbol\tau,\ Q=1\) gives the monomial for winding \(-d<0\)
\[
 \widetilde X_+\widetilde X_-=e^{\int_{l_\tau}\boldsymbol\tau'},\qquad
 \widetilde X_-^d=e^{d\int_{l_\tau}\boldsymbol\tau'}\widetilde X_+^{-d}.
\]

Let \(\widetilde X_i\) be an independent copy of
\(\widetilde X_{\boldsymbol\eta_i}\) for the \(i\)-th boundary. The
multi-brane open Gromov--Witten potential is
\begin{multline}
\label{eq:open-potentials}
 F_{g,n}(\boldsymbol\tau;\widetilde X_1,\ldots,\widetilde X_n)
 =\sum_{\beta\in E(\mathcal X)}
   \sum_{\mu_i\in\Z_{\ne0}}\sum_{\lambda_i\in G_{\tau_i}}\sum_{\ell\geq0}
   \frac{\big\langle(\boldsymbol\tau)^\ell\big\rangle_{
       g,\beta,(\mu_1,\lambda_1),\ldots,(\mu_n,\lambda_n)}}{\ell!}
 \\[-1pt]
 {}\times\prod_{\mu_i>0}
   \Bigl(\varepsilon_{\eta_i}^{\f_{i,+}}(\mu_i,\lambda_i)
                    \widetilde X_i^{\mu_i}\Bigr)
 \prod_{\mu_i<0}
   \Bigl(\varepsilon_{\eta_i}^{\f_{i,-}}(-\mu_i,\lambda_i)
         e^{-\mu_i\int_{l_{\tau_i}}\boldsymbol\tau'}
                    \widetilde X_i^{\mu_i}\Bigr).
\end{multline}
Each outer winding is positive. For an inner brane the Laurent series
is taken in the Novikov completion, with the effective curve degree
\(d[l_{\tau_i}]\) attached to each negative winding \(\mu_i=-d\).

% Let ${\bf\alpha}=(\alpha_1,\dots,\alpha_n)$ be a tuple in open phase $J_\Si$. 
% Replace power sum $\widetilde{X}_i^d$ by $p_{\alpha_i,d}$,
% we also define the open Gromov-Witten potential with variables $(p_{\alpha,k})$ as 
% \begin{equation}
%       F_{g,n}(\tau;p)= \sum_{{\boldsymbol\alpha}\in J_\Sigma^n\atop {\alpha_i = (\tau_i,\eta_i)}}\sum_{d_i \in \bZ_{\neq 0}} \left[\prod_{i=1}^n\widetilde{X}_i^{d_i}\right]
%     F_{g,n}(\btau;\widetilde X_1,\ldots,\widetilde X_n)\prod_{i=1}^{n}p_{\alpha_i,d_i}.
% \end{equation}
% This formulation is consistent with the topological vertex partition function $Z_{\rm vert}(Q;p)$ reviewed in Section \ref{sec:gluing-rule-all-flux}.

\section{Nonperturbative topological recursion and the vertex correspondence}
\label{sec:np-tr}
In this section, we recall the nonperturbative topological recursion partition function in 
B-model. We then recall the BKMP remodeling theorem and the correspondence
of topological vertex and topological recursion in the semi-projective toric Calabi--Yau threefolds.
Then we lift this correspondence to the all-flux total partition function and nonperturbative topological recursion partition function.

\subsection{The nonperturbative topological recursion}
\label{subsec:np-definition}
The input of the Eynard--Orantin topological recursion is a set of spectral curve data:
$$    
      \cC = (C, \hat{x}(z), \hat{y}(z),B(z_1,z_2)),
$$ 
where $C$ is a Torelli Riemann surface of genus $\fg$ with punctures, $\hat{x}(z)$ and $\hat{y}(z)$ are two (possibly multi-valued)
functions over $C$ satisfying that:
\begin{itemize}
      \item $d\hat{x}(z)$ is a meromorphic differential with finitely many simple zeros $\{p_{\bsi}\}$.
      \item $d\hat{y}(z)$ is meromorphic and non-vanishing at the zeros of $d\hat{x}(z)$.
      \item $B(z_1,z_2)$ is the fundamental normalized differential of the second kind on $C$, also referred to as the Bergman kernel.
\end{itemize}
Let \(\overline C\) be a compactified Riemann surface of genus \(\fg\),
with an integral symplectic basis \((A_i,B_i)_{i=1}^{\fg}\) of $H_1(\overline C;\bZ)$, so
\(A_i\cdot A_j=B_i\cdot B_j=0\) and \(A_i\cdot B_j=\delta_{ij}\).
We fix the Bergman kernel as 
$$
    \oint_{A_i} B(z,\cdot) = 0.
$$In our case, the spectral curve $C$ is the toric mirror curve, the ramification points of $\hat{x}$ are indexed by \(I_\Sigma=\{(\sigma,\gamma):\sigma\in\Sigma(3),\ \gamma\in G_\sigma^*\}\).
Near \(p_{\bsi}\), choose a local coordinate \(\zeta_{\bsi}\).
The local conjugate point \(\bar z\) is determined by
\[
 \zeta_{\bsi}(z)^2=\hat{x}(z)-\hat{x}(p_{\bsi}),\qquad
 \zeta_{\bsi}(\bar z)=-\zeta_{\bsi}(z).
\]
With \(\Phi=\hat{y}\,d\hat{x}\), the recursion kernel is
\[
 K_{\bsi}(z_0,z)=\frac{\displaystyle\int_{\bar z}^z B(z_0,z')}
 {2\bigl(\Phi(z)-\Phi(\bar z)\bigr)}.
\]
A set of multi-differentials $\{\omega_{g,n}\}_{g,n\geq 0}$ are defined as follows. The initial data are directly given by spectral curve data:
$$
      \omega_{0,1}(z) = \hat{y}(z)d\hat{x}(z),\quad \omega_{0,2}(z_1,z_2) = B(z_1,z_2)
$$
For
\(2g-2+n+1>0\) put
\begin{equation}
\label{eq:tr-recursion}
\begin{split}
\omega_{g,n+1}(z_0,z_{[n]})
=\sum_{\bsi\in I_\Sigma}\operatorname{Res}_{z=p_{\bsi}}K_{\bsi}(z_0,z)
\Bigl(&\omega_{g-1,n+2}(z,\bar z,z_{[n]})\\
 &+\sum_{\substack{g_1+g_2=g\\J_1\sqcup J_2=[n]}}^{\prime}
 \omega_{g_1,|J_1|+1}(z,z_{J_1})
 \omega_{g_2,|J_2|+1}(\bar z,z_{J_2})\Bigr).
\end{split}
\end{equation}
Here \([n]=\{1,\ldots,n\}\), \(z_J=(z_j)_{j\in J}\), and
\(J_1\sqcup J_2\) means disjoint union. The recursion defines the
symmetric meromorphic \(n\)-forms \(\omega_{g,n}\).
The prime omits factors of type \((0,1)\); terms of negative genus
vanish. %For boundary expansions we set \(\omega_{0,1}=\Phi\).
For \(g\geq2\), the closed free energy is
\[
 \check F_g=\frac{1}{2-2g}\sum_{\bsi\in I_\Sigma}
 \operatorname{Res}_{z=p_{\bsi}}\omega_{g,1}(z)\int_{p_{\bsi}}^z\Phi.
\]
The unstable closed terms \(\check F_0,\check F_1\) are fixed
separately by the special-geometry normalization below.

A point $\alpha$ on $\overline C$ is a boundary point (also known as a puncture point) if $d\hat{x}(\alpha)=\infty$.
Let $\mathfrak P$ be the set of boundary points on $C$.
Near a boundary point $\alpha$, we choose a local coordinate $X_{\mathfrak b,\alpha}$ such that $X_{\mathfrak b,\alpha}(\alpha)=0$.
The subscript \(\mathfrak{b}\) denotes the boundary chart at the puncture labeled by \(\alpha\).

For the ordered boundary
labels \(\boldsymbol\alpha=(\alpha_1,\ldots,\alpha_n)\in \mathfrak P^n\),
let \(X_j=X_{\mathfrak{b},\alpha_j}(z_j)\) and pull back the differential
\(\omega_{g,n}\) to this product of disks. Its regular part is
\begin{equation}\label{eq:tr-boundary-expansion}
 \omega^{\rm reg}_{g;\boldsymbol\alpha}
 =\omega_{g,n}\big|_{\boldsymbol\alpha}
 -\delta_{(g,n),(0,1)}\Phi^{\rm sing}_{\alpha_1}
 -\delta_{(g,n),(0,2)}\delta_{\alpha_1,\alpha_2}
        \frac{dX_1\,dX_2}{(X_1-X_2)^2}.
\end{equation}
Here, the singular disk term $\Phi_\alpha^{\rm sing}$ consists of the polar and
logarithmic terms of \(\hat{y}\,d\hat{x}\) in this chart.
Let \(a_{g;\boldsymbol\alpha,\mathbf d}\) be the coefficient of
\(\prod_j d(X_j^{d_j})\) in the regular part, where
\(\mathbf d=(d_1,\ldots,d_n)\) and \(d_j\ge1\).
$$
  \omega_{g;\boldsymbol \alpha}^{\rm reg} = \sum_{d_1,\dots,d_n\geq1}
  a_{g;\boldsymbol{\alpha},{\bf d}} \prod_{j=1}^n dX_j^{d_j}.
$$
For
\(p=(p_{\alpha,d})_{\alpha\in \mathfrak P,d\ge1}\), define
\begin{equation}\label{eq:tr-power-sums}
 \check F_{g,n}(p)=
 \sum_{\boldsymbol\alpha\in \mathfrak P^n}\ \sum_{d_1,\ldots,d_n\ge1}
     a_{g;\boldsymbol\alpha,\mathbf d}\prod_{j=1}^n p_{\alpha_j,d_j}.
\end{equation}
Set \(\check F_{g,0}=\check F_g\). The perturbative topological recursion partition
function is
\begin{equation}\label{eq:gz-tr-partition}
 Z_{\mathrm{TR}}(p;\hbar)
 =\exp\left(\sum_{g,n\geq0}
 \frac{\hbar^{2g-2+n}}{n!}\check F_{g,n}(p)\right).
\end{equation}

For the toric Calabi--Yau \(3\)-orbifold \(\mathcal X\), we take the mirror
curve \(C_q\) of Section~\ref{subsec:a-periods}. Its smooth compactification
\(\overline C_q\) has genus \(\fg=|\operatorname{Int}(P)\cap N'|\), and
\(C_q\) has \(\fn=|\partial P\cap N'|\) punctures.
Let \(p:\widetilde C_q\to C_q\) be the logarithmic cover and
\(j:C_q\hookrightarrow\overline C_q\) the inclusion. Then
\[
 p_*H_1(\widetilde C_q;\C)
 =K_1(C_q;\C)
 =\ker\!\left(H_1(C_q;\C)\longrightarrow H_1((\C^*)^2;\C)\right).
\]

The normalized periods of the flat classes \(A_a=p_*\widetilde A_a\) give
the closed mirror coordinates \(\tau_a(q)\) of \eqref{eq:a-period-mirror-map}.
Their compact images span the Lagrangian subspace
\[
 j_*\operatorname{span}_{\C}\{A_1,\ldots,A_{\fp}\}
 \subset H_1(\overline C_q;\C)
\]
used to normalize \(B\) \cite[Section~5.9]{FLZ20}.

For a toric Calabi--Yau \(3\)-orbifold \(\mathcal X\), choose a basis
\(e_1,\ldots,e_{\fp}\) of \(H^2_{\mathrm{CR}}(\mathcal X;\C)\) whose first
\(\fg\) elements span the image of compactly supported Chen--Ruan cohomology.
The degree-two closed mirror map in the basis of \eqref{eq:small-phase}
and in the chosen basis is
\[
 \tau(q)=\sum_{a=1}^{\fp'}\tau_a(q)\overline H_a
       +\sum_{a=\fp'+1}^{\fp}\tau_a(q)\mathbf1_{b_{3+a}}
       =\sum_{i=1}^{\fp}t_i(q)e_i .
\]
Let \(M_{ai}\) be the coefficient of the \(a\)-th basis element in \(e_i\).
Then \(\tau_a(q)=\sum_i M_{ai}t_i(q)\). For each compact direction
\(1\le i\le\fg\), take the affine cycle
\(\mathsf{A}_i=\sum_a(M^{-1})_{ia}p_*\widetilde A_a\).
With the normalized lifts of \eqref{eq:a-period-mirror-map}, its period gives
the filling fraction
\[
 \epsilon_i:=t_i(q)=\sum_a(M^{-1})_{ia}\tau_a(q)
 =\frac{1}{2\pi\ii}\sum_a(M^{-1})_{ia}\int_{\widetilde A_a}\Phi .
\]
Set \(A_i=j_*\mathsf{A}_i\) on \(\overline C_q\) and choose dual cycles \(B_i\)
with \(A_j\cdot B_i=\delta_{ij}\). When varying the filling fractions,
hold \(t_{\fg+1},\ldots,t_{\fp}\) fixed.

In the smooth toric case, choose three noncollinear vertices of \(P\)
forming a set \(U\). Fix \(a_i=1\) and \(\log a_i=0\) for \(v_i\in U\).
Take the divisor basis \(\{D_i:v_i\notin U\}\) of \(H^2(X;\Q)\),
with the compact divisors \(S_i=D_i\) indexed by the interior points first.
On the chosen logarithmic branch put
\[
 t_i(q)=\log a_i(q)+A_i(q),\qquad 1\le i\le\fp+3 .
\]
For \(v_i\in U\), the mirror correction vanishes, so \(t_i(q)=0\).
In this basis \(M_{ai}=m_i^{(a)}\) for \(v_i\notin U\), and
\[
 \tau(q)=\sum_{a=1}^{\fp}\tau_a(q)H_a=\sum_{i=1}^{\fp+3}t_i(q)D_i,
 \qquad
 \tau_a(q)=\sum_{i=1}^{\fp+3}m_i^{(a)}t_i(q).
\]
Thus the compact and boundary coordinates are
\[
\begin{gathered}
 \epsilon_i=t_i(q)\quad(v_i\in\cI),\qquad \epsilon=(\epsilon_1,\ldots,\epsilon_{\fg}),
 \\
 m:=(a_i)_{v_i\in\cB\setminus U},\qquad \fm:=\sum_{v_i\in\cB\setminus U}t_i(q)D_i,\qquad \tau(q)=\sum_{i=1}^{\fg}\epsilon_i S_i+\fm .
\end{gathered}
\]
We would call the divisor class $\ep$ from the interior lattice $\cI$ as filling fraction;
the divisor class $\fm$ from the boundary lattice $\cB$ as mass.
For a boundary point \(v_i\), the \(A_i(q)\) in its mirror map
involve only lattice points on its boundary face, and \(t_i(q)\) depends only on the boundary coordinates \(m\).
Near large radius the change from \((\log a_i)_{v_i\in\cB\setminus U}\)
to \((t_i(q))_{v_i\in\cB\setminus U}\) has identity leading Jacobian,
so fixing \(m\) is equivalent to fixing \(\fm\).
We identify \(\epsilon\) with the compact divisor class
\(\sum_i\epsilon_i S_i\) in this basis.

Let \(du_i\) be the holomorphic differentials normalized by
\(\oint_{A_j}du_i=\delta_{ij}\), and put \(\tau_{ij}=\oint_{B_j}du_i\).
With the other filling fractions fixed, the definition gives
\(\left.\partial_{\epsilon_i}\right|_m=\left.\partial_{t_i}\right|_m\). For \(\Phi\) the derivative is taken at fixed
\(\hat{x}\). Normalize \(\check F_0\) by
\(\partial_{\epsilon_i}\check F_0=\oint_{B_i}\Phi\).
Special geometry \cite{EO07} gives
\begin{align}
 \partial_{\epsilon_i}\Phi
 &=2\pi\ii\,du_i=\oint_{B_i} B,
 &\partial_{\epsilon_i}\partial_{\epsilon_j}\check F_0
 &=2\pi\ii\tau_{ij},\label{eq:gz-special}\\
 \partial_{\epsilon_i}\omega_{g,n}
 &=\oint_{B_i}\omega_{g,n+1},
 &\partial_{\epsilon_i}\check F_1
 &=\oint_{B_i}\omega_{1,1}.
 \label{eq:tr-special-geometry}
\end{align}
The second line is used for \((g,n)\ne(0,0),(0,1)\), with the
regular boundary primitives for the unstable open cases.
Let \(q(t)\) be a path in the mirror-curve moduli space $(q_1,\ldots,q_{\fp})$,
and denote differentiation along it at \(t=0\) by
\[
 \partial=\left.\frac{d}{dt}\right|_{t=0}
 =\sum_{a=1}^{\fp}\left.\frac{d q_a}{dt}\right|_{t=0}\,\frac{\dd}{\partial {q_a}}.
\]
On the disk at \(p_{\bsi}\), take derivatives at fixed \(\zeta_{\bsi}\). Then
\[
 \Omega_{\partial}:=(\partial\hat{y})\,d\hat{x}
                    -(\partial\hat{x})\,d\hat{y},\qquad
 \Omega_{\partial}(p_{\bsi})
 =-\partial\bigl(\hat{x}(p_{\bsi})\bigr)\,d\hat{y}(p_{\bsi}).
\]
Away from ramification, \(\Omega_{\partial}=(\partial\hat{y})_{\hat{x}}\,d\hat{x}\).
The recursion gives
\[
 \omega_{0,3}(p_1,p_2,p_3)=
 -\sum_{\bsi\in I_\Sigma}\operatorname{Res}_{z=p_{\bsi}}
 \frac{B(z,p_1)B(z,p_2)B(z,p_3)}{d\hat{x}(z)\,d\hat{y}(z)} .
\]
Substituting \(\Omega_{\partial}(z)\) for \(B(z,p_3)\) gives Rauch's formula
\[
 \left.\partial B(p_1,p_2)\right|_{\hat{x}(p_1),\hat{x}(p_2)}
 =\sum_{\bsi\in I_\Sigma}\partial\bigl(\hat{x}(p_{\bsi})\bigr)
   \operatorname{Res}_{z=p_{\bsi}}\frac{B(z,p_1)B(z,p_2)}{d\hat{x}(z)} .
\]
For the filling derivative at fixed \(m\), take
\[
 \partial=\left.\partial_{\epsilon_i}\right|_{m}
 =\sum_{a=1}^{\fp}\left(\frac{\partial q_a}{\partial\epsilon_i}\right)_{m}
   \frac{\partial}{\partial q_a}.
\]
For this filling derivative, the period formulas \cite[Sections~5.1 and~5.10]{FLZ20} give
\[
 \Omega_{\left.\partial_{\epsilon_i}\right|_m}
 =\oint_{B_i} B=2\pi\ii\,du_i,\qquad
 \frac{1}{2\pi\ii}\oint_{A_j}\Omega_{\left.\partial_{\epsilon_i}\right|_m}
 = A_j\cdot B_i=\delta_{ij}.
\]
All powers and signs in the Fourier expansion below use this normalization.

For an integer insertion count \(m\geq1\), the \(B\)-cycle
insertions are
\[
 \omega^{(m)}_{g,n;j_1,\ldots,j_{m}}
 =\oint_{B_{j_1}}\cdots\oint_{B_{j_{m}}}\omega_{g,n+m}.
\]
Their boundary coefficients define
\(\check F^{(m)}_{g,n;j_1,\ldots,j_{m}}(p)\) by the same rule as
\eqref{eq:tr-power-sums}. Equivalently these are the filling
derivatives of \(\check F_{g,n}\); set
\(\check F^{(0)}_{g,n}=\check F_{g,n}\). In particular,
\(\check F^{(2)}_{0,0;ij}=2\pi\ii\tau_{ij}\). Let \(w=(w_1,\ldots,w_{\fg})\)
be the variables dual to the filling lattice. Let
\[
 \nabla_w=\frac{1}{2\pi\ii}(\partial_{w_1},\ldots,\partial_{w_{\fg}}),
 \qquad
 \check F^{(m)}_{g,n}(p)\cdot\nabla_w^{\otimes m}
 =\frac{1}{(2\pi\ii)^{m}}
 \sum_{j_1,\ldots,j_{m}}\check F^{(m)}_{g,n;j_1,\ldots,j_{m}}(p)
 \partial_{w_{j_1}}\cdots\partial_{w_{j_{m}}}.
\]
Complementary moduli are held fixed in all these insertions. Define
\begin{align}
 \check F_{\mathrm{un}}(p;\hbar)
 &=\hbar^{-2}\check F_0+\check F_1+
   \hbar^{-1}\check F_{0,1}(p)+\tfrac12\check F_{0,2}(p),\notag\\
 w_i^+&=w_i+\frac{\partial_{\epsilon_i}\check F_0}{2\pi\ii\hbar},
 &\widehat u_i(p)&=\frac{\partial_{\epsilon_i}\check F_{0,1}(p)}{2\pi\ii}.
 \label{eq:np-unstable-shifts}
\end{align}
Write the pullback of \(du_i\) at \(\alpha\) as
\(\sum_{d\ge1}u_{i;\alpha,d}\,d(X_{\mathfrak{b},\alpha}^d)/d\).
Then \(\widehat u_i(p)=\sum_{\alpha,d}u_{i;\alpha,d}p_{\alpha,d}/d\).
For characteristics \(\mu,\nu\in\R^{\fg}\), meaning a shift of the
summation lattice and its dual phase, respectively, the theta function is
\[
 \theta\begin{bmatrix}\mu\\\nu\end{bmatrix}(w\mid\tau)
 =\sum_{l\in\Z^{\fg}}
 e^{\pi\ii(l+\mu)^T\tau(l+\mu)+2\pi\ii(l+\mu)^T(w+\nu)}.
\]

\begin{defn}
\label{defn:np-tr}
The nonperturbative topological recursion partition function is defined by
\begin{equation}
\label{eq:np-theta-definition}
\begin{split}
\mathcal F_{\mu,\nu}(\epsilon,m,p;\hbar;w)
={}&e^{\check F_{\mathrm{un}}(p;\hbar)}
\exp\left(\sum_{\substack{g,n,m\geq0\\2g-2+n+m>0}}
 \frac{\hbar^{2g-2+n+m}}{n!m!}
 \check F^{(m)}_{g,n}(p)\cdot\nabla_w^{\otimes m}\right)\\
&\qquad\cdot
\theta\begin{bmatrix}\mu\\\nu\end{bmatrix}
 (w^++\widehat u(p)\mid\tau).
\end{split}
\end{equation}
All \(w\)-derivatives act on the theta function. 
\end{defn}

\begin{prop}[Formal Fourier representation at marked punctures]
\label{prop:np-fourier}
Under the filling-variation identities above,
\begin{equation}
\label{eq:gz-fourier}
 \mathcal F_{\mu,\nu}(\epsilon,m,p;\hbar;w)
 =\sum_{l\in\Z^{\fg}}e^{2\pi\ii(l+\mu)^T(w+\nu)}
 Z_{\mathrm{TR}}(\epsilon+\hbar(l+\mu),m,p;\hbar).
\end{equation}
Translations are Taylor expansions in the filling fractions, and
the equality holds coefficientwise in the formal Fourier characters.
\end{prop}
\begin{proof}
Fix \(l\in\Z^{\fg}\), put \(\mathbf v=l+\mu\), and write ${\bf v}=(v_1,\dots,v_\fg)$ and
\(\cD_{\mathbf v}=\sum_i v_i\partial_{\epsilon_i}\), with \(m\) and \(p\) held fixed.
Taylor expansion of \eqref{eq:gz-tr-partition} gives
\[
\begin{aligned}
 \log Z_{\mathrm{TR}}(\epsilon+\hbar \mathbf v,m,p;\hbar)
 &=\sum_{g,n\geq0}\frac{\hbar^{2g-2+n}}{n!}
   \sum_{k\geq0}\frac{\hbar^k}{k!}\cD_{\mathbf v}^k\check F_{g,n}(p)\\
 &=\sum_{g,n,k\geq0}
   \frac{\hbar^{2g-2+n+k}}{n!\,k!}\cD_{\mathbf v}^k\check F_{g,n}(p),
\end{aligned}
\]
where all derivatives on the right are evaluated at \(\epsilon\).

First collect the terms with \(2g-2+n+k\leq0\). Those with \(k=0\) give
\(\check F_{\mathrm{un}}(p;\hbar)\). The remaining three terms are, by
\eqref{eq:gz-special} and \eqref{eq:np-unstable-shifts},
\[
\begin{aligned}
 \hbar^{-1}\cD_{\mathbf v}\check F_0 &=2\pi\ii\,\mathbf v^T(w^+-w),\qquad
 \tfrac12 \cD_{\mathbf v}^2\check F_0 &=\pi\ii\,\mathbf v^T\tau \mathbf v,\qquad
 \cD_{\mathbf v}\check F_{0,1}(p) &=2\pi\ii\,\mathbf v^T\widehat u(p).
\end{aligned}
\]
Hence, after including the Fourier phase, we obtain
\[
\begin{aligned}
 &e^{2\pi\ii \mathbf v^T(w+\nu)}Z_{\mathrm{TR}}(\epsilon+\hbar \mathbf v,m,p;\hbar)\\
 &\quad=e^{\check F_{\mathrm{un}}(p;\hbar)}
   \exp\!\left(
     \sum_{\substack{g,n,k\geq0\\2g-2+n+k>0}}
     \frac{\hbar^{2g-2+n+k}}{n!\,k!}\,\cD_{\mathbf v}^k\check F_{g,n}(p)
   \right)
   e^{\pi\ii \mathbf v^T\tau \mathbf v+2\pi\ii \mathbf v^T(w^++\widehat u(p)+\nu)} .
\end{aligned}
\]

The last exponential is the \(l\)-th summand of the theta function in
\eqref{eq:np-theta-definition}. On this summand,
\(\nabla_w=(2\pi\ii)^{-1}\partial_w\) acts by multiplication by \(\mathbf v\).
The filling-variation identities give
\[
 \check F^{(k)}_{g,n}(p)\cdot \mathbf v^{\otimes k}
 =\sum_{j_1,\ldots,j_k}v_{j_1}\cdots v_{j_k}\,
   \partial_{\epsilon_{j_1}}\cdots\partial_{\epsilon_{j_k}}
   \check F_{g,n}(p)
 =\cD_{\mathbf v}^k\check F_{g,n}(p).
\]
Thus the differential operator in \eqref{eq:np-theta-definition}
produces exactly the displayed Taylor series on each theta summand.
Summing over \(l\in\Z^{\fg}\) gives \eqref{eq:gz-fourier}.
\end{proof}

\subsection{The remodeling theorem}
\label{subsec:remodeling}

Fix the framing and phases of Section~\ref{subsec:open-gw-theory}.
For \(\boldsymbol\eta=(\tau,\eta)\), let \(\f=(\tau,\sigma)\) be the unique
outer flag or the reference inner flag \(\f_+\). 
Let $i_j^\f, j= 1,2,3$ be the indices defined in Section \ref{sec:2.5}. Consider the monomial $M_i= a_i(q)X^{v_{i,1}}Y^{v_{i,2}}$, for $v_i\in P$.
On the chosen logarithmic branches, define the flag coordinates $X_\f$, $Y_\f$ as
\[
\begin{aligned}
X_{\mathbf f} &=
\left(\frac{M_{i_1}}{M_{i_3}}\right)^{1/\mathfrak r_{\mathbf f}}
\left(\frac{M_{i_2}}{M_{i_3}}\right)^{\frac{\mathfrak s_{\mathbf f}}{\mathfrak r_{\mathbf f}\mathfrak m_\tau}},
\qquad
Y_{\mathbf f} &=\left(\frac{M_{i_2}}{M_{i_3}}\right)^{1/\mathfrak m_\tau}.
\end{aligned}
\]

Let $U_{\boldsymbol{\eta}}$ be the region on $C_q$ corresponding to $\f$ as follows.
When $\cL_\tau$ is an outer brane, the region on $C_q$ defined by $|X_\f|$ being sufficiently small
consists of $\fm_\tau$ punctured disks indexed by $G_\tau^*$. 
When $\cL_\tau$ is inner, the region on $C_q$ defined by $|X_{\f_+}|$ and $|X_{\f_-}|$ both being sufficiently small consists of 
$\fm_\tau$ annuli index by $G_\tau^*$. $U_{\boldsymbol{\eta}}$ is the component corresponding
to ${\boldsymbol{\eta}=(\tau,\eta)}$ in both cases.

In the flag coordinates
\(X_{\f},Y_{\f}\), the character index \(\bar\eta\) selects the branch
\[
 \log Y_{\f}=\frac{(2\bar\eta-1)\pi\ii+v(q,\widehat X_{\boldsymbol\eta})}{\fm_\tau},
 \qquad
 \widehat X_{\boldsymbol\eta}
   =\xi_{\mathsf{a}_{\f}}X_{\f}\exp\!\left(\mathsf{f}_{\f}\log Y_{\f}\right).
\]
The series \(v(q,\widehat{X}_{\boldsymbol{\eta}})\) vanishes at the large-radius origin of the disk or of the
two plumbing coordinates of the annulus. Thus the limiting value of
\(Y_{\f}\) is the root \(\xi_{\fm_\tau}\omega_{\fm_\tau}^{\bar\eta}\) of
\(Y_{\f}^{\fm_\tau}+1=0\). On an inner annulus the compatible framed
coordinates at the two flags satisfy
\(\widehat X_{\f_+,\eta}\widehat X_{\f_-,\eta}=q^{[l_\tau]}\).

Let \(i_1^{\f},i_2^{\f},i_3^{\f}\) be the ray indices in flag order.
Consider the open
mirror map 
\begin{equation}\label{eq:open-mirror-map}
\begin{aligned}
 \log\widetilde X_{\boldsymbol\eta}
 &=\log\widehat X_{\boldsymbol\eta}
   +\sum_{j=1}^3w_j^{\f}A_{i_j^{\f}}(q),\\
 (w_1^{\f},w_2^{\f},w_3^{\f})
 &=\left(\frac{1}{\fr_{\f}},
          \frac{\fs_{\f}+\fr_{\f}\mathsf{f}_{\f}}{\fr_{\f}\fm_\tau},
         -\frac{\fs_{\f}+\fm_\tau+\fr_{\f}\mathsf{f}_{\f}}{\fr_{\f}\fm_\tau}\right).
\end{aligned}
\end{equation}
Here \(w_j^{\f}\) are the normalized tangent weights at the reference flag.
Write \(\widehat X_i\) for the copy of \(\widehat X_{\boldsymbol\eta_i}\)
at the \(i\)-th boundary. We expand \(\omega_{g,n}\) on
\(U_{\boldsymbol\eta_1}\times\cdots\times U_{\boldsymbol\eta_n}\)
in the coordinates \(\widehat X_1,\ldots,\widehat X_n\) and take its regular
part as in \eqref{eq:tr-boundary-expansion}. We define the B-model potential
\(\check F_{g,n}(q;\widehat X_1,\ldots,\widehat X_n)\) so that
\(d_1\cdots d_n\check F_{g,n}=\omega_{g;{\boldsymbol\alpha}}^{\mathrm{reg}}\). For detail, see \cite[Section~5.4]{FLYZ26}.

\begin{thm}[Remodeling theorem]\label{thm:remodeling}
For \(g\geq0\) and \(n\geq1\), take the closed mirror map
\(\boldsymbol\tau=\boldsymbol\tau(q)\) of \eqref{eq:explicit-closed-mirror-map}
at \(t_0=0\). Under the open mirror map \eqref{eq:open-mirror-map}, the potentials satisfy
\[
 \check F_{g,n}(q;\widehat X_1,\ldots,\widehat X_n)
 =(-1)^{g-1}F_{g,n}(\boldsymbol\tau;\widetilde X_1,\ldots,\widetilde X_n).
\]
\end{thm}
\begin{remark}
  \cite{FLZ20,FLYZ26} use different sign convention on recursion kernel, but the same B-model 
  DOSS graph sum formula as this article. \cite[Section~5.4]{FLYZ26} defined the B-model potential
  such that $d_1\cdots d_n\check F_{g,n}=(-1)^n\omega_{g;{\boldsymbol\alpha}}^{\mathrm{reg}}$.
  It gives the sign $(-1)^{g-1}$ in the Remodeling Theorem.
\end{remark}
% For a smooth outer brane \(\cL_\alpha\) on the edge
% \((v_i,v_j)\), the weights opposite \(v_k,v_j,v_i\), in flag order,
% are \((1,\mathsf{f}_\alpha,-1-\mathsf{f}_\alpha)\), so
% \[
%  \widetilde X_\alpha=\widehat X_\alpha
%  \exp\bigl(A_k(q)+\mathsf{f}_\alpha A_j(q)-(1+\mathsf{f}_\alpha)A_i(q)\bigr).
% \]
% Hence, for smooth outer branes,
% \begin{equation}\label{eq:multi-geometry-phase}
%  \check F_{g;\alpha_1,\ldots,\alpha_n}
%  =(-1)^{g-1}F_{g,n}(\boldsymbol\tau;\widetilde X_1,\ldots,\widetilde X_n),
% \end{equation}
% where the left side is the expansion in \eqref{eq:tr-boundary-expansion}.

For the closed sector we use the remodeling identities of
\cite[Theorems~7.6, 7.9 and~7.10]{FLZ20} in the toric polarization.
Under the closed mirror map they read
\begin{equation}\label{eq:flz-closed-remodeling}
 \check F_g=(-1)^{g-1}F_g^{\mathcal X}\ (g\geq2),\qquad
 d\check F_1=dF_1^{\mathcal X},\qquad
 \partial_a\partial_b\partial_c\check F_0
 =-\partial_a\partial_b\partial_c F_0^{\mathcal X}.
\end{equation}
We specialize the equivariant weights to the common regular framing.

We now restrict to the case of multiple outer branes.
Let ${\boldsymbol\alpha}=(\alpha_1,\dots,\alpha_n)$ be a tuple in open phase $J_\Si$ corresponding to the outer branes;
let $X_{\mathfrak{b},\alpha_i}$ be a choice of coordinate around the puncture $\alpha_i$ on the mirror curve. 
We also define the open Gromov-Witten potential with variables $(p_{\alpha,d})$ as 
\begin{equation}\label{eq:gw-power-sum}
  \begin{aligned}
    F_{g,n}(t;p)= \sum_{{\boldsymbol\alpha}\in J_\Sigma^n\atop {\alpha_i = (\tau_i,\eta_i)}}\sum_{d_i \in \bZ_{\ge 1}} \left[\prod_{i=1}^n\widetilde{X}_i^{d_i}\right]
    F_{g,n}(t;\widetilde X_1,\ldots,\widetilde X_n)\prod_{i=1}^{n}\left(\frac{\widetilde X_i}{X_{\mathfrak{b},\alpha_i}}\right)^{d_i} p_{\alpha_i,d_i}.
    \\
    Z_{\rm GW}(t,p;u)
 =\exp\!\left(\sum_{g,n\geq0}\frac{u^{2g-2+n}}{n!}F_{g,n}(t;p)\right),
 \qquad
 \widehat Z_{\rm GW}(t,p;u)=\frac{Z_{\rm GW}(t,p;u)}{Z_{\rm GW}(t,0;u)}.
  \end{aligned}
\end{equation}
\begin{remark}
   The substitution is with respect to the coordinate $X_{\mathfrak{b}}$ around the puncture of mirror curve, so that $F_{g,n}(t;p)$ has similar expression 
  in \eqref{eq:tr-power-sums}. This formulation is consistent with the topological vertex partition function $Z_{\rm vert}(Q;p)$ reviewed in Section \ref{sec:gluing-rule-all-flux} (see Lemma~\ref{lem:colored-open-vertex}).
\end{remark}

\subsection{Comparison with the topological vertex}
\label{subsec:vertex-comparison}
Let \(\cX\) be a semi-projective toric Calabi-Yau 3-manifold and let \(\Delta\) be a
regular unimodular triangulation of its toric polygon \(P\). Consider the dual trivalent
graph $\Ga$ of $\Delta$, which is the toric diagram of $\cX$.
The mirror curve $C_q$ of $\cX$ is obtained by fattening the toric diagram
of $\cX$, where the punctures $\alpha\in\mathfrak{P}$ of the mirror curve are in one-one correspondence to the external flags 
${\bf f}=(\tau,\sigma)$. 
In the following paragraph, we use $\mathfrak{P}$ as the subset of punctures in $C_q$ corresponding to the external flags associated with Aganagic-Vafa branes.
For the puncture $\alpha\in\mathfrak{P}$ of the mirror curve,
let $w_\alpha$ be the tangent weight of the external leg: $w_\alpha = \sw_{{\bf f},1}|_{\bT_\mathsf{f}}=\mathsf{a}_{\bf f}\su$.
% We may miss use $\alpha,{\bf f}$ for the same meaning depending on the context.

Set the common equivariant parameter to $\su=1$. In the topological recursion, we adapt 
\begin{align*}
  \hat{x}=\mathsf{a}x+\mathsf{b}y, 
  \qquad
  \hat{y}= \frac{y}{\mathsf{a}}.
\end{align*}
At the puncture $\alpha$, 
the local coordinate $X_{\mathfrak{b},\alpha}$ of the mirror curve is given by
$$
  X_{\mathfrak{b},\alpha}^{w_\alpha} = X^{\mathsf{a}}Y^{\mathsf{b}},\qquad
  X_{\mathfrak{b},\alpha} = e^{-\hat{x}/w_\alpha}.
$$
Let $X_\alpha, Y_\alpha$ be the flag coordinates $X_{\bf f}, Y_{\bf f}$ in Section \ref{subsec:remodeling} in the smooth case;
let $\widehat{X}_\alpha = X_\alpha Y_\alpha^{\sf{f}_\alpha}=e^{\pi i/w_\alpha}\widehat{X}_{\boldsymbol\eta}$ be the B-model winding coordinate corresponding to the open phase $\boldsymbol{\eta}=(\tau,1)$.
By the Remodeling Theorem \ref{thm:remodeling}, we know that:
do the topological recursion with respect to $\hat{x},\hat{y}$; expand the $\omega_{g,n}$ with respect to 
$\widehat{X}_\alpha$, we obtain the open Gromov-Witten invariants with respect to the Aganagic-Vafa brane  $\cL_\alpha$, where $\alpha$ corresponds to ${\bf f}=(\tau,\sigma)$.

Note that the nonperturbative topological recursion partition function \eqref{eq:np-theta-definition} is defined with respect to
the local coordinate $X_{\mathfrak{b},\alpha}$'s. The open Gromov-Witten invariants serves as the 
constant part of the all-flux total partition function in \eqref{eq:scalar-ct}. We would like to compare the 
nonperturbative topological recursion partition function and the all-flux total partition function in the smooth 
semi-projective $X$ in this section. The main strategy is compare Proposition \ref{prop:np-fourier} and Theorem \ref{thm:multivariable-wyz}.

\smallskip
\noindent\textit{Closed mirror map.}
Use the functions \(A_i(q)\) of Section~\ref{subsec:i-function},
now in the smooth case, and put
\begin{equation}
\label{eq:gz-flat-coefficient}
 t_i(q)=\log a_i(q)+A_i(q),\qquad
 \tau(q)=\sum_i t_i(q)D_i,\qquad
 \log Q_e=\sum_i l_i^{\,e}t_i(q),
\end{equation}
where \(l^{\,e}\) is the toric relation of \(C_e\), i.e. $l_i^e=D_i\cdot C_e$.
Relabel the interior
points as \(v_1,\ldots,v_{\fg}\), with compact divisors \(S_1,\ldots,S_{\fg}\).

\Needspace{12\baselineskip}
\begin{prop}[Closed mirror map in filling coordinates]
\label{prop:gz-closed-coordinates}
For \(D_{\bn}=\sum_i n_iS_i\), its exact filling shift is
\begin{equation}
\label{eq:gz-closed-shift}
 Q_e(\epsilon+\hbar\bn,m)
 =q^{A_e(\bn)}Q_e(\epsilon,m),\qquad q=e^{-\hbar}.
\end{equation}
\end{prop}

\begin{proof}
The filling fraction $\ep = \sum_{v_i\in\cI} t_i D_i = \sum_{i=1}^{\fg}t_i S_i$
\begin{align*}
  &\log Q_e(\ep+\hbar{\bf n},m) - \log Q_e(\ep,m)
  = \hbar\sum_{i=1}^{\fg} n_iS_i\cdot C_e = -\hbar A_e({\bf n}),
  \\
  &Q_e(\ep+\hbar{\bf n},m) = q^{A_e(\bf n)}Q_e(\ep,m).
\end{align*}
\end{proof}

Let the outer brane \(\cL_\alpha\) correspond to the boundary side
\((v_i,v_j)\) of the smooth triangle \((v_k,v_j,v_i)\). Translate \(v_i\)
to the origin in which
\(e_1^{\bf f} = v_k-v_i\) and \(e_2^{\bf f}=v_j-v_i\). In the ordered basis
\((v_k-v_i,v_j-v_i)\), 
we have 
$(\mathsf{a},\mathsf{b}) = \mathsf{a}_{\bf f} e_1^{\bf f} + \mathsf{b}_{\bf f} e_2^{\bf f}.$
Thus \(w_\alpha=\mathsf{a}_{\bf f}\), \(\mathsf{f}_\alpha=\mathsf{b}_{\bf f}/\mathsf{a}_{\bf f}\),
and the normalized tangent weights opposite \((v_k,v_j,v_i)\) are
\((1,\mathsf{f}_\alpha,-1-\mathsf{f}_\alpha)\).

Let \(M_r=a_r(q)X^{v_{r,1}}Y^{v_{r,2}}\). Dividing the mirror
curve equation by \(M_i\) gives the local torus coordinates
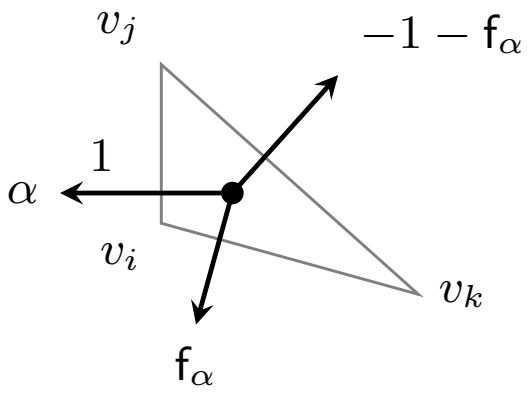
\[
\vcenter{\hbox{\begin{tikzpicture}[x=1cm,y=1cm,font=\footnotesize]
  \coordinate (i) at (0,0);
  \coordinate (j) at (0,1.05);
  \coordinate (k) at (1.70,-.47);
  \coordinate (o) at (.47,.20);
  \draw[lattice] (i)--(j)--(k)--cycle;
  \node[below left] at (i) {$v_i$};
  \node[above left] at (j) {$v_j$};
  \node[right] at (k) {$v_k$};
  \draw[dual] (o)--(-.67,.20) node[left] {$\alpha$}
    node[pos=.76,above] {$1$};
  \draw[dual] (o)--(.23,-.67) node[below] {$\mathsf{f}_\alpha$};
  \draw[dual] (o)--(1.17,.98) node[above right] {$-1-\mathsf{f}_\alpha$};
  \node[vertex] at (o) {};
\end{tikzpicture}}}
\qquad
\begin{aligned}
 0&=1+X_\alpha+Y_\alpha+
      \sum_{r\notin\{i,j,k\}}\frac{M_r}{M_i},\\
 X_\alpha&=\frac{M_k}{M_i},\qquad
 Y_\alpha=\frac{M_j}{M_i}.
\end{aligned}
\]
% For smooth outer branes we use the framed B-model coordinate and the
% reference coordinate
% \[
%  \widehat X_\alpha=X_\alpha Y_\alpha^{\mathsf{f}_\alpha},
%  \qquad X_{\mathfrak{b},\alpha}=XY^{\mathsf{f}_\alpha-s}=XY^{\mathsf{b}/\mathsf{a}}.
% \]
% Thus \(-\log\widehat X_\alpha=\widehat x_\alpha/w_\alpha\), and
% \(-\log X_{\mathfrak{b},\alpha}=\widehat x/w_\alpha\) on the chosen branches.
Let \(\widetilde X_\alpha:= e^{\pi i/w_\alpha}\widetilde{X}_{\boldsymbol{\eta}}\) be the 
rescaled A-model winding variable 
in Theorem \ref{thm:remodeling}, we define
the ratio of the two winding variables determines \(R_\alpha\) by
\[
 R_\alpha:=-\frac{\widetilde X_\alpha}{X_{\mathfrak{b},\alpha}}.
\]

\begin{prop}[Open mirror map and filling shift]\label{prop:gz-open-coordinates}
Let \(t_i(q)=\log a_i(q)+A_i(q)\) as in \eqref{eq:gz-flat-coefficient}.
The open mirror map and the fixed-mass shift of the vertex factor \(R_\alpha\)
are given by
\begin{equation}\label{eq:multi-geometry-open-shift}
\begin{aligned}
 \frac{\widetilde X_\alpha}{X_{\mathfrak{b},\alpha}}
 &=\exp\bigl(t_k+\mathsf{f}_\alpha t_j-(1+\mathsf{f}_\alpha)t_i\bigr),\\
 \frac{R_\alpha(\epsilon+\hbar\bn,m)}{R_\alpha(\epsilon,m)}
 &= e^{\hbar n_k}=q^{\ell_\alpha(\bn)},
\end{aligned}
\end{equation}
where \(n_k\) is the height at the vertex \(v_k\) opposite the brane.
\end{prop}
\begin{proof}
The monomial ratios above give
\[
 \frac{\widehat X_\alpha}{X_{\mathfrak{b},\alpha}}
 =\frac{a_k}{a_i}\left(\frac{a_j}{a_i}\right)^{\mathsf{f}_\alpha}.
\]
With the three weights in the order \((v_k,v_j,v_i)\), the open mirror
map \eqref{eq:open-mirror-map} reads
\[
 \frac{\widetilde X_\alpha}{\widehat X_\alpha}
 =\exp\big(A_k(q)+\mathsf{f}_\alpha A_j(q)-(1+\mathsf{f}_\alpha)A_i(q)\big).
\]
Adding the logarithm of the preceding monomial ratio gives the first identity in
\eqref{eq:multi-geometry-open-shift}. 
\begin{align*}
   \frac{\widetilde X_\alpha}{X_{\mathfrak{b},\alpha}} 
   &= \exp\big(\log a_k + A_k + \mathsf{f}_\alpha (\log a_j+A_j)-(1+\mathsf{f}_\alpha)(\log a_i + A_i)\big)
   \\ 
   &=\exp\big(t_k(q)+\mathsf{f}_\alpha t_j(q)-(1+\mathsf{f}_\alpha)t_i(q)\big).
\end{align*}

Under
\(\epsilon\mapsto\epsilon+\hbar\bn\), each interior \(t_r\) changes
by \(\hbar n_r\) as in Section~\ref{subsec:np-definition}, and each boundary
\(t_r\) is fixed. Since \(v_i,v_j\) lie on the boundary,
the exponent \(t_k+\mathsf{f}_\alpha t_j-(1+\mathsf{f}_\alpha)t_i\) changes by \(\hbar n_k\), with \(n_k=0\) if
\(v_k\) also lies on the boundary. Now use \(q=e^{-\hbar}\) and
\(\ell_\alpha(\bn)=-n_k\) by Lemma~\ref{lem:external-flag-shift}.
\end{proof}

\paragraph{The vertex correspondence with labeled branes.}
For \(\alpha\in \mathfrak P\)
write \(p_\alpha=(p_{\alpha,d})_{d\geq1}\) for its power sums and
\(\mu^\alpha=(1^{m_{\alpha,1}}2^{m_{\alpha,2}}\cdots)\) for its
winding partition. Put
\[
 n=\sum_{\alpha,d}m_{\alpha,d},\qquad
 p_{\boldsymbol\mu}=\prod_{\alpha,d}p_{\alpha,d}^{m_{\alpha,d}}.
\]
Only finitely many multiplicities in a profile are nonzero.
The factor \(1/n!\) for labeled boundaries assigns the multiplicity
\(\prod_{\alpha,d}(m_{\alpha,d}!)^{-1}\) to this profile, since
there are \(n!/\prod_{\alpha,d}m_{\alpha,d}!\) orderings of its
color--winding pairs.

\begin{lem}[Open Gromov-Witten theory/topological vertex correspondence]\label{lem:colored-open-vertex}
Let $F_{g,n}(t;p)$, $\hat{Z}_{\rm GW}(t,p;u)$ be the open Gromov-Witten potential in \eqref{eq:gw-power-sum}.
Then under the closed mirror map
\[
 \hat{Z}_{\rm GW}(t,-\ii p;\ii u)
 =\frac{Z_{\rm vert}\bigl(Q, (R_\alpha^d p_{\alpha,d})_{\alpha,d}\bigr)}
        {Z_{\rm vert}(Q,0)},\qquad
 R_\alpha=-\frac{\widetilde X_\alpha}{X_{\mathfrak{b},\alpha}}.
\]
\end{lem}
\begin{proof}
The topological vertex is a counting of open Gromov-Witten invairants of toric Calabi-Yau 3-fold.
See for example \cite{LLLZ2009}.
\end{proof}

Combining the two comparisons gives an identity for the complete
partition functions. Set
\begin{equation}\label{eq:gz-R-C}
 C(\epsilon,m;\hbar)=
 \frac{Z_{\rm TR}(\epsilon,m,0;\hbar)}
      {Z_{\rm vert}(Q(\epsilon,m),0;e^{-\hbar})}.
\end{equation}
For \(p=(p_{\alpha,d})\) abbreviate
\(\mathcal R p=(R_\alpha^d p_{\alpha,d})_{\alpha\in \mathfrak P,d\ge1}\),
with \(R_\alpha\) evaluated at the vertex background as in
Lemma~\ref{lem:colored-open-vertex}. Thus, as an identity of completed power series,
\begin{prop}[Topological recursion/topological vertex correspondence]\label{prop:tr-vertex}
  \begin{equation}\label{eq:gz-neutral}
    Z_{\rm TR}(\epsilon,m,p;\hbar)
    =C(\epsilon,m;\hbar)Z_{\rm vert}(Q(\epsilon,m),\mathcal R p;e^{-\hbar}).
  \end{equation}
\end{prop}

\medskip

In the following paragrah, we lift the identification of topological recursion/topological vertex in Proposition
\ref{prop:tr-vertex} to the non-perturbative/all-flux case in Theorem \ref{thm:gz-comparison}.
We also research the shift $C(\ep,m;\hbar)$ under $\ep\to\ep+\hbar{\bf n}$.
Let \(F_g^{\mathrm{vert}}(Q)\) be the coefficient of
\(\hbar^{2g-2}\) in \(\log Z_{\mathrm{vert}}(Q,0;e^{-\hbar})\).
Under these convention, we have $$\log C(\epsilon,m;\hbar)
=\sum_{g\geq0}\hbar^{2g-2}f_g, \qquad f_g := \check{F}_g - F_g^{\rm vert}.$$
Using the matrix \(r\) of \eqref{eq:flux-data}, define
\begin{equation}
\label{eq:gz-BJH}
 \mathsf B_{ij}=\sum_e(\log Q_e)r_{ei}r_{ej},\qquad
 \mathsf J_{ij}=\pi\ii\sum_e(f_e-1)r_{ei}r_{ej},\qquad
 \mathsf H=\operatorname{Hess}_{\epsilon}f_0-\mathsf B-\mathsf J.
\end{equation}
These are \(\fg\times \fg\) matrices, and
\((\operatorname{Hess}_{\epsilon}f_0)_{ij}
=\partial_{\epsilon_i}\partial_{\epsilon_j}f_0\).
Thus \(\mathsf J=\pi\ii J\). For the half-powers of \(Q_e\) in \eqref{eq:canonical-prefactor},
we use \(\log Q_e\) from \eqref{eq:gz-flat-coefficient}.

\begin{lem}[Periods of the neck circles]
\label{lem:neck-circle-periods}
Let \(e\) be the internal edge dual to \([v_i,v_j]\) in
Figure~\ref{fig:toric-flags}(b), oriented so that \(r_e=n_i-n_j\).
Write \(M_s=a_s(q)X^{v_{s,1}}Y^{v_{s,2}}\). At \(e_+\), orient the
neck circle \(\delta_e\) counterclockwise in \(u=M_k/M_j\).
For \(\omega_\ell=2\pi\ii\,du_\ell\), we have
\[
 \frac{1}{2\pi\ii}\oint_{\delta_e}\omega_\ell=r_{e\ell},\qquad
 [\delta_e]=\sum_{\ell=1}^{\fg}r_{e\ell}A_\ell
 \quad\text{in } H_1(\overline C_q;\Z).
\]
\end{lem}
\begin{proof}
Take \(\partial=\left.\partial_{\epsilon_\ell}\right|_m\), fixing the
other filling fractions. Near large radius, choose a coordinate torus
\(\bT_s\) on which \(|M_s|>\sum_{a\ne s}|M_a|\), for \(s=i,j\).
The constant term of the convergent expansion of
\(\log(H/M_s)=\log(1+\sum_{a\ne s}M_a/M_s)\) is the series
\(A_s(q)\) of Section~\ref{subsec:i-function}. Differentiating
\(t_s=\log a_s+A_s(q)\) and extracting the constant term gives
\[
 \partial t_s=\frac{1}{(2\pi\ii)^2}\int_{\bT_s}
       \frac{\partial H}{H}\frac{dX}{X}\wedge\frac{dY}{Y},
\]
where \(\partial H\) is taken at fixed \(X,Y\). In the positively
oriented monomial coordinates \((M_i/M_j,u)\), sweep from \(\bT_j\)
to \(\bT_i\) by increasing \(|M_i/M_j|\) at fixed small \(|u|\).
For each \(u\) the sweep crosses the single root near \(M_i/M_j=-1\).
Thus \([\bT_i]-[\bT_j]\) is the tube over \(\delta_e\) with positive
normal circle. At fixed \(\hat{x}\), implicit differentiation gives
\[
 \operatorname{Res}_{H=0}\left(\frac{\partial H}{H}
       \frac{dX}{X}\wedge\frac{dY}{Y}\right)
 =-\frac{\partial H}{H_{\hat{y}}}\,d\hat{x}=\partial\Phi .
\]
The tube integral and \eqref{eq:gz-special} now give
\[
 \frac{1}{2\pi\ii}\oint_{\delta_e}\omega_\ell
 =\frac{1}{2\pi\ii}\oint_{\delta_e}\partial\Phi
 =\partial(t_i-t_j)=\one_{i=\ell}-\one_{j=\ell}=r_{e\ell}.
\]
Indeed, \(t_s=\epsilon_s\) at an interior point, and
\(\partial t_s=0\) at a boundary point since \(m\) is fixed.

The \(A\)-period normalization \(\oint_{A_k}\omega_\ell=2\pi\ii\,\delta_{k\ell}\)
gives \(\delta_e\) and \(\sum_k r_{ek}A_k\) the same periods against
every \(du_\ell\). These real homology classes also have the same periods
against the conjugate differentials, so they agree on \(\overline C_q\).
Pairing with \(B_j\) gives \([\delta_e]\cdot B_j=r_{ej}\).
\end{proof}

\begin{figure}[H]
\centering
\begin{tikzpicture}[font=\small,line cap=round,line join=round]
% The height-one slice, with the specified lattice coordinates.
\begin{scope}
\begin{scope}[x=1.35cm,y=1.35cm]
\coordinate (v0) at (0,0);
\coordinate (v1) at (1,0);
\coordinate (v2) at (0,1);
\coordinate (v3) at (-1,-1);
\draw[lattice] (v1)--(v2)--(v3)--cycle;
\draw[lattice] (v0)--(v1) (v0)--(v2) (v0)--(v3);
\foreach \pt in {v0,v1,v2,v3} \node[vertex] at (\pt) {};
\node[below right] at (v0) {$v_0$};
\node[right] at (v1) {$v_1$};
\node[above] at (v2) {$v_2$};
\node[below left] at (v3) {$v_3$};
\end{scope}
\node[align=center] at (0,-2.12)
  {Fan slice of $K_{\mathbb P^2}$\\The triangulated polygon $P$};
\node[align=center,font=\footnotesize] at (0,-2.85)
  {$\mathcal I=\{v_0\}$\\$\mathcal B=\{v_1,v_2,v_3\}$};
\end{scope}
\node at (2.45,.15) {$\longrightarrow$};
% Dual vertices correspond to triangles (v_0,v_2,v_3), (v_0,v_1,v_2), (v_0,v_3,v_1).
% Edges ab, bc, ca are perpendicular to v0v2, v0v1, v0v3.
% Outward primitive ray directions are (-2,1), (1,1), (1,-2).
\begin{scope}[xshift=5cm]
\node[vertex] (a) at (-.9,.75) {};
\node[vertex] (b) at (.9,.75) {};
\node[vertex] (c) at (.9,-1.05) {};
\draw[dual] (b)--(a) node[midway,above] {$c_1$};
\draw[dual] (c)--(b) node[midway,right] {$e$};
\draw[dual] (a)--(c);
\draw[web] (a)--(-1.65,1.125) (b)--(1.5,1.35)
  (c)--(1.2,-1.65);
\node[font=\footnotesize] at (.28,.25) {$S\cong\mathbb P^2$};
\node[align=center] at (0,-2.12)
  {Toric diagram $\Gamma$\\of $K_{\mathbb P^2}$};
\node[font=\footnotesize] at (0,-2.85)
  {$r_e(c_1)=1$};
\end{scope}
\node at (7.45,.15) {$\longrightarrow$};
% The revised sketch: the seam crosses the right-hand neck.
\begin{scope}[xshift=10cm]
\path[fill=black!4]
  (-1.42,1.61) .. controls (-.90,.99) and (.05,1.01) .. (1.31,1.61)
  --(1.64,1.53) .. controls (1.29,1.38) and (.96,.76) .. (.90,.47)
  .. controls (.61,-.05) and (.61,-1.04) .. (.87,-1.61)
  --(.55,-1.63) .. controls (.06,-.90) and (-.55,1.10) .. (-1.68,1.22)
  --cycle;
\draw[line width=.8pt]
  (-1.42,1.61) .. controls (-.90,.99) and (.05,1.01) .. (1.31,1.61);
\draw[line width=.8pt]
  (-1.68,1.22) .. controls (-.55,1.10) and (.06,-.90) .. (.55,-1.63);
\draw[line width=.8pt]
  (1.64,1.53) .. controls (1.29,1.38) and (.96,.76) .. (.90,.47)
  .. controls (.61,-.05) and (.61,-1.04) .. (.87,-1.61);
% The small opening and its two contour extensions.
\path[fill=white]
  (-.13,.58) .. controls (-.06,.60) and (.11,.45) .. (.12,.33)
  .. controls (.14,.24) and (.09,.15) .. (.08,.11)
  .. controls (-.10,.21) and (-.19,.37) .. (-.13,.58);
\draw[line width=.8pt]
  (-.02,.81) .. controls (-.09,.76) and (-.12,.66) .. (-.13,.58)
  .. controls (-.19,.37) and (-.10,.21) .. (.08,.11)
  .. controls (.17,.05) and (.29,.02) .. (.38,.04);
\draw[line width=.8pt]
  (-.13,.58) .. controls (-.06,.60) and (.11,.45) .. (.12,.33)
  .. controls (.14,.24) and (.09,.15) .. (.08,.11);
% The oriented seam: solid upper half, dashed lower half.
\draw[line width=.85pt,-stealth]
  (.51,.64) .. controls (.65,.69) and (.80,.60) .. (.90,.47);
\draw[line width=.85pt]
  (.51,.64) .. controls (.34,.61) and (.18,.47) .. (.10,.37);
\draw[line width=.75pt,dash pattern=on 2pt off 1.6pt]
  (.10,.37) .. controls (.33,.15) and (.73,.05) .. (.90,.47);
\node[right] at (1.02,.39) {$\delta_e$};
\node[align=center] at (0,-2.12)
  {Mirror curve $C_q$\\of $K_{\mathbb P^2}$};
\node[font=\footnotesize] at (0,-2.85)
  {$[\delta_e]=A_1$};
\end{scope}
\end{tikzpicture}
\caption{The closed mirror-map geometry for local $\mathbb P^2$.
The interior point $v_0$ corresponds to the compact divisor
$S\cong\mathbb P^2$, and $c_1$ is the oriented compact flow around
the bounded face. Fattening the toric diagram gives the genus-one
mirror curve with three punctures, drawn schematically on the right.
The seam cycle $\delta_e$ surrounds the neck corresponding to $e$;
its orientation is chosen so that $[\delta_e]=A_1$ in
$H_1(\overline C_q,\mathbb Z)$, dual to $c_1$.}
\label{fig:local-p2-mirror-cycle}
\end{figure}
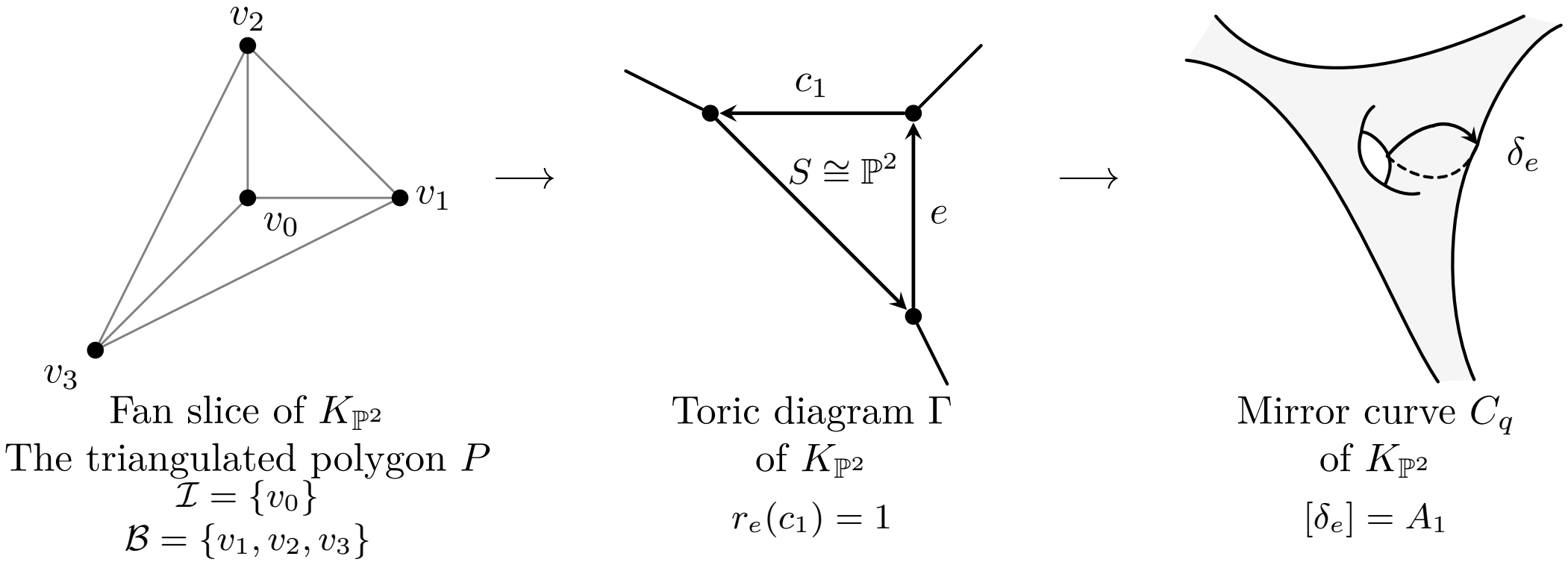

\begin{lem}[Finite part of the toric periods]
\label{gz-period-finite-part}
In the chosen $\{A_i,B_i\}$-cycles in $H_1(\overline{C}_q;\bZ)$, we have
\begin{equation}
\label{gz-period-asymptotic}
 2\pi\ii\tau_{ij}-\mathsf B_{ij}-\mathsf J_{ij}
 \longrightarrow 2\pi\ii N_{ij},\qquad N_{ij}\in\Z,
\end{equation}
as the mirror curve tends to the large radius limits $Q_e\rightarrow0$.
\end{lem}
\begin{proof}
Cut \(B_m\) into neck crossings and arcs on pairs of pants
(Figures~\ref{fig:neck-integral-crossing} and~\ref{fig:pants-vertex-finite-phase}).
In \(\oint_{B_m}\omega_\ell\) we first let all \(Q_e\to0\) at fixed
cutoff radius \(\rho\), then let \(\rho\to0\).

\smallskip
\noindent\emph{Neck integrals.}
For the wall in Figure~\ref{fig:toric-flags}(b) put
\(u=M_k/M_j,\ v=M_l/M_i,\ T=M_i/M_j\). By \eqref{eq:wall-relation},
\(uv=z_eT^{f_e}\) with \(z_e=\prod_s a_s^{l_s^{\,e}}\sim Q_e\).
Near the node \(H/M_j=1+T+u+Tv+o(1)\).
Each other term has nonnegative \(u\)- or \(v\)-exponent on its side.
Its coefficient vanishes since each wall \(e'\) crossed from that triangle
towards the lattice point contributes a positive power of \(z_{e'}\)
by \eqref{eq:wall-relation}.
By the implicit function theorem \(T\) is a unit with nodal value \(-1\),
so \(u\cdot v(-T)^{-f_e}=(-1)^{f_e}z_e\) is a plumbing equation.
By Lemma~\ref{lem:neck-circle-periods} the signed crossing count is \(r_{em}\)
and the coefficient of \(du/u\) is \(r_{e\ell}\). Hence
\[
 \int_{u=u_0}^{v=v_0}\omega_\ell
 \equiv r_{e\ell}(\log Q_e+\pi\ii f_e-\log u_0-\log v_0)+O(\rho)+o(1)
 \pmod{2\pi\ii\Z}.
\]
At \(|u_0|=|v_0|=\rho\) we have \(-T=1+O(\rho)+o(1)\).
Cauchy's estimates on fixed outer circles bound the primitives of the two
regular Laurent parts, normalized at zero, by \(O(\rho)\).

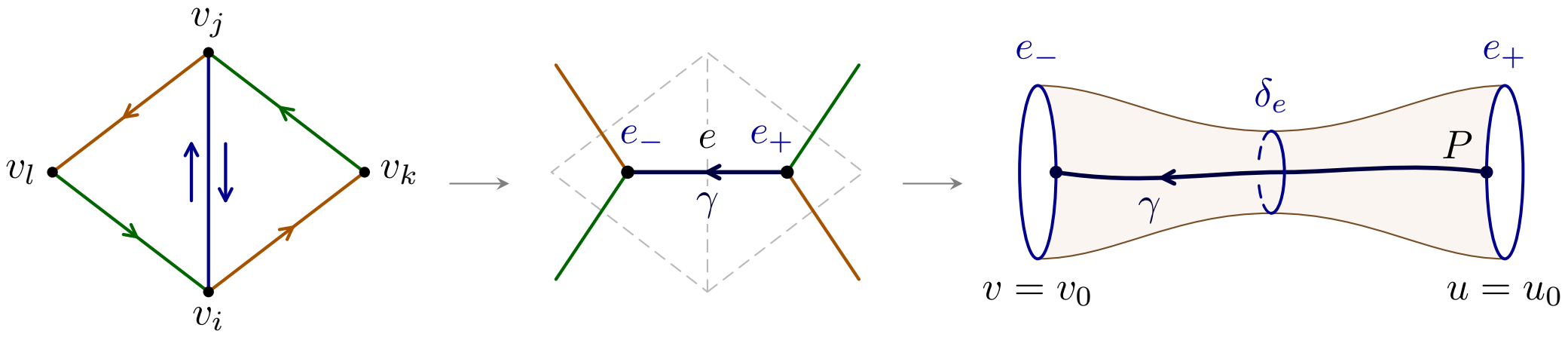
\begin{figure}[H]
\centering
\begin{tikzpicture}[font=\small,line cap=round,line join=round,>=stealth,
  route/.style={draw=blue!25!black,line width=1.05pt},
  rim/.style={line width=.75pt,fill=white},
  tip/.pic={\draw (-.105,.055)--(0,0)--(-.105,-.055);}]
\colorlet{flagone}{blue!55!black}
\colorlet{flagtwo}{orange!65!black}
\colorlet{flagthree}{green!40!black}
% (a) The common side is flag 1 on both triangles, with opposite orientations.
\begin{scope}
  \coordinate (i) at (0,-1.05); \coordinate (j) at (0,1.05);
  \coordinate (l) at (-1.37,0); \coordinate (k) at (1.37,0);
  \draw[flagtwo,thick] (i)--(k) pic[pos=.54,sloped]{tip};
  \draw[flagthree,thick] (k)--(j) pic[pos=.54,sloped,allow upside down]{tip};
  \draw[flagtwo,thick] (j)--(l) pic[pos=.54,sloped,allow upside down]{tip};
  \draw[flagthree,thick] (l)--(i) pic[pos=.54,sloped]{tip};
  \draw[flagone,thick] (i)--(j);
  \draw[flagone,thick] (-.15,-.25)--(-.15,.25) pic[at end,sloped]{tip};
  \draw[flagone,thick] (.15,.25)--(.15,-.25) pic[at end,sloped,allow upside down]{tip};
  \foreach \pt in {i,j,k,l} \fill (\pt) circle (1.35pt);
  \node[below] at (i) {$v_i$}; \node[above] at (j) {$v_j$};
  \node[right] at (k) {$v_k$}; \node[left] at (l) {$v_l$};
  \node at (0,-2.10) {(a) Adjacent triangles};
\end{scope}
\draw[gray,->] (2.12,-.10)--(2.64,-.10);
% (b) The plus triangle lies on the right, as in Figure 2(b).
\begin{scope}[xshift=4.38cm]
  \draw[black!27,densely dashed,thin]
    (0,-1.05)--(1.37,0)--(0,1.05)--(-1.37,0)--cycle (0,-1.05)--(0,1.05);
  \coordinate (plus) at (.70,0); \coordinate (minus) at (-.70,0);
  \draw[flagthree,thick] (plus)--(1.33,.94) (minus)--(-1.33,-.94);
  \draw[flagtwo,thick] (plus)--(1.33,-.94) (minus)--(-1.33,.94);
  \draw[route] (plus)--(minus) pic[pos=.50,sloped,allow upside down]{tip};
  \foreach \pt in {plus,minus} \fill (\pt) circle (1.65pt);
  \node[flagone] at (.57,.29) {$e_+$};
  \node[flagone] at (-.57,.29) {$e_-$};
  \node[fill=white,inner sep=1.5pt] at (0,.29) {$e$};
  \node[blue!25!black,fill=white,inner sep=1.5pt] at (0,-.29) {$\gamma$};
  \node at (0,-2.10) {(b) Dual graph};
\end{scope}
\draw[gray,->] (6.10,-.10)--(6.62,-.10);
% (c) The point P is the exit through flag 1 in the pair of pants.
\begin{scope}[xshift=9.33cm]
  \def\upperneck{(-2.05,.76) .. controls (-1.40,.76) and (-.87,.36) .. (0,.36)
    .. controls (.87,.36) and (1.40,.76) .. (2.05,.76)}
  \def\lowerneck{(2.05,-.76) .. controls (1.40,-.76) and (.87,-.36) .. (0,-.36)
    .. controls (-.87,-.36) and (-1.40,-.76) .. (-2.05,-.76)}
  \fill[brown!8!white] \upperneck -- \lowerneck -- cycle;
  \draw[brown!62!black,thin] \upperneck;
  \draw[brown!62!black,thin] \lowerneck;
  \draw[flagone,rim] (-2.05,0) ellipse (.16 and .76);
  \draw[flagone,rim] (2.05,0) ellipse (.16 and .76);
  \coordinate (P) at (1.89,0); \coordinate (exit) at (-1.89,0);
  \draw[flagone,line width=.65pt,densely dashed]
    (0,.36) arc (90:163:.115 and .36)
    (0,-.36) arc (270:197:.115 and .36);
  \draw[route] (P) .. controls (1.22,.09) and (.58,0) .. (.115,0)
    .. controls (-.59,0) and (-1.12,-.12) .. (exit)
    pic[pos=.55,sloped,allow upside down]{tip};
  \draw[flagone,line width=.75pt] (0,-.36) arc (-90:90:.115 and .36);
  \foreach \pt in {P,exit} \fill[blue!25!black] (\pt) circle (1.6pt);
  \node[above left,inner sep=3.25pt] at (P) {$P$};
  \node[below,blue!25!black] at (-1.07,-.09) {$\gamma$};
  \node[above,flagone] at (0,.39) {$\delta_e$};
  \node[above,flagone] at (2.05,.78) {$e_+$};
  \node[above,flagone] at (-2.05,.78) {$e_-$};
  \node[below] at (2.05,-.83) {$u=u_0$};
  \node[below] at (-2.05,-.83) {$v=v_0$};
  \node at (0,-2.10) {(c) Neck};
\end{scope}
\end{tikzpicture}
\caption{The path \(\gamma\) crosses the neck from \(u(P)=u_0\) at \(e_+\) to \(v=v_0\) at \(e_-\).}
\label{fig:neck-integral-crossing}
\end{figure}

\noindent\emph{Pair-of-pants integrals.}
Write \(x_s,y_s\) for the heights of \(c_\ell,c_m\) at \(v_s\).
For the triangle \((v_k,v_j,v_i)\) set \(U=M_k/M_i,\ V=M_j/M_i\).
On \(1+U+V=0\) the limiting residues in flag order are
\[
 a=x_i-x_j,\qquad b=x_k-x_i,\qquad c=x_j-x_k,\qquad a+b+c=0.
\]
Since \(\partial_{\epsilon_\ell}\log a_s\to x_s\) by \eqref{eq:gz-flat-coefficient},
the residue calculation in Lemma~\ref{lem:neck-circle-periods} gives, uniformly
on compact sets away from the punctures (cf.~\cite[Theorem~3.3]{HN2020}),
\[
 \lim_{Q_e\to0}\omega_\ell
 =-\frac{x_i+x_kU+x_jV}{V}\frac{dU}{U}
 =a\,\frac{dU}{U}+b\,\frac{dV}{V}
 =d\log F,\qquad F=(-1)^cU^aV^b.
\]
Thus \(\log F\) is a local primitive. Dividing the monomial opposite each
side by the one at its initial vertex gives the neck coordinates
\[
 z_1=U/V=M_k/M_j,\qquad z_2=V=M_j/M_i,\qquad z_3=1/U=M_i/M_k.
\]
They vanish simply at \(U=0,-1,\infty\), respectively. At the first puncture
\(V=-1/(1+z_1)\), so \(F=z_1^a(1+z_1)^c\) has leading coefficient one.
At the other punctures \(U=-1-z_2\) and \(V=-(1+z_3)/z_3\) give leading
terms \((-1)^bz_2^b\) and \((-1)^az_3^c\).

Orienting both necks along \(\gamma\) in Figure~\ref{fig:pants-vertex-finite-phase}
gives \(z_3(Q)=v_0^{\rm in}\) and \(z_1(P)=u_0^{\rm out}\). Thus
\[
 \exp\!\left(\int_Q^P d\log F\right)
 =\frac{F(P)}{F(Q)}
 =(-1)^a\frac{(u_0^{\rm out})^a}{(v_0^{\rm in})^c}(1+O(\rho)).
\]
The incoming and outgoing necks start with residues \(-c\) and \(a\),
respectively. 
The neck integrals contribute
\((v_0^{\rm in})^c\) and
\((u_0^{\rm out})^{-a}\) respectively, so
each path on pants contribute the factor $(-1)^a$, which is the leading coefficient of $F$ at the third puncture.

Each exit contributes the leading coefficient and each entry its inverse.
By Lemma~\ref{lem:neck-circle-periods}, exits minus entries at the three flags are
\(y_i-y_j,y_k-y_i,y_j-y_k\). 
We sum over 3 punctures of the pants, it gives 
 the sign \((-1)^{E_\triangle}\), where
\[
 E_\triangle=b(y_k-y_i)+a(y_j-y_k)
 \equiv \sum_{(p\to q)\in\partial\triangle}(x_p-x_q)y_p\pmod2.
\]
The two triangles sharing the side dual to \(e\) traverse it in opposite directions, giving
\[
 (x_p-x_q)y_p+(x_q-x_p)y_q=(x_p-x_q)(y_p-y_q)=r_{e\ell}r_{em}.
\]
Boundary heights vanish, so the pants contribute \((-1)^{\sum_e r_{e\ell}r_{em}}\).
Including the necks gives
\[
 2\pi\ii\tau_{\ell m}\equiv
 \sum_e r_{e\ell}r_{em}\bigl(\log Q_e+\pi\ii(f_e+1)\bigr)+o(1)
 \equiv\mathsf B_{\ell m}+\mathsf J_{\ell m}+o(1)\pmod{2\pi\ii\Z}.
\]
Here \(f_e+1\equiv f_e-1\pmod2\). Continuity on the fixed logarithmic sector determines \(N_{\ell m}\).
\end{proof}

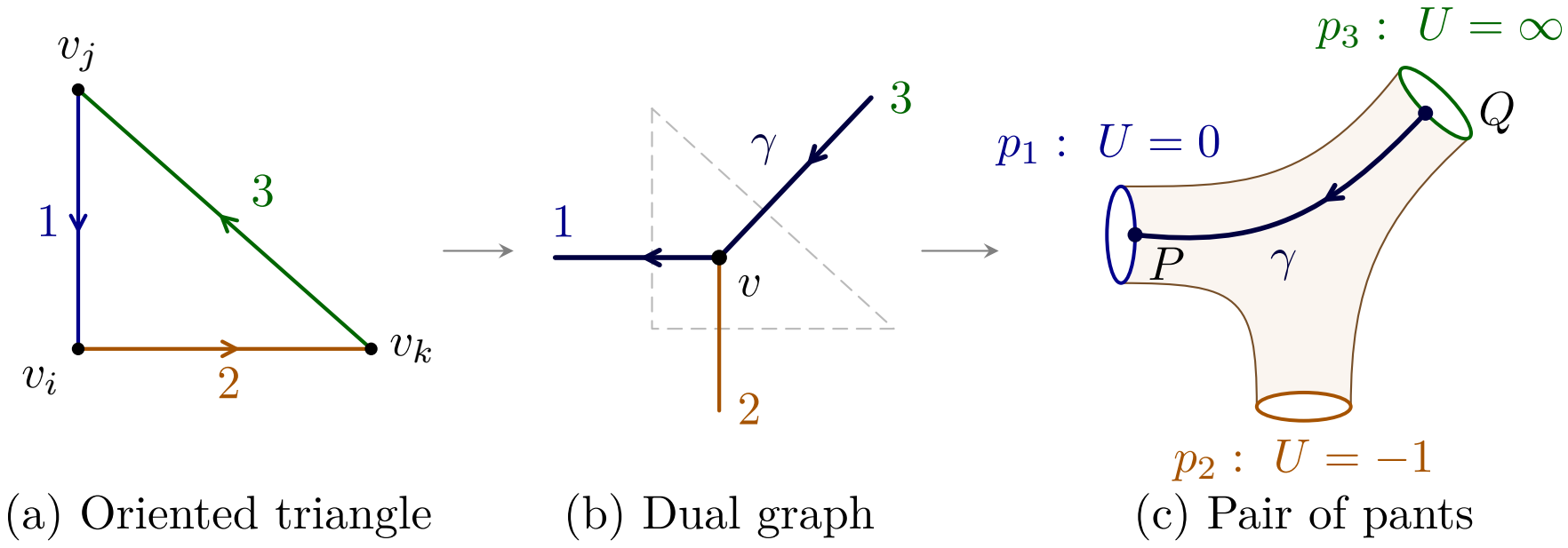
\begin{figure}[H]
\centering
\begin{tikzpicture}[font=\small,line cap=round,line join=round,>=stealth,
  route/.style={draw=blue!25!black,line width=1.05pt},
  rim/.style={line width=.75pt,fill=white},
  tip/.pic={\draw (-.105,.055)--(0,0)--(-.105,-.055);}]
\colorlet{flagone}{blue!55!black}
\colorlet{flagtwo}{orange!65!black}
\colorlet{flagthree}{green!40!black}
% The arrows follow the counterclockwise boundary of the triangle.
\begin{scope}
  \coordinate (i) at (0,-.85); \coordinate (j) at (0,1.08);
  \coordinate (k) at (2.18,-.85);
  \draw[flagone,thick] (j)--(i) pic[pos=.54,sloped,allow upside down]{tip};
  \draw[flagtwo,thick] (i)--(k) pic[pos=.54,sloped]{tip};
  \draw[flagthree,thick] (k)--(j) pic[pos=.51,sloped,allow upside down]{tip};
  \foreach \pt in {i,j,k} \fill (\pt) circle (1.35pt);
  \node[below left] at (i) {$v_i$}; \node[above] at (j) {$v_j$};
  \node[right] at (k) {$v_k$};
  \node[left,flagone] at (0,.10) {1};
  \node[below,flagtwo] at (1.12,-.86) {2};
  \node[above right,flagthree] at (1.15,.08) {3};
  \node at (1.04,-2.10) {(a) Oriented triangle};
\end{scope}
\draw[gray,->] (2.72,-.12)--(3.24,-.12);
% The local path enters through flag 3 and leaves through flag 1.
\begin{scope}[xshift=4.77cm]
  \draw[black!27,densely dashed,thin] (-.50,.94)--(-.50,-.70)--(1.30,-.70)--cycle;
  \coordinate (v) at (0,-.17);
  \draw[flagtwo,thick] (v)--(0,-1.31);
  \draw[route] (1.13,1.02)--(v) pic[pos=.40,sloped,allow upside down]{tip}
    --(-1.22,-.17) pic[pos=.45,sloped,allow upside down]{tip};
  \fill (v) circle (1.65pt); \node[below right] at (v) {$v$};
  \node[above,flagone] at (-1.16,-.15) {1};
  \node[right,flagtwo] at (0,-1.30) {2};
  \node[right,flagthree] at (1.13,1.02) {3};
  \node[above left,blue!25!black] at (.57,.39) {$\gamma$};
  \node at (0,-2.10) {(b) Dual graph};
\end{scope}
\draw[gray,->] (6.28,-.12)--(6.85,-.12);
% The three boundary circles have the same positions as their dual flags.
\begin{scope}[xshift=9.12cm]
  \begin{scope}[shift={(.98,.98)},rotate=45]
    \coordinate (upper) at (0,.36); \coordinate (lower) at (0,-.36);
    \coordinate (Q) at (-.105,0);
  \end{scope}
  \coordinate (P) at (-1.255,0);
  \def\armone{(-1.36,.36) .. controls (-.48,.36) and (.04,.34) .. (upper)}
  \def\armtwo{(lower) .. controls (.56,.12) and (.35,-.38) .. (.35,-1.28)}
  \def\armthree{(-.35,-1.28) .. controls (-.35,-.45) and (-.48,-.36) .. (-1.36,-.36)}
  \fill[brown!8!white] \armone -- \armtwo -- \armthree -- cycle;
  \draw[brown!62!black,thin] \armone;
  \draw[brown!62!black,thin] \armtwo;
  \draw[brown!62!black,thin] \armthree;
  \draw[flagone,rim] (-1.36,0) ellipse (.105 and .36);
  \draw[flagtwo,rim] (0,-1.28) ellipse (.35 and .105);
  \begin{scope}[shift={(.98,.98)},rotate=45]
    \draw[flagthree,rim] (0,0) ellipse (.105 and .36);
  \end{scope}
  \draw[route] (Q) .. controls (.17,.12) and (-.33,-.10) .. (P)
    pic[pos=.36,sloped,allow upside down]{tip};
  \foreach \pt in {P,Q} \fill[blue!25!black] (\pt) circle (1.6pt);
  \node[below right,inner sep=2.5pt] at (P) {$P$};
  \node[right,inner sep=11pt] at (Q) {$Q$};
  \node[below,blue!25!black] at (-.15,.02) {$\gamma$};
  \node[above,flagone] at (-1.45,.38) {$p_1:\ U=0$};
  \node[below,flagtwo] at (0,-1.39) {$p_2:\ U=-1$};
  \node[above,flagthree] at (1.02,1.25) {$p_3:\ U=\infty$};
  \node at (0,-2.10) {(c) Pair of pants};
\end{scope}
\end{tikzpicture}
\caption{The arc from flag 3 at \(Q\) to flag 1 at \(P\) continues into the neck in Figure~\ref{fig:neck-integral-crossing}.}
\label{fig:pants-vertex-finite-phase}
\end{figure}

\begin{prop}[Quadratic and linear normalization]
\label{gz-actual-normalization}
The matrix
\begin{equation}
\label{eq:gz-H-integral-proof}
 \mathsf H\in2\pi\ii\operatorname{Sym}_{\fg}(\Z)
\end{equation}
is constant in all closed moduli $(q_1,\dots,q_{\fp})$.
Moreover, for $g=1$,
\begin{equation}
\label{gz-f1-compact}
 \partial_{\epsilon_i}f_1
 =-\frac1{24}\int_XS_i c_2(TX).
\end{equation}
For \(g\geq2\), \(\check F_g-F_g^{\mathrm{vert}}\) is independent
of the filling fractions.
\end{prop}
\begin{proof}
For the mirror symmetry for genus-zero free energy
$$
  \frac{\partial^3 F_0^X}{\partial \tau_i\partial \tau_j\partial \tau_k}(\btau) = -\frac{\partial^3 \check{F}_0}{\partial \tau_i\partial \tau_j\partial \tau_k}(q).
$$
The $F^{\rm vert}_g:= [\hbar^{2g-2}]\log Z_{\rm vert}(Q,0;e^{-\hbar})$ consists of closed genus $g$ Gromov-Witten invariants with positive degree
For a divisor class \(D\), let \(\partial_D\) differentiate the
flat cohomology-valued coordinate \(\tau(q)\) in direction \(D\).
The genus-zero difference $f_0 := \check{F}_0-F_0^{\rm vert}$ satisfies
\begin{equation}
\label{gz-all-moduli-third}
 \partial_D\partial_{\epsilon_i}\partial_{\epsilon_j}f_0
 =-\int_XS_iS_jD,
\end{equation}
which is exactly the classical intersection number.

Let $x_a, y_a$ be the height of $c_i, c_j$, then 
$$
S_i= \sum_a x_aD_a,\qquad S_j = \sum_b y_bD_b.
$$
By $\sum_a D_a =0$, we have $$
-\int_X S_i S_j D
=\sum_{a<b}(x_a-x_b)(y_a-y_b)\int_XD_aD_bD.
$$
Only when $e$ is an inner edge $[v_a,v_b]$, we have $D_aD_b=C_e$. We also have $\partial_D \log Q_e = D\cdot C_e$, then
\begin{equation}
\label{gz-mixed-intersection}
 -\int_XS_iS_jD
 =\sum_e(D\cdot C_e)r_{ei}r_{ej}=\partial_D\mathsf B_{ij}.
\end{equation}
Equations \eqref{gz-all-moduli-third}--\eqref{gz-mixed-intersection}
show that \(d\mathsf H=0\), where the differential could be relative to $(q_1,\dots,q_\fp)$.
By the special geometry, 
$$
  {\sf H} = 2\pi {\rm i}\tau - {\sf B} -{\sf J} - {\rm Hess}_\ep F_0^{\rm vert}.
$$ 
${\rm Hess}_\ep F_0^{\rm vert}$ vanishes at large radius;
Lemma~\ref{gz-period-finite-part} fixes the constant. Then  we proves
\eqref{eq:gz-H-integral-proof}.

The genus one difference lies on the degree 0 contribution: 
$$
  \partial_{\ep_i} f_1 = \int_{X\times\overline{\cM}_{1,1}} S_i c_3(TX\otimes \bE^\vee)=
  -\frac{1}{24}\int_X S_i c_2(TX).
$$
For \(g\geq2\), the same equation makes all
remaining degree-zero terms independent of divisor coordinates.
\end{proof}

For \(1\leq i\leq\fg\), put \(V_i=\sum_{v\in V}s_{v,3}(c_i)\), using
the flag numbering of Setup~\ref{defn:graph}.
Let $\partial_i = \partial/\partial \ep_i$ and define the formal variable
\begin{equation}
\label{eq:gz-eta}
 \eta_i(\epsilon,m;\hbar)
 :=\exp\left(\frac{\partial_i f_0(\epsilon,m)}{\hbar}
 -\frac{\hbar V_i}{24}+\frac{\mathsf H_{ii}}2\right).
\end{equation}
Here \(f_0\) and \(\mathsf H\) are as in \eqref{eq:gz-BJH} and the
preceding definitions.
Under the identification
\begin{equation}
\label{eq:gz-fugacity-identification}
 \Xi_i^{-1}:=e^{2\pi\ii(w_i+\nu_i)}\eta_i(\epsilon,m;\hbar),
 \qquad
 \bXi^{-\bn}=e^{2\pi\ii\bn^T(w+\nu)}\prod_i\eta_i^{n_i}.
\end{equation}
We would have the complarison of the all-flux total partition function with nonperturbative topological recursion.
\begin{thm}%[Comparison of the all-flux total partition function with nonperturbative topological recursion]
\label{thm:gz-comparison}
For the smooth toric threefold, we have the identification of all-flux total partition function 
with nonperturbative topological recursion,
\begin{equation}
\label{eq:gz-main}
 \mathcal F_{0,\nu}(\epsilon,m,p;\hbar;w)
 =C(\epsilon,m;\hbar)\,
 Z^{\mathrm{total}}\bigl(Q(\epsilon,m),
 (R_\alpha(\epsilon,m)^dp_{\alpha,d})_{\alpha,d};\bXi\bigr),
\end{equation}
where \(\bXi\) is given by \eqref{eq:gz-fugacity-identification} and
\(\mathsf H\in2\pi\ii\operatorname{Sym}_{\fg}(\Z)\).
For arbitrary \(\mu\), put \(\epsilon'=\epsilon+\hbar\mu\). Then
\begin{equation}
\label{eq:gz-general-characteristic}
\begin{split}
 \mathcal F_{\mu,\nu}(\epsilon,m,p;\hbar;w)
 ={}&e^{2\pi\ii\mu^T(w+\nu)}C(\epsilon',m;\hbar)\\
 &\quad\cdot Z^{\mathrm{total}}\bigl(Q(\epsilon',m),
 (R_\alpha(\epsilon',m)^dp_{\alpha,d})_{\alpha,d};\bXi'\bigr),
\end{split}
\end{equation}
with \(\Xi_i'{}^{-1}=e^{2\pi\ii(w_i+\nu_i)}\eta_i(\epsilon',m;\hbar)\).
\end{thm}
\begin{proof}
  For fixed $\mu=0$, expand $\cF_{0,\nu}$ as \eqref{eq:gz-fourier} and expand $Z^{\mathrm{total}}$ as in Theorem~\ref{thm:multivariable-wyz}.
  The Proposition \ref{prop:tr-vertex} gives the identification of constant term.
  For general ${\bf n}\in\bZ^\fg$, the shift of $\ep\to\ep+\hbar{\bf n}$ gives the mirror map as Proposition \ref{prop:gz-closed-coordinates} and
  Proposition \ref{prop:gz-open-coordinates}.
  It suffices to prove
  \begin{equation}\label{eq:gz-discrepancy}
    \frac{C(\epsilon+\hbar\bn,m;\hbar)}
          {C(\epsilon,m;\hbar)P_\Gamma(\bn)}
    =\prod_i\eta_i^{n_i}.
  \end{equation}
 Following the definition, 
 $$
    \log C(\ep,m;\hbar) = \sum_{g\ge0}\hbar^{2g-2} f_g,
 $$
 where $f_g = \check{F}_g-F^{\rm vert}_g$.
 Let $U_i=U_\Ga(c_i)$ for $U_\Ga$ in \eqref{eq:graph-polynomials}, and let $L_i := F_{\rm lin}(c_i) = -\int_X S_i c_2(TX)$ in Lemma \ref{lem:linear-framing-intersection}. 
 By Proposition \ref{gz-actual-normalization}, 
 we have 
 \begin{align*}
  &\log C(\ep+\hbar{\bf n},m;\hbar) - \log C(\ep,m;\hbar)=
  \\
  &\qquad\frac1\hbar\sum_i n_i\partial_i f_0
   +\frac12\bn^T\operatorname{Hess}_\epsilon f_0\,\bn
   -\frac{\hbar}{6}K_\Ga(\bn) + \frac{\hbar}{24}\sum_i L_in_i.
 \end{align*}
 The \eqref{eq:canonical-prefactor} gives
    \begin{equation}\label{eq:gz-log-P}
    \log P_\Gamma(\bn)=\frac12\bn^T(\mathsf B+\mathsf J)\bn
      -\frac{\hbar}{6}K_\Ga(\bn)+\frac{\hbar}{24}\sum_iU_i n_i.
    \end{equation}
  It terms out that 
  \begin{align*}
    \log C(\ep+\hbar{\bf n},m;\hbar) - \log C(\ep,m;\hbar) - \log P_\Ga({\bf n}) =
    \\
    \sum_i n_i\left(\frac{\partial_i f_0}{\hbar}
                 -\frac{\hbar V_i}{24}\right)
 +\frac12\bn^T\mathsf H\bn
 \pmod{2\pi\ii\Z}.
  \end{align*}
  By \eqref{eq:gz-H-integral-proof} and \(n_i^2\equiv n_i\pmod2\),
\(\frac12\bn^T\mathsf H\bn\equiv\frac12\sum_i\mathsf H_{ii}n_i
\pmod{2\pi\ii\Z}\).
It gives
\begin{equation}\label{eq:gz-flux-coefficient}
 Z_{\rm TR}(\epsilon+\hbar\bn,m,p;\hbar)
 =C(\epsilon,m;\hbar)\prod_i\eta_i^{n_i}\,
   Z^{(\bn)}\bigl(Q(\epsilon,m),\mathcal R p\bigr).
\end{equation}
and \eqref{eq:gz-main} follows immediately. For arbitrary \(\mu\), apply
\eqref{eq:gz-main} at \(\epsilon'=\epsilon+\hbar\mu\) and restore the
common factor \(e^{2\pi\ii\mu^T(w+\nu)}\) in \eqref{eq:gz-fourier}.
This proves \eqref{eq:gz-general-characteristic}.
\end{proof}

\section{Crepant transformations}
\label{sec:crepant-transformations}

We consider a single wall-crossing between two toric Calabi--Yau
\(3\)-orbifolds \(\cX_+\) and \(\cX_-\). Following \cite{FLYZCTC}, we
describe the transformation of Aganagic--Vafa branes, the change of
polarization on the mirror curve, and the correspondence of open
phases. These determine the change of variables in the crepant
transformation theorem for open potentials.

\subsection{Crepant transformations and wall crossing}
\label{subsec:crepant-polarization}

Let \(G=\mathbb L\otimes_\Z\C^*\) act on \(\C^{3+\fp}\) by the
characters \(D_1,\ldots,D_{3+\fp}\) of
Section~\ref{subsec:inertia-cr}. Let 
$\cX_+$ and $\cX_-$ be two birationally equivalent toric Calabi-Yau 3-orbifolds.
i.e. There exists the birational map \(\varphi\colon\cX_+\dashrightarrow
\cX_-\) fitting into the diagram 
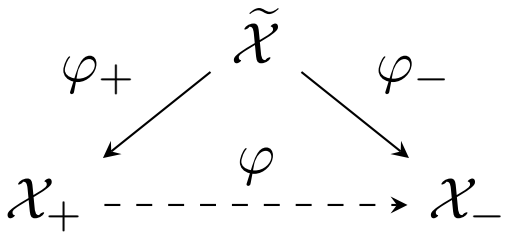
\[
\begin{tikzpicture}[baseline=(current bounding box.center),>=stealth]
 \node (top) at (0,1.12) {\(\widetilde{\cX}\)};
 \node (plus) at (-1.4,0) {\(\cX_+\)};
 \node (minus) at (1.4,0) {\(\cX_-\)};
 \draw[->] (top) -- node[above left] {\(\varphi_+\)} (plus);
 \draw[->] (top) -- node[above right] {\(\varphi_-\)} (minus);
 \draw[->,dashed] (plus) -- node[above] {\(\varphi\)} (minus);
\end{tikzpicture}
\qquad
 \varphi_+^*K_{\cX_+}=\varphi_-^*K_{\cX_-},
\]
where \(\widetilde{\cX}\) is a smooth toric Deligne--Mumford stack
and \(\varphi_\pm\) are projective birational morphisms. 
Wall-corssing of general smooth toric DM stacks are classified and studied by \cite{CIJ18}.
In the case of toric Calabi-Yau 3-orbifolds, $\cX_+$ and $\cX_-$ are related by a flop or a (partial) resolution.
See \cite[Section 2.10]{FLYZCTC} for more detail.

% \subsection{Aganagic-Vafa branes under wall-crossings.}
% \label{subsec:wall-crossing-branes}
We now describe how Aganagic-Vafa branes in the toric Calabi-Yau
3-orbifolds \(\cX_\pm\) transform under the crepant transformation
\(\varphi\). Let \(\tau_-\in\Sigma(\cX_-)(2)\) and consider the
corresponding brane \(\cL_{\tau_-}\). Consider the reference flag
\(\f_-=(\tau_-,\sigma_-)\), and the second reference flag
\(\f_-'=(\tau_-,\sigma_-')\) when \(\tau_-\) is inner. There are four cases:
\begin{itemize}
\item \emph{Case I: \(\Sigma(\cX_+)\) contains \(\tau_-,\sigma_-\)
(and \(\sigma_-'\)).} In this case, \(\cL_{\tau_-}\) is contained in
\(U_-\) and corresponds via the isomorphism \(\varphi|_{U_+}\) to the
Aganagic-Vafa brane \(\cL_{\tau_+}\) in \(\cX_+\), where we denote
\(\tau_+=\tau_-,\sigma_+=\sigma_-\) (and \(\sigma_+'=\sigma_-'\)).
See Figure~\ref{fig:wall-I}.
\end{itemize}

\begin{figure}[H]
\centering
\begin{tikzpicture}[x=.92cm,y=.92cm,line join=round,>=stealth,
                    line width=.6pt,font=\small]
 \draw (0,0)--(0,1)--(1,1)--(2,0)--cycle (0,1)--(1,0)--(1,1);
 \draw (5,0)--(5,1)--(6,1)--(7,0)--cycle (5,1)--(6,0) (5,1)--(7,0);
 \draw[->,dashed] (2.75,.5)--(3.85,.5);
 \draw (9.65,0)--(9.65,1)--(11.65,1)--(10.65,0)--cycle
       (9.65,1)--(10.65,0)--(10.65,1) node[above] {\(i^{\mathrm{ex}}\)};
 \draw (14.65,0)--(14.65,1)--(16.65,1)--(15.65,0)--cycle
       (14.65,1)--(15.65,0);
 \draw[->,dashed] (12.4,.5)--(13.5,.5);
 \foreach \x/\lab in {0/+,5/-,9.65/+,14.65/-}{
   \draw[line width=1.65pt] (\x,.42) ++(-.2,0) node[left] {\(\tau_{\lab}\)} -- ++(.4,0);
 }
\end{tikzpicture}
\caption{Illustration of Case I.}
\label{fig:wall-I}
\end{figure}

\begin{figure}[H]
\centering
\begin{tikzpicture}[x=.92cm,y=.92cm,line join=round,>=stealth,
                    line width=.6pt,font=\small]
 \draw (0,0)--(0,1)--(1,1)--(2,0)--cycle (0,1)--(1,0)--(1,1);
 \draw (5,0)--(5,1)--(6,1)--(7,0)--cycle (5,0)--(6,1)--(6,0);
 \draw[->,dashed] (2.75,.5)--(3.85,.5);
 \draw (9.65,0)--(9.65,1)--(11.65,1)--(10.65,0)--cycle
       (9.65,0)--(11.65,1) (9.65,0)--(10.65,1) node[above] {\(i^{\mathrm{ex}}\)};
 \draw (14.65,0)--(14.65,1)--(16.65,1)--(15.65,0)--cycle
       (14.65,0)--(16.65,1);
 \draw[->,dashed] (12.4,.5)--(13.5,.5);
 \foreach \x/\lab in {0/+,5/-,9.65/+,14.65/-}{
   \draw[line width=1.65pt] (\x,.5) ++(-.2,0) node[left] {\(\tau_{\lab}\)} -- ++(.4,0);
 }
\end{tikzpicture}
\caption{Illustration of Cases IIa and IIb.}
\label{fig:wall-II}
\end{figure}
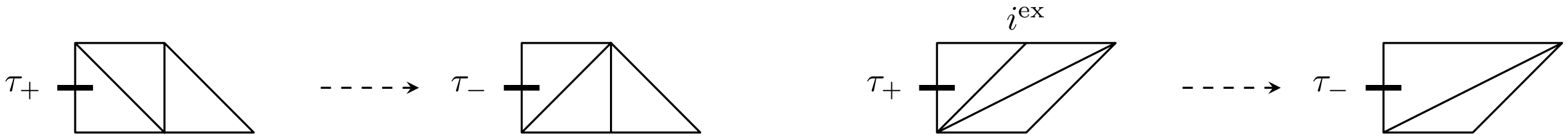

\begin{itemize}
\item \emph{Case II: \(\Sigma(\cX_+)\) contains \(\tau_-\) but not
\(\sigma_-\).} Geometrically, there are two subcases:
\begin{itemize}
 \item[--] Case IIa: \(\varphi\) is a flop, and \(\tau_-^{\mathrm{ex}}\)
 is a face of \(\sigma_-\) other than \(\tau_-\).
 \item[--] Case IIb: \(\varphi\) (partially) resolves the singularity at
 \(\fp_{\sigma_-}\) in \(\cX_-\) by a star subdivision centered at some
 \(b_{i^{\mathrm{ex}}}\) for \(i^{\mathrm{ex}}\in|\sigma_-|\setminus|\tau_-|\).
\end{itemize}
In either subcase, \(\cL_{\tau_-}\) is contained in \(U_-\) and
corresponds via the isomorphism \(\varphi|_{U_+}\) to the Aganagic-Vafa
brane \(\cL_{\tau_+}\) in \(\cX_+\), where we denote \(\tau_+=\tau_-\).
Let \(\sigma_+\in\Sigma(\cX_+)(3)\) be the cone spanned by
\(\tau_+,\tau_+^{\mathrm{ex}}\) in Case IIa and by
\(\tau_+,\rho_{i^{\mathrm{ex}}}\) in Case IIb. When \(\tau_-\) is inner,
\(\Sigma(\cX_+)\) also contains \(\sigma_-'\) and we denote
\(\sigma_+'=\sigma_-'\). See Figure~\ref{fig:wall-II}.
\item \emph{Case II': \(\tau_-\) is inner, \(\Sigma(\cX_+)\) contains
\(\tau_-\) and \(\sigma_-\) but not \(\sigma_-'\).} This case is symmetric
to Case II and can be treated analogously.
\end{itemize}

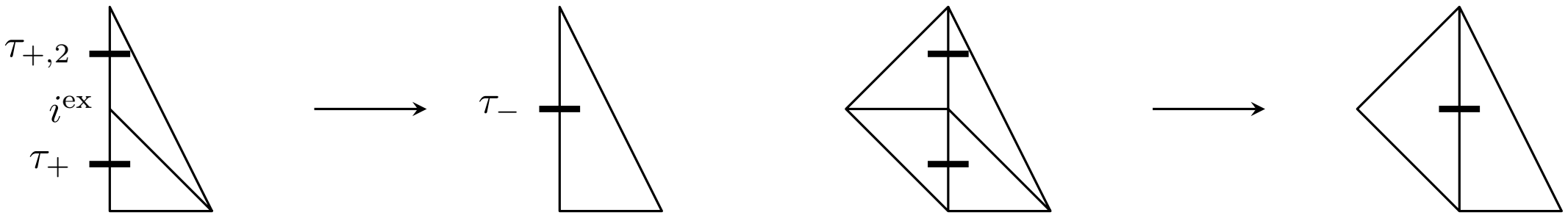
\begin{figure}[H]
\centering
\begin{tikzpicture}[x=.92cm,y=.92cm,line join=round,>=stealth,
                    line width=.6pt,font=\small]
 \draw (0,0)--(0,2)--(1,0)--cycle (0,1) node[left] {\(i^{\mathrm{ex}}\)} --(1,0);
 \draw (4.4,0)--(4.4,2)--(5.4,0)--cycle;
 \draw[->] (2,1)--(3.1,1);
 \draw (7.2,1)--(8.2,2)--(9.2,0)--(8.2,0)--cycle
       (8.2,2)--(8.2,0) (7.2,1)--(8.2,1)--(9.2,0);
 \draw (12.2,1)--(13.2,2)--(14.2,0)--(13.2,0)--cycle (13.2,2)--(13.2,0);
 \draw[->] (10.2,1)--(11.3,1);
 \draw[line width=1.65pt] (-.2,.46) node[left] {\(\tau_+\)} --(.2,.46)
       (-.2,1.54) node[left] {\(\tau_{+,2}\)} --(.2,1.54)
       (4.2,1) node[left] {\(\tau_-\)} --(4.6,1)
       (8,.46)--(8.4,.46) (8,1.54)--(8.4,1.54) (13,1)--(13.4,1);
\end{tikzpicture}
\caption{Illustration of Case III.}
\label{fig:wall-III}
\end{figure}

\begin{itemize}
\item \emph{Case III: \(\Sigma(\cX_+)\) does not contain \(\tau_-\) and
\(\varphi\) is a (partial) resolution.} In this case, \(\cL_{\tau_-}\)
is ineffective and \(\varphi\) (partially) resolves \(\fl_{\tau_-}\) by
a star subdivision centered at some \(b_{i^{\mathrm{ex}}}\) with
\(i^{\mathrm{ex}}\in I'_{\tau_-}\). The ray \(\rho_{i^{\mathrm{ex}}}\)
subdivides \(\tau_-\) into two cones \(\tau_+,\tau_{+,2}\in\Sigma(\cX_+)(2)\),
and the preimage of \(\cL_{\tau_-}\) under \(\varphi\) consists of the two
Aganagic-Vafa branes \(\cL_{\tau_+}\) and \(\cL_{\tau_{+,2}}\). We have
\(\fm_{\tau_-}=\fm_{\tau_+}+\fm_{\tau_{+,2}}\). The ray
\(\rho_{i^{\mathrm{ex}}}\) also subdivides \(\sigma_-\) (resp.
\(\sigma_-'\) when \(\tau_-\) is inner) into two cones
\(\sigma_+,\sigma_{+,2}\) (resp. \(\sigma_+',\sigma_{+,2}'\)) in
\(\Sigma(\cX_+)(3)\) that contain \(\tau_+,\tau_{+,2}\) respectively.
Here, we assume \(i_3^{(\tau_-,\sigma_-)}\in I'_{\tau_+}\).
See Figure~\ref{fig:wall-III}.
\end{itemize}

\begin{figure}[H]
\centering
\begin{tikzpicture}[x=.92cm,y=.92cm,line join=round,>=stealth,
                    line width=.6pt,font=\small]
 \draw (0,1)--(1,2)--(2,0)--(1,0)--cycle (0,1)--(2,0);
 \draw[->,dashed] (3,1)--(4,1);
 \draw (5,1)--(6,2)--(7,0)--(6,0)--cycle (6,2)--(6,0);
 \draw[line width=1.65pt] (5.8,1) node[left,inner sep=1pt] {\(\tau_-\)} --(6.2,1);
\end{tikzpicture}
\caption{Illustration of Case IV.}
\label{fig:wall-IV}
\end{figure}
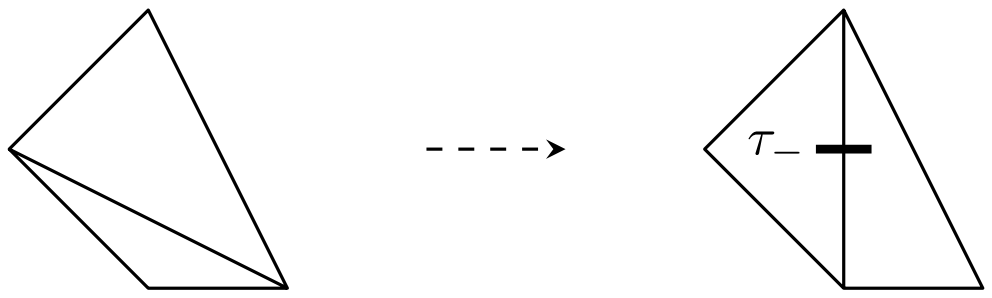

\begin{itemize}
\item \emph{Case IV: \(\varphi\) is a flop and
\(\tau_-=\tau_-^{\mathrm{ex}}\) (which is inner).} In this case,
\(\cL_{\tau_-}\) does not naturally induce any Aganagic-Vafa brane(s)
in \(\cX_+\). We will thus not consider this case in the paper.
See Figure~\ref{fig:wall-IV}.
\end{itemize}

We denote \(\f_+=(\tau_+,\sigma_+)\) (and
\(\f_+'=(\tau_+,\sigma_+')\)). In Case III, we denote
\(\f_{+,2}=(\tau_{+,2},\sigma_{+,2})\) (and
\(\f_{+,2}'=(\tau_{+,2},\sigma_{+,2}')\)).

\begin{figure}[H]
\centering
\begin{tikzpicture}[x=.9cm,y=.9cm,line join=round,>=stealth,
                    line width=.6pt,font=\small]
 \foreach \x in {0,5.3}{
   \foreach \y in {0,4.15}{
     \begin{scope}[shift={(\x,\y)}]
       \draw (-1,0)--(0,1)--(1,-1)--(0,-1)--cycle;
     \end{scope}
   }
 }
 \draw (0,5.15)--(0,3.15) (-1,4.15)--(0,4.15)--(1,3.15);
 \draw (5.3,5.15)--(5.3,3.15);
 \draw (-1,0)--(0,0)--(0,1) (0,0)--(1,-1)--(-1,0);
 \draw (4.3,0)--(6.3,-1);
 \node[left] at (-1.18,4.65) {\(\lvert J_\Sigma\rvert=8\)};
 \node[right] at (6.48,4.65) {\(\lvert J_\Sigma\rvert=6\)};
 \node[left] at (-1.18,-.5) {\(\lvert J_\Sigma\rvert=8\)};
 \node[right] at (6.48,-.5) {\(\lvert J_\Sigma\rvert=5\)};
 \draw[->] (2.05,4.15)--node[above] {\(\lvert J_\Sigma^\varphi\rvert=6\)} (3.25,4.15);
 \draw[->] (2.05,0)--node[above] {\(\lvert J_\Sigma^\varphi\rvert=5\)} (3.25,0);
 \draw[<->,dashed] (0,1.5)--node[left] {\(\lvert J_\Sigma^\varphi\rvert=7\)} (0,2.65);
 \draw[<->,dashed] (5.3,1.5)--node[right] {\(\lvert J_\Sigma^\varphi\rvert=4\)} (5.3,2.65);
\end{tikzpicture}
\caption{Example of four \(K\)-equivalent toric Calabi-Yau 3-orbifolds (each
labeled with the number of open phases) and secondary wall-crossings (each
labeled with the number of corresponding open phases).}
\label{fig:wall-example}
\end{figure}
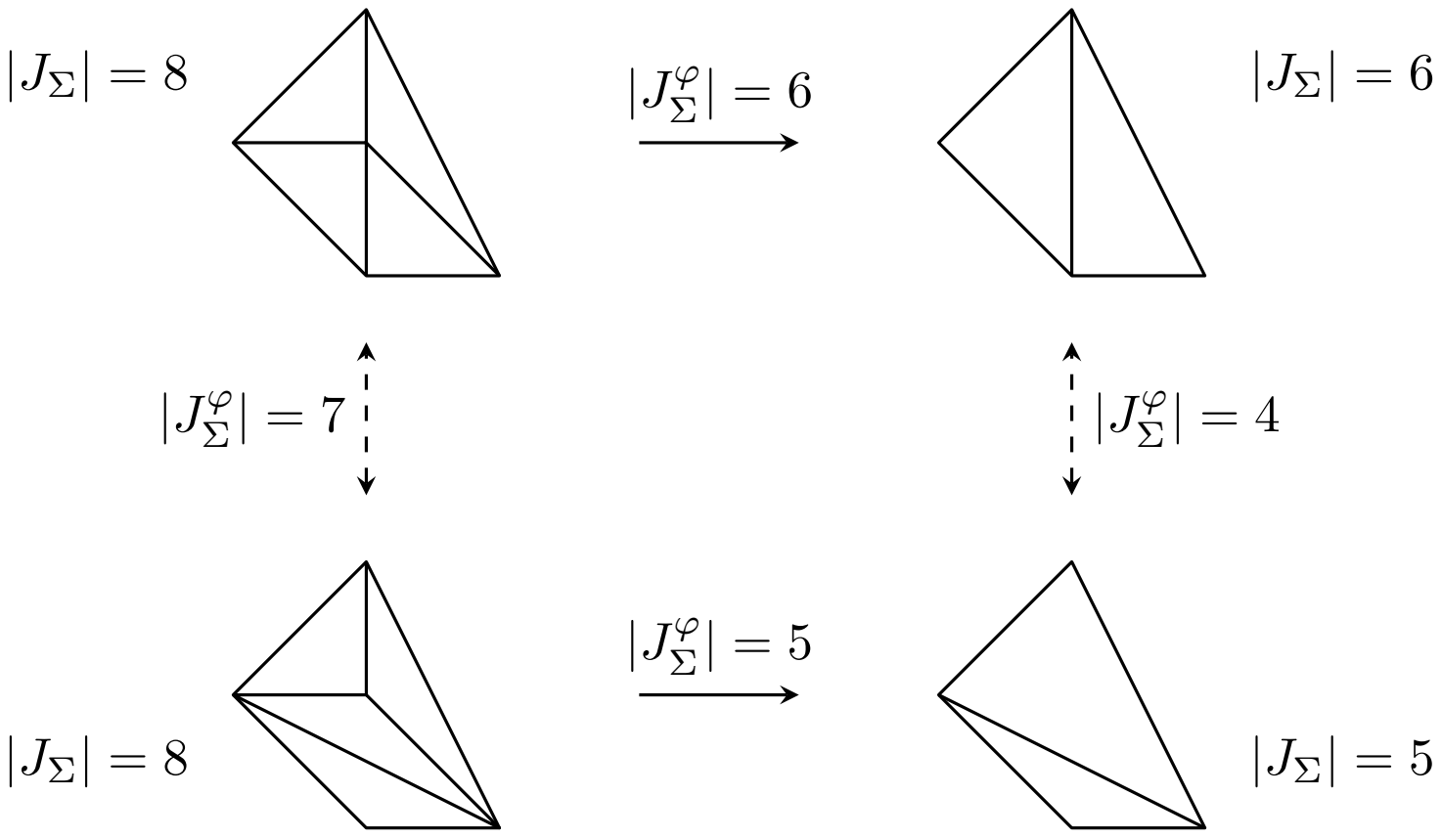

In Case I or II, there is a canonical identification
\(G_{\tau_-}\cong G_{\tau_+}\), and an open phase \((\tau_-,\eta)\) in
\(J_{\Sigma(\cX_-)}\) is also an open phase in \(J_{\Sigma(\cX_+)}\).
In Case III, the \(\fm_{\tau_-}\) open phases in \(J_{\Sigma(\cX_-)}\)
associated to \(\tau_-\) correspond to the
\(\fm_{\tau_+}+\fm_{\tau_{+,2}}\) open phases in \(J_{\Sigma(\cX_+)}\)
associated to \(\tau_+\) or \(\tau_{+,2}\); we will fix a bijection
between the two sets via parallel transports on the mirror curves in
Section~\ref{subsec:ctc-open} below. Let
\(J_{\Sigma(\cX_\pm)}^\varphi\subseteq J_{\Sigma(\cX_\pm)}\)
denote the subset of open phases that arise in Cases I-III above.
Then \(|J_{\Sigma(\cX_+)}^\varphi|=|J_{\Sigma(\cX_-)}^\varphi|\).
See Figure~\ref{fig:wall-example} for an example.

Moreover, we use the same cocharacter \(\sv\in N'\) satisfying
Assumption~\ref{ass:generic-common-framing} for both \(\cX_\pm\)
to introduce framings for Aganagic-Vafa branes in the two toric
Calabi-Yau 3-orbifolds. We have
\[
 \mathsf a_{\tau_+}=\mathsf a_{\tau_-}
\]
in Case I or II, and
\[
 \mathsf a_{\tau_+}=\mathsf a_{\tau_{+,2}}=\mathsf a_{\tau_-}
\]
in Case III.

Let \(W=\widetilde{\mathrm{Nef}}(\cX_+)\cap\widetilde{\mathrm{Nef}}(\cX_-)\)
be the common wall of the two chambers in the secondary fan.
Since \(W\) is a rational polyhedral cone of dimension \(\fp-1\), we
can choose \(\fp-1\) linearly independent vectors
\(H_2,\ldots,H_\fp\in W\cap\bL^\vee_\Q\). Choose
\(H_1^\pm\in\bL^\vee_\Q\cap(\widetilde{\mathrm{Nef}}(\cX_\pm)\setminus W)\)
so that, up to reordering, \(H_1^\pm,H_2,\ldots,H_\fp\) are nef bases
as in Section~\ref{subsec:i-function}. The images of \(H_1^+\) and
\(H_1^-\) in \(\bL^\vee_\R/\operatorname{Span}_\R(W)\) lie on opposite
rays. Hence
\begin{equation}\label{eq:wall-nef-bases}
 H_1^+=-c_1H_1^-+\sum_{a=2}^{\fp}c_aH_a,\qquad
 c_1\in\Q_{>0},\quad c_a\in\Q\quad(2\leq a\leq\fp).
\end{equation}
Let \(q_\pm=(q_{\pm,1},\ldots,q_{\pm,\fp})\) be the corresponding
closed moduli parameters and let \(P_\pm\) be the points \(q_\pm=0\).
On the overlap of the two charts, writing \(q^\beta\) in the two
bases gives
\[
 q_{+,1}^{\langle H_1^+,\beta\rangle}
 \prod_{a=2}^{\fp}q_{+,a}^{\langle H_a,\beta\rangle}
 =
 q_{-,1}^{\langle H_1^-,\beta\rangle}
 \prod_{a=2}^{\fp}q_{-,a}^{\langle H_a,\beta\rangle},
 \qquad \beta\in\bL.
\]
Substituting \eqref{eq:wall-nef-bases} and comparing the coefficients
of \(H_1^-,H_2,\ldots,H_\fp\) after taking logarithms, we obtain
\begin{equation}\label{eq:closed-wall-coordinates}
 q_{-,1}=q_{+,1}^{-c_1},\qquad
 q_{-,a}=q_{+,a}q_{+,1}^{c_a},\quad 2\leq a\leq\fp.
\end{equation}
We fix the branches of the logarithms and the path of analytic
continuation from \(P_-\) to \(P_+\) as in \cite[Convention~6.1]{FLYZCTC}.

\subsection{Analytic continuation of topological recursion invariants}
\label{subsec:ctc-recursion}
In this subsection, we study the analytic continuation of the topological
recursion invariants. Consider the symplectic basis
\(A_\pm=\{A_{\pm,1},\ldots,A_{\pm,\fg}\}\),
\(B_\pm=\{B_{\pm,1},\ldots,B_{\pm,\fg}\}\) of
\(H_1(\bar C_{q_\pm};\C)\). Recall that the fundamental bidifferential
of the second kind \(B_\pm(p,p')\) on \(\bar C_{q_\pm}\) is normalized
by $\{A_{\pm,i}\}_{i=1}^\fg$. By an abuse of notation, we use \(A_-\), \(B_-\) to
denote their respective Gauss-Manin parallel transports along the path
in \cite[Convention~6.1]{FLYZCTC}, and \(B_-(p,p')\) to denote its analytic continuation.
Writing \(A_\pm,B_\pm\) as column vectors, we have
\begin{align*}
 A_+ &= M_{11}A_-+M_{12}B_-,\\
 B_+ &= M_{21}A_-+M_{22}B_-.
\end{align*}

On \(\bar C_{q_+}\), let \(\omega_i^\pm\), \(i=1,\ldots,\fg\), be the
holomorphic 1-form normalized by
\[
 \frac{1}{2\pi\sqrt{-1}}\int_{A_{\pm,j}}\omega_i^\pm=\delta_{i,j}.
\]
We define the column vectors
\[
 \omega^\pm=
 \begin{bmatrix}
   \omega_1^\pm\\
   \vdots\\
   \omega_\fg^\pm
 \end{bmatrix}.
\]
Define the \(\fg\times\fg\) matrix \(\tau=(\tau_{ij})\) by
\[
 \tau_{ij}\coloneqq\frac{1}{2\pi\sqrt{-1}}\int_{B_{-,j}}\omega_i^-.
\]
In addition, define
\begin{equation}\label{eq:ctc-kappa}
   \kappa\coloneqq -M_{12}^T(M_{11}^T+\tau M_{12}^T)^{-1}
\end{equation}
which is a symmetric \(\fg\times\fg\) matrix. Then we have
\begin{equation}\label{eq:bergman-transformation}
 B_+(p,p')=B_-(p,p')+
 \frac{1}{2\pi\sqrt{-1}}\omega^-(p')^T\kappa\omega^-(p).
\end{equation}

For \(g\in\mathbb Z_{\geq0}\), \(n\in\mathbb Z_{\geq1}\),
let \(\omega^\pm_{g,n}\) denote the topological recursion invariant on
\(C_{q_\pm}\) and \(\check F^\pm_g\) denote the free energy. By an abuse
of notation, we use \(\omega^-_{g,n}\) and \(\check F^-_g\) to denote
their analytic continuations along the path in
\cite[Convention~6.1]{FLYZCTC}.
We now give a graph
sum formula that expresses \(\omega^+_{g,n}\), for \(2g-2+n>0\), in
terms of \(\omega^-_{g',n'}\) with \(g'\leq g\), \(n'\leq n\) and
their derivatives.
Consider connected graphs \(\Gamma\) with vertex set \(V(\Gamma)\),
edge set \(E(\Gamma)\), and ordered leaves \(L(\Gamma)=\{l_1,\ldots,l_n\}\).
Suppose \(L(\Gamma)\) is partitioned into the following two subsets.
\begin{itemize}
 \item \(L^o(\Gamma)\) is the set of ordinary leaves in \(\Gamma\),
 indexed by \(I\subset\{1,\ldots,n\}\).
 \item \(L^t(\Gamma)\) is the set of transformation leaves in \(\Gamma\),
 indexed by \(J\subset\{1,\ldots,n\}\).
\end{itemize}
Then \(I\sqcup J=\{1,\ldots,n\}\). For a vertex \(v\in V(\Gamma)\),
let \(H(v)\) be its incident half-edges, including leaves, and put
\(I(v)=\{i\in I:v(l_i)=v\}\), \(n(v)=|I(v)|\). Here \(v(l_i)\) is
the vertex incident to \(l_i\). Write \(v_1(e),v_2(e)\) for the
endpoints of an edge \(e\). Introduce the genus label
\(g:V(\Gamma)\to\mathbb Z_{\geq0}\).
A labeled graph \(\vec\Gamma=(\Gamma,g)\) is stable if
\(2g(v)-2+\operatorname{val}(v)>0\) for all \(v\in V(\Gamma)\), where
\(\operatorname{val}(v)=|H(v)|\). The genus of \(\vec\Gamma\) is
\[
 g(\vec\Gamma)=\sum_{v\in V(\Gamma)}g(v)+|E(\Gamma)|-|V(\Gamma)|+1.
\]
Let \(\mathbf\Gamma\) denote the set of isomorphism classes of stable
labeled graphs as above. For \(g,n\in\mathbb Z_{\geq0}\) and a
partition \(\{1,\ldots,n\}=I\sqcup J\), define
\[
 \mathbf\Gamma_{g,I,J}=
 \left\{\vec\Gamma\in\mathbf\Gamma:
 \begin{gathered}
 g(\vec\Gamma)=g,\quad |L(\Gamma)|=n,\\[-2pt]
 I\text{ indexes }L^o(\Gamma),\quad J\text{ indexes }L^t(\Gamma)
 \end{gathered}\right\}.
\]
An automorphism of \(\vec\Gamma\) preserves the vertex genera and the
individual leaf labels.

\Needspace{5\baselineskip}
\begin{thm}[{\cite[Theorem~6.7]{FLYZCTC}}]
\label{thm:ctc-b-model}
For \(g\in\mathbb Z_{\geq0}\), \(n\in\mathbb Z_{\geq1}\) with
\(2g-2+n>0\), we have
\begin{equation}\label{eq:ctc-b-graph-sum}
\begin{aligned}
 \omega^+_{g,n}
 &=\sum_{I\sqcup J=\{1,\ldots,n\}}\ \sum_{\vec\Gamma\in\mathbf\Gamma_{g,I,J}}
 \frac{1}{|\operatorname{Aut}(\vec\Gamma)|}
 \prod_{v\in V(\Gamma)}\omega^-_{g(v),I(v)}\\
 &\quad{}\cdot
 \prod_{e\in E(\Gamma)}
 \frac{(\partial_{t_c^-}^{v_2(e)})^T\kappa\,\partial_{t_c^-}^{v_1(e)}}{2\pi\ii}
 \prod_{j\in J}
 \frac{\omega^-(p_j)^T\kappa\,\partial_{t_c^-}^{v(l_j)}}{2\pi\ii}.
\end{aligned}
\end{equation}
Here, for \(v\in V(\Gamma)\), \(\omega^-_{g(v),I(v)}\) denotes
\(\omega^-_{g(v),n(v)}\) defined on the factors of \((C_{q_+})^n\)
indexed by \(I(v)\). When \(I(v)=\varnothing\),
\(\omega^-_{g(v),I(v)}\) is understood as the free energy
\(\check F^-_{g(v)}\). Moreover, \(t_1^-,\ldots,t_{\fg}^-\) are the
flat coordinates defined by \(A_{-,1},\ldots,A_{-,\fg}\) respectively,
and \(\partial_{t_c^-}^{v}\) is the column vector of differential
operators \(\partial_{t_c^-}=(\partial_{t_1^-},\ldots,\partial_{t_{\fg}^-})^T\)
that acts on \(\omega^-_{g(v),I(v)}\).
\end{thm}

The proof is given in \cite[Section~6.4]{FLYZCTC}.
For \(\vec\Gamma\in\mathbf\Gamma_{g,I,J}\), the contribution of
a vertex \(v\) to \eqref{eq:ctc-b-graph-sum} is a sum of terms of the form
\begin{equation}\label{eq:ctc-unstable-vertex}
 \left(\prod_{h\in H(v)\setminus L^o(\Gamma)}\partial_{t^-_{i_h}}\right)
 \omega^-_{g(v),I(v)}
 =
 \int_{\substack{p_h\in B_{-,i_h}\\h\in H(v)\setminus L^o(\Gamma)}}
 \omega^-_{g(v),H(v)} .
\end{equation}
Here \(i_h\in\{1,\ldots,\fg\}\), and the arguments on the right are
indexed by \(H(v)\). When \(n(v)=0\) or \(2g(v)-2+n(v)\leq0\),
the left-hand side is interpreted as the integral on the right.
In particular, only the third or higher derivatives of \(\check F^-_0\)
and the first or higher derivatives of \(\check F^-_1\) enter the formula.
See \cite[Remark~6.8]{FLYZCTC}.

\subsection{Correspondence of open phases}
\label{subsec:ctc-open}

In this subsection, we describe the correspondence of open phases in
\(\cX_\pm\). As in Section~\ref{subsec:crepant-polarization}, let
\(\tau_-\in\Sigma(\cX_-)(2)\) and consider the corresponding brane
\(\cL_{\tau_-}\), with reference flag \(\f_-=(\tau_-,\sigma_-)\).
Write \(\fm=\fm_{\tau_-}\), \(X_-=X_{\f_-}\) and \(Y_-=Y_{\f_-}\).
As discussed in Section~\ref{subsec:remodeling}, in the limit
\(q_-\to0\), \(X_-\to0\), the mirror curve equation becomes
\[
 0=H_-(0,Y_-,0)=Y_-^\fm+1.
\]
We note that in the inner case, as shown in
\cite[Lemmas~4.4, 5.3]{Yu25b}, any negative power \(X_-^{-1}\)
comes together with a factor of \(q_{-,a}\) for some \(a\neq1\).
For \(\boldsymbol\eta_-=(\tau_-,\eta_-)\in J_{\Sigma(\cX_-)}\), the region
\(U_{\boldsymbol\eta_-}\subset C_{q_-}\) corresponds to the solution
to the mirror curve equation with limit
\begin{equation}\label{eq:open-phase-limit}
 \lim_{q_-\to0,X_-\to0}\log Y_-
 =-\frac{\pi\sqrt{-1}}{\fm}+\frac{2\pi\sqrt{-1}}{\fm}\bar\eta_-.
\end{equation}

For \(\cX_+\), write \(X_+=X_{\f_+}\) and \(Y_+=Y_{\f_+}\).
In Case III, write \(\fm_1=\fm_{\tau_+}\) and
\(\fm_2=\fm_{\tau_{+,2}}\). The change of variables leading to the
identification \cite[equation~(27)]{FLYZCTC} is
\begin{equation}\label{eq:open-flag-change}
 X_-=
 \begin{cases}
  X_+ & \text{in Case I},\\
  X_+Y_+^b q_{+,1}^{c/\fr_{\f_+}} & \text{in Case II},\\
  X_+q_{+,1}^{c_1\fs_{\f_+}/(\fm_1\fr_{\f_+})} & \text{in Case III},
 \end{cases}
 \qquad
 Y_-=
 \begin{cases}
  Y_+ & \text{in Case I or II},\\
  Y_+q_{+,1}^{c_1/\fm_1} & \text{in Case III},
 \end{cases}
\end{equation}
where in Case III, \(c_1\in\Q_{>0}\) is defined in
\eqref{eq:wall-nef-bases}, and in Case II, \(b\in\Z\) is such that
\(e_1^{\f_-}=e_1^{\f_+}+be_2^{\f_+}\), and \(c\in\Z_{\geq0}\) denotes
the coefficient of \(D_{i_1^{\f_-}}\) in the expression of \(H_1^+\)
as a linear combination of basis vectors in \(\{D_i:i\in I_{\sigma_+}\}\)
(which is \(s^{\sigma_+}_{1i_1^{\f_-}}\) in the notation in
\cite[Section~3.1]{FLYZCTC}). The framings are related by
\[
 \mathsf f_-=
 \begin{cases}
  \mathsf f_+ & \text{in Case I or III},\\
  \mathsf f_+-b & \text{in Case II}.
 \end{cases}
\]
In particular, we have \(\mathsf a_{\f_-}=\mathsf a_{\f_+}\) in all cases.

Recall that the path for analytic continuation (see
\cite[Convention~6.1]{FLYZCTC}) is contained in
\(\cB=\{q_{\pm,2}=\cdots=q_{\pm,\fp}=0\}\). First, consider Case I or II,
and write \(Y_+=Y_-\eqqcolon Y\). In the limit
\(q_{\pm,2},\ldots,q_{\pm,\fp}\to0\), \(X_\pm\to0\), the mirror curve
equation becomes
\[
 0=H_\pm(0,Y,(q_{\pm,1},0,\ldots,0))=Y^\fm+1
\]
for any \(q_{\pm,1}\). For \(\eta\in G_{\tau_-}^*\cong G_{\tau_+}^*\),
the solution \eqref{eq:open-phase-limit} pertains the same limit under
\(q_+\to0\), \(X_+\to0\) after analytic continuation (in general along
any path in \(\cB\)). Therefore, the region \(U_{(\tau_-,\eta)}\subset C_{q_-}\)
corresponds to the region \(U_{(\tau_+,\eta)}\subset C_{q_+}\) under
analytic continuation.

Now consider Case III. In the limit \(q_{+,2},\ldots,q_{+,\fp}\to0\),
\(X_+\to0\), the mirror curve equation becomes
\begin{equation}\label{eq:open-phase-case-iii}
 0=H_+(0,Y_+,(q_{+,1},0,\ldots,0))
 =q_{+,1}^{c_1\fm/\fm_1}Y_+^\fm+Y_+^{\fm_1}+1.
\end{equation}
As analyzed in \cite{Yu25b}, the \(\fm\) solutions given in
\eqref{eq:open-phase-limit} correspond to the \(\fm\) solutions to
\eqref{eq:open-phase-case-iii} near \(P_+\) under analytic continuation.
There are two types of solutions near \(P_+\). For the first type, an
element \(\eta_+\in G_{\tau_+}^*\) gives a solution with limit
\[
 \lim_{q_+\to0,X_+\to0}\log Y_+
 =-\frac{\pi\sqrt{-1}}{\fm_1}+\frac{2\pi\sqrt{-1}}{\fm_1}\bar\eta_+,
\]
which corresponds to the region \(U_{(\tau_+,\eta_+)}\subset C_{q_+}\).
There are \(\fm_1\) such solutions. For the second type, consider the
mirror curve equation written with respect to the flag
\(\f_{+,2}=(\tau_{+,2},\sigma_{+,2})\), in the variables
\begin{equation}\label{eq:open-flag-change-second}
 X_{\f_{+,2}}=X_+Y_+^{b_2}
 q_{+,1}^{c_1\fm(\fm_1+\fs_{\f_+}+b_2\fr_{\f_+})/(\fm_1\fm_2\fr_{\f_+})},
 \qquad
 Y_{\f_{+,2}}=Y_+q_{+,1}^{c_1\fm/\fm_1\fm_2},
\end{equation}
where \(b_2\in\Z\) is such that \(e_1^{\f_{+,2}}=e_1^{\f_+}+b_2e_2^{\f_+}\).
The framings are related by \(\mathsf f_{+,2}=\mathsf f_+-b_2\) and
in particular \(\mathsf a_{\f_{+,2}}=\mathsf a_{\f_+}\).
In the limit \(q_+\to0\), \(X_{\f_{+,2}}\to0\), the mirror curve equation
becomes
\[
 0=H_+(0,Y_{\f_{+,2}},0)=Y_{\f_{+,2}}^{\fm_2}+1.
\]
An element \(\eta_{+,2}\in G_{\tau_{+,2}}^*\) gives a solution with limit
\[
 \lim_{q_+\to0,X_{\f_{+,2}}\to0}\log Y_{\f_{+,2}}
 =-\frac{\pi\sqrt{-1}}{\fm_2}+\frac{2\pi\sqrt{-1}}{\fm_2}\bar\eta_{+,2},
\]
which corresponds to a solution to \eqref{eq:open-phase-case-iii} with
asymptotics
\[
 \log Y_+\sim-\frac{\pi\sqrt{-1}}{\fm_2}
 +\frac{2\pi\sqrt{-1}}{\fm_2}\bar\eta_{+,2}
 -\frac{c_1\fm}{\fm_1\fm_2}\log q_{+,1}.
\]
This solution has a pole at \(P_+\) and corresponds to the region
\(U_{(\tau_{+,2},\eta_{+,2})}\subset C_{q_+}\). There are \(\fm_2\)
such solutions. Therefore, analytic continuation along the path in
\cite[Convention~6.1]{FLYZCTC} determines a bijection between the set of
open phases associated to \(\tau_-\) and the set of open phases
associated to \(\tau_+\) or \(\tau_{+,2}\).

Combining the bijections in Case III with the identity maps in Cases I
and II, we obtain a bijection
\begin{equation}\label{eq:open-phase-bijection}
 \operatorname{OP}\colon J_{\Sigma(\cX_-)}^\varphi
 \longrightarrow J_{\Sigma(\cX_+)}^\varphi.
\end{equation}
If \(\boldsymbol\eta_\pm\in J_{\Sigma(\cX_\pm)}^\varphi\) are
corresponding open phases under \(\operatorname{OP}\), the relations
\eqref{eq:open-flag-change}, \eqref{eq:open-flag-change-second} imply that
the change of variables between the open moduli parameters is
\begin{equation}\label{eq:open-wall-coordinates}
 \widehat X_{\boldsymbol\eta_-}=
 \begin{cases}
  \widehat X_{\boldsymbol\eta_+}
    & \text{in Case I},\\
  \widehat X_{\boldsymbol\eta_+}q_{+,1}^{c/\fr_{\f_+}}
    & \text{in Case II},\\
  \widehat X_{\boldsymbol\eta_+}
  q_{+,1}^{c_1\fs_{\f_+}/(\fm_1\fr_{\f_+})+c_1\mathsf f_+/\fm_1}
    & \text{in Case III, }\boldsymbol\eta_+\text{ is associated to }\tau_+,\\[3pt]
  \widehat X_{\boldsymbol\eta_+}
  q_{+,1}^{c_1\left(\frac{1}{\fm_1}-\frac{\fm}{\fm_1\fm_2}\right)
  \left(\frac{\fs_{\f_+}}{\fr_{\f_+}}+\mathsf f_+\right)
  -\frac{c_1\fm}{\fm_2\fr_{\f_+}}}
    & \text{in Case III, }\boldsymbol\eta_+\text{ is associated to }\tau_{+,2}.
 \end{cases}
\end{equation}
The analytic continuation of solutions to the mirror curve equation
leads to the Crepant Transformation Conjecture for disk potentials,
which is the \((g,n)=(0,1)\) case of Theorem~\ref{thm:open-ctc}.

\subsection{Matched open potentials}
\label{subsec:ctc-open-theorem}

Let \(g\in\mathbb Z_{\geq0}\) and \(n\in\mathbb Z_{\geq1}\).
Take open phases
\(\boldsymbol\eta_{-,1},\ldots,\boldsymbol\eta_{-,n}
\in J^\varphi_{\Sigma(\mathcal X_-)}\) and let
\(\boldsymbol\eta_{+,i}=\operatorname{OP}(\boldsymbol\eta_{-,i})
\in J^\varphi_{\Sigma(\mathcal X_+)}\) denote the corresponding
open phases under the bijection \eqref{eq:open-phase-bijection}.
Let \(\widetilde X_{\pm,i},\widehat X_{\pm,i}\) be the corresponding
A- and B-model open moduli parameters and
\[
 F^\pm_{g,n}(\widetilde X_{\pm,1},\ldots,\widetilde X_{\pm,n}),\qquad
 \check F^\pm_{g,n}(\widehat X_{\pm,1},\ldots,\widehat X_{\pm,n})
\]
be the A- and B-model open potentials of \(\mathcal X_\pm\),
respectively.

\begin{thm}[{\cite[Theorem~7.4]{FLYZCTC}}]
\label{thm:open-ctc}
The following statements hold under the open-closed mirror map,
the changes of variables \eqref{eq:closed-wall-coordinates}
\eqref{eq:open-wall-coordinates}.
\begin{itemize}
 \item \(((g,n)=(0,1))\)
 \[
  F^+_{0,1}(\widetilde X_{+,1})=F^-_{0,1}(\widetilde X_{-,1}).
 \]
 \item \(((g,n)=(0,2))\)
 \[
 \begin{aligned}
 F^+_{0,2}(\widetilde X_{+,1},\widetilde X_{+,2})
 = F^-_{0,2}(\widetilde X_{-,1},\widetilde X_{-,2})-\frac{1}{2\pi\ii}
   \bigl(\partial_{t_c^-}F^-_{0,1}(\widetilde X_{-,2})\bigr)^T
   \kappa\,\partial_{t_c^-}F^-_{0,1}(\widetilde X_{-,1}).
 \end{aligned}
 \]
 \item \((2g-2+n>0)\)
 \begin{equation}\label{eq:ctc-open-graph-sum}
 \begin{aligned}
 F^+_{g,n}(\widetilde X_{+,1},\ldots,\widetilde X_{+,n})
 &=\sum_{I\sqcup J=\{1,\ldots,n\}}\ \sum_{\vec\Gamma\in\mathbf\Gamma_{g,I,J}}
 \frac{(-1)^{|J|}}{|\operatorname{Aut}(\vec\Gamma)|}
 \prod_{v\in V(\Gamma)}
 F^-_{g(v),I(v)}\bigl(\widetilde X_{-,i}:i\in I(v)\bigr)\\
 &\quad{}\cdot
 \prod_{e\in E(\Gamma)}
 \frac{(\partial_{t_c^-}^{v_2(e)})^T\kappa\,\partial_{t_c^-}^{v_1(e)}}{-2\pi\ii}
 \prod_{j\in J}
 \frac{\bigl(\partial_{t_c^-}F^-_{0,1}(\widetilde X_{-,j})\bigr)^T
       \kappa\,\partial_{t_c^-}^{v(l_j)}}{2\pi\ii}.
 \end{aligned}
 \end{equation}
\end{itemize}
In the last formula, any \(F^-_{g(v),I(v)}\) with \(I(v)=\varnothing\)
is understood as the free energy \(F^-_{g(v)}\). When \(g(v)=0\)
or \(g(v)=1\), only the third or higher derivatives of \(F^-_0\)
or the first or higher derivatives of \(F^-_1\), respectively,
enter the formula.
\end{thm}

For the proof, see \cite[Section~7.3]{FLYZCTC}.

\section{Second-order differential operators on the nonperturbative partition function}
\label{sec:differential-operators}

For the matched phases of Section~\ref{subsec:ctc-open-theorem},
use the same power sums \(p_{\alpha,d}\) for both models.
The index \(\alpha\) specifies the phase \((\tau,\eta)\), including
its stabilizer character, and \(d\) specifies the winding.
The monodromy sums, twisting factors and curve degrees of negative
windings enter through \eqref{eq:open-potentials}. Use \eqref{eq:open-phase-bijection} to
identify the phase labels and \eqref{eq:open-wall-coordinates} to
compare the boundary coordinates.

Write \(F^\pm_{g,n}(t;p)\) for the potentials of
Section~\ref{subsec:remodeling} in these variables, with
\(F^\pm_{g,0}=F^\pm_g\). Define
\begin{equation}\label{eq:gw-partition-operator}
 Z^\pm_{\rm GW}(t,p;u)
 =\exp\!\left(\sum_{g,n\geq0}\frac{u^{2g-2+n}}{n!}F^\pm_{g,n}(t;p)\right),
 \qquad
 \widehat Z^\pm_{\rm GW}(t,p;u)
 =\frac{Z^\pm_{\rm GW}(t,p;u)}{Z^\pm_{\rm GW}(t,0;u)}.
\end{equation}
In compact derivatives, \(t=(t_1^-,\ldots,t_{\fg}^-)\),
\(\partial_t=(\partial_{t_i^-})_{i=1}^{\fg}\), and the masses and
horizontal boundary coordinates are fixed.

% \subsection{The formal Wick identity}\label{subsec:wick}
\subsection{The functional \texorpdfstring{\(c_\kappa\)}{c-kappa} and crepant transformation}
\label{subsec:c-kappa}
We write the graph sum in Theorem \ref{thm:open-ctc} as the second order differential operator $c_\kappa$ 
via Wick trick. Then we restate the crepant resolution theorem as the operator on the nonperturbative topological recursion function.

At first, we consider the differential operator as follows.
For a polynomial \(H(v)\) in \(v=(v_i)_{i=1}^{\fg}\),
\begin{equation}\label{eq:wick-operator}
 \left[
  \exp\!\left(\frac{\partial_v^T\kappa\,\partial_v}{4\pi\ii}\right)
  H(v)
 \right]_{v=a},
 \qquad \partial_v=(\partial_{v_i})_{i=1}^{\fg},
\end{equation}
sums over partial pairings of the factors of each monomial.
A pair \(v_i,v_j\) contributes \(\kappa_{ij}/(2\pi\ii)\), and an
unpaired factor \(v_i\) contributes \(a_i\). The factor \(1/(2^r r!)\)
for \(r\) pairs accounts for the order of the pairs and of their ends.

Use the reference chamber in \eqref{eq:np-theta-definition} with
\(\mu=0\), and the primitives of Section~\ref{subsec:remodeling} for the phases of Section~\ref{subsec:ctc-open-theorem}.
On its theta derivatives, set
\begin{equation}\label{eq:c-kappa-gaussian-functional}
  \begin{aligned}
    c_\kappa\left(H(\nabla_w)\theta\begin{bmatrix}0\\\nu\end{bmatrix}(w^+\mid\tau)\right):= e^{\frac{\partial_v^T\kappa\partial_v}{4\pi \ii}}H(v)\Bigg|_{v=0}.
  \end{aligned}
\end{equation}
Apply to the case of non-perturbative topological recursion (see Definition \ref{defn:np-tr}),
\begin{equation}\label{eq:c-kappa-definition}
\begin{aligned}
 &c_\kappa\!\left(
 H(\nabla_w)\,
 \theta\begin{bmatrix}0\\\nu\end{bmatrix}(w^++\widehat u(p)\mid\tau)
 \right)\\
 &\qquad=
 \exp\!\left(\frac{(\partial_t\check F^-_{0,1}(t;p))^T
                     \kappa\,\partial_t\check F^-_{0,1}(t;p)}
                    {4\pi\ii}\right)
 \left[
  \exp\!\left(\frac{\partial_v^T\kappa\,\partial_v}{4\pi\ii}\right)H(v)
 \right]_{v=\kappa\widehat u(p)} .
\end{aligned}
\end{equation}
Here \(w^+\), \(\widehat u(p)\) and \(\nabla_w\) are those of
Section~\ref{subsec:np-definition} in the reference coordinates.
The Fourier multiplier of \(H(\nabla_w)\) at \(l\in\mathbb Z^{\fg}\)
is \(H(l)\), which determines the polynomial. Extend
\eqref{eq:c-kappa-definition} coefficientwise through the stable
exponential of \eqref{eq:np-theta-definition}, linearly over
\(w\)-independent factors such as \(e^{\check F_{\mathrm{un}}}\).

\Needspace{16\baselineskip}
\begin{lem}[Wick graph expansion]\label{lem:wick-graph-expansion}
The normalized logarithm of \(c_\kappa(\mathcal F^-_{0,\nu})\) is
\[
\begin{aligned}
 &\log\frac{c_\kappa(\mathcal F^-_{0,\nu}(t,p;\hbar;w))}
               {c_\kappa(\mathcal F^-_{0,\nu}(t,0;\hbar;w))}\\
 &\quad=\hbar^{-1}\check F^-_{0,1}(t;p)+\frac12\check F^-_{0,2}(t;p)
 +\frac{(\partial_t\check F^-_{0,1}(t;p))^T
          \kappa\,\partial_t\check F^-_{0,1}(t;p)}{4\pi\ii}\\
 &\qquad{}+
 \sum_{\substack{g\geq0,\ n\geq1\\2g-2+n>0}}
 \frac{\hbar^{2g-2+n}}{n!}
 \sum_{\alpha_1,\ldots,\alpha_n}
 \sum_{I\sqcup J=\{1,\ldots,n\}}
 \sum_{\vec\Gamma\in\mathbf\Gamma_{g,I,J}}
 \frac{1}{|\operatorname{Aut}(\vec\Gamma)|}\\
 &\qquad\quad{}\times
 \prod_{e\in E(\Gamma)}
 \frac{(\partial_t^{v_2(e)})^T\kappa\,\partial_t^{v_1(e)}}{2\pi\ii}
 \prod_{j\in J}
 \frac{(\partial_t\check F^-_{0,1}(t;p_{\alpha_j}))^T
       \kappa\,\partial_t^{v(l_j)}}{2\pi\ii}\\
 &\qquad\quad{}\times
 \prod_{v\in V(\Gamma)}
 \check F^-_{g(v),I(v)}\bigl(t;(p_{\alpha_i})_{i\in I(v)}\bigr).
\end{aligned}
\]
The phase sum runs over ordered lists of matched phases, with
\(p_{\alpha_j}=(p_{\alpha_j,d})_{d\ge1}\).
Here \(\partial_t^v\) acts on the factor at \(v\), and when
\(I(v)=\varnothing\) the vertex factor is \(\check F^-_{g(v)}\).
\end{lem}
\begin{proof}
Apply the Wick identity \eqref{eq:wick-operator} to the stable exponential
in \eqref{eq:np-theta-definition} using \eqref{eq:c-kappa-definition}.
Pairing two derivative slots gives an internal edge. Evaluation at
\(v=\kappa\widehat u(p)\) supplies one transformation leaf for each
unpaired slot. The two slots per edge and the one per transformation
leaf give the total power \(\hbar^{2g-2+n}\). The Taylor factorials
and Wick pairings give the automorphism factor. The disk and annulus
terms come from \(e^{\check F_{\mathrm{un}}}\), with the annulus
correction supplied by the scalar in \eqref{eq:c-kappa-definition}.
Taking the logarithm selects connected graphs and subtracting the
value at \(p=0\) removes those without open boundaries.
\end{proof}

\begin{thm}[Crepant transformation of the open partition function]
\label{thm:operator-identification}
For the matched phases under the open and closed mirror maps,
\begin{equation}\label{eq:operator-identification}
 \widehat Z^+_{\rm GW}(t,-\ii p;\ii\hbar)
 =\frac{Z^+_{\rm TR}(t,p;\hbar)}{Z^+_{\rm TR}(t,0;\hbar)}
 =\frac{c_\kappa(\mathcal F^-_{0,\nu}(t,p;\hbar;w))}
        {c_\kappa(\mathcal F^-_{0,\nu}(t,0;\hbar;w))}.
\end{equation}
\end{thm}
\begin{proof}
For the first equality, Theorem~\ref{thm:remodeling} and homogeneity
in the \(n\) power sums give, for \(n\geq1\),
\[
 (\ii\hbar)^{2g-2+n}F^+_{g,n}(t,-\ii p)
 =\hbar^{2g-2+n}\check F^+_{g,n}(t,p).
\]
The normalized partition functions therefore agree.

For the second equality, compare Lemma~\ref{lem:wick-graph-expansion} with
Theorem~\ref{thm:open-ctc}, using
\(\check F_{g,n}=(-1)^{g-1}F_{g,n}\) and
\eqref{eq:flz-closed-remodeling} for the closed vertex derivatives.
In \eqref{eq:ctc-open-graph-sum}, the output and vertex signs give
\((-1)^{g-1+\sum_v(g(v)-1)}=(-1)^{|E(\Gamma)|}\), which changes
the sign of each internal edge. The sign of each disk derivative
cancels the minus sign of its transformation leaf. The disk
identity persists, while the annulus sign changes the correction
to the positive term in the lemma, with the factor \(1/2!\) in the
partition exponent. This proves the second equality.
\end{proof}

\subsection{Expression in terms of the all-flux total partition function}
\label{subsec:charged-operator}

Suppose the minus chamber is smooth and the retained minus phases
are outer branes on distinct external flags. We evaluate
$(\mathcal R p)_{\alpha,d}=R_\alpha^d p_{\alpha,d}$ at the reference background
and use \(\bXi(w)\) from \eqref{eq:gz-fugacity-identification}.

\begin{cor}[Orbifold extension of the ADKMV conjecture]
\label{cor:charged-c-kappa}
For these branes and their matched targets,
\begin{equation}\label{eq:charged-c-kappa}
 \widehat Z^+_{\rm GW}(t,-\ii p;\ii\hbar)
 =\frac{c_\kappa\!\left(Z^{\rm total}(Q,\mathcal R p;e^{-\hbar};\bXi(w))\right)}
        {c_\kappa\!\left(Z^{\rm total}(Q,0;e^{-\hbar};\bXi(w))\right)}.
\end{equation}
At \(\kappa=0\), the reference value is
\begin{equation}\label{eq:operator-neutral-vertex}
 \widehat Z^-_{\rm GW}(t,-\ii p;\ii\hbar)
 =\frac{[\bXi^0]Z^{\rm total}(Q,\mathcal R p;e^{-\hbar};\bXi)}
        {[\bXi^0]Z^{\rm total}(Q,0;e^{-\hbar};\bXi)}
 =\frac{Z_{\rm vert}(Q,\mathcal R p;e^{-\hbar})}
        {Z_{\rm vert}(Q,0;e^{-\hbar})}.
\end{equation}
\end{cor}
\begin{proof}
Substitute Theorem~\ref{thm:gz-comparison} into
Theorem~\ref{thm:operator-identification}, using its theta expansion
for \(c_\kappa\). The closed factor \(C\) cancels in the ratio.
At \(\kappa=0\), \eqref{eq:c-kappa-definition} evaluates \(H(0)\),
which selects the zero Fourier coefficient. Theorem~\ref{thm:gz-comparison}
identifies it with \([\bXi^0]\), and the zero-flux term of
\eqref{eq:all-flux-explicit} is \(Z_{\rm vert}\).
\end{proof}

% \begin{remark}\label{rem:c-kappa-theta-pairing}
% At \(p=0\), write
% \(\Theta(w)=\theta\begin{bmatrix}0\\\nu\end{bmatrix}(w^+\mid\tau)\).
% Taking \(H(v)=1\) and \(H(v)=v_i v_j\) in
% \eqref{eq:c-kappa-definition} gives
% \[
%  c_\kappa(\Theta)=1,\qquad
%  c_\kappa(\nabla_{w_i}\nabla_{w_j}\Theta)
%  =-\frac{\kappa_{ij}}{2\pi\ii}.
% \]
% The second identity gives the weight of an internal edge in
% Lemma~\ref{lem:wick-graph-expansion}.
% \end{remark}

\begingroup
\color{manuscriptaccent}
\section{KP integrability of the all-flux total partition function}
\label{sec:kp-integrability}

Use the graded tensor product \(\F^{\otimes N}\) with the fermions of
Notation~\ref{defn:fock} and Section~\ref{subsec:topological-vertex}.
Under the boson--fermion correspondence, a vector
\(\ket{V}\in\F^{\otimes N}\) of total charge zero gives an
\(N\)-component KP tau-function if it satisfies
\[
 \sum_{i=1}^{N}\sum_{r\in\Z+\frac12}
 \psi^i_r\ket{V}\otimes\psi^{i,*}_{-r}\ket{V}=0.
\]
This is the fermionic form of the Hirota equations. The bosonic components are indexed
by \(\bs\in\Z^N\) with \(\sum_i s_i=0\).
A Bogoliubov transform is a vector of the form
\[
 \ket{V}=\exp\!\left(
  \sum_{i,j=1}^{N}\sum_{m,n\geq0}
  A^{ij}_{mn}\psi^i_{-m-1/2}\psi^{j,*}_{-n-1/2}
 \right)\vac^{\otimes N}
\]
for coefficients \(A^{ij}_{mn}\). It satisfies the Hirota bilinear equation.

For an internal edge \(e=(e_+,e_-)\), write the framed gluing vector
of \cite[Section~5.13]{ADKMV06} in the conventions of Section~\ref{sec:gluing-rule-all-flux} as
\[
\begin{aligned}
 \ket{P_e}
 &=\sum_{\mu\in\mathscr P,\ r\in\Z}E_e(\mu,r)
   \ket{\mu,r}_{e_+}\otimes\ket{\mu^\transpose,-r}_{e_-}\\
 &=(1\otimes D_e)\exp\!\left(
   \sum_{m\geq0}(-1)^m
   \bigl(\psi^{e_+}_{-h}\psi^{e_-,*}_{-h}
        -\psi^{e_-}_{-h}\psi^{e_+,*}_{-h}\bigr)
  \right)\vac^{\otimes 2},\qquad h=m+\tfrac12 .
\end{aligned}
\]
Here \(D_e\) and \(E_e\) are given in \eqref{eq:diagonal-edge}.
The exponential pairs a particle on one flag with the opposite hole on
the other. The factors \((-1)^m\) and the relative minus sign account
for the wedge signs in the transpose pairing. On each cut edge \(e_j\),
inserting \(\xi_j^{C_F}\) on the minus flag records its charge as in
\eqref{eq:joint-trace}. These diagonal weights rescale the mode
coefficients, giving a gluing vector of the form in
\cite[Equation~(13) and Section~4.2]{DZ2012}.

% By \eqref{eq:charged-formula} and \eqref{eq:canonical-local}, the
% Bogoliubov coefficient at zero framing differs from \(T_{\bs}(\blambda)\)
% by \((-1)^{s_1s_3}q^{s_3/24}\). Over all vertices, these factors
% and the signs of the permutation from vertex order to edge order
% give a character of the flow lattice. The exponent of \(q\) is linear
% in the flow. Modulo two, the mixed term of the vertex sign counts each
% internal side twice. The mixed term of the permutation sign is the
% difference of the sums of \(s_\sigma(\bn)s_\rho(\bn')\) over
% \(\sigma<\rho\) in the two flag orders. Both sums reduce to
% \(\sum_e r_e(\bn)r_e(\bn')\), by charge conservation and the count of
% triangle sides in the proof of Lemma~\ref{gz-period-finite-part}.
% Since \(B\) is unimodular, we can rescale the cut variables to obtain
% the weight \(\Xi_i^{-1}\) on each elementary flow \(c_i\). The weight
% of any flow \(\bn\) then agrees with \(\bXi^{-\bn}\) in
% \eqref{eq:joint-trace}.

\begin{prop}\label{prop:all-flux-kp}
Let \(N=|\mathfrak P|\geq1\). With the outer framings of
Definition~\ref{defn:networks}, the series
\[
 \tau(p)=
 \frac{Z^{\mathrm{total}}(Q,p;\bXi)}
      {Z^{\mathrm{total}}(Q,0;\bXi)}
\]
is the zero-external-charge component of an \(N\)-component KP
tau-function in the boundary power sums \(p_{\alpha,k}\), with
KP times \(t_{\alpha,k}=p_{\alpha,k}/k\).
\end{prop}

\begin{proof}
Let $\widetilde{Z}^{\rm total}(Q,p;\bXi)$ be the all-flux total partition function 
defined same as Definition \ref{defn:networks} and \eqref{eq:tree-kernel}--\eqref{eq:trace-expanded}, but just the charged vertex $T_{{\bf s}}({\boldsymbol\lambda})$
replaced by $C_{\bf s}^{\bf 0}({\boldsymbol \lambda})$ in \eqref{eq:charged-bogoliubov}. Then $\widetilde{Z}^{\rm total}(Q,p;\bXi)$
is the partition function given by gluing Bogoliubov transformation, so
$\widetilde{Z}^{\rm total}(Q,p;\bXi)$ is an N-component KP tau-function \cite{DZ2012}.
Furthermore, by Theorem~\ref{thm:charged}, the difference of two kinds of all-flux total partition functions
is given by the charges on the toric diagram. We could rescale $\Xi_i$ so that 
we identify $\widetilde{Z}^{\rm total}(Q,p;\bXi)$ and 
$Z^{\rm total}(Q,p;\bXi)$ in Definition~\ref{defn:networks}. The proposition follows immediately.
\end{proof}

\begin{remark}\label{rem:kp-recursion}
On the topological recursion side, the nonperturbative connected differentials
are the connected determinants of a single kernel by
\cite[Theorem~3.14]{ABDKS}.
In the setting of Theorem~\ref{thm:gz-comparison}, fix the background
and use \eqref{eq:gz-fugacity-identification}. Dividing \eqref{eq:gz-main}
by its initial value at \(p=0\) gives
\[
 \frac{\mathcal F_{0,\nu}(\epsilon,m,p;\hbar;w)}
      {\mathcal F_{0,\nu}(\epsilon,m,0;\hbar;w)}
       =\tau(\mathcal R p),\qquad
 (\mathcal R p)_{\alpha,d}=R_\alpha^d p_{\alpha,d}.
\]
\cite[Corollary 5.1]{ABDKS} asserts the KP integrability of $\cF_{0,\nu}(\ep,m,p;\hbar;w)$ when it is expanded 
at a boundary point of spectral curve,
which is the KP integrability of 
$Z^{\rm total}(Q,p;{\bf \Xi})$ in the one-brane case.
\end{remark}
\endgroup

\end{document}